%% file: integrable.tex
\documentclass[12pt]{article}

\usepackage{amsmath, amsthm, amssymb, accents,amscd}
\usepackage{enumerate}
\usepackage{pdflscape}
\usepackage{caption}

\usepackage{ifpdf}
\ifpdf
\usepackage[pdftex]{graphicx}
\else
\usepackage[dvips]{graphicx}
\fi
\usepackage{tikz}
 	 \usetikzlibrary{arrows,backgrounds}
\usepackage[all]{xy}
\usepackage{tikz-cd}
\usepackage{multicol}

\input xy
\xyoption{all} 

\usepackage[pdftex,plainpages=false,hypertexnames=false,pdfpagelabels]{hyperref}
\newcommand{\arxiv}[1]{\href{http://arxiv.org/abs/#1}{\tt arXiv:\nolinkurl{#1}}}
\newcommand{\arXiv}[1]{\href{http://arxiv.org/abs/#1}{\tt arXiv:\nolinkurl{#1}}}

\newcommand{\googlebooks}[1]{(preview at \href{http://books.google.com/books?id=#1}{google books})}

\usepackage{xcolor}
\definecolor{dark-red}{rgb}{0.7,0.25,0.25}
\definecolor{dark-blue}{rgb}{0.15,0.15,0.55}
\definecolor{medium-blue}{rgb}{0,0,.8}
\definecolor{DarkGreen}{RGB}{0,150,0}
\definecolor{rho}{named}{red}
\hypersetup{
   colorlinks, linkcolor={purple},
   citecolor={medium-blue}, urlcolor={medium-blue}
}

\usepackage{longtable}
\usepackage{fullpage}

\theoremstyle{plain}
\newtheorem{thm}{Theorem}[section]
\newtheorem*{thm*}{Theorem}

\newtheorem{cor}[thm]{Corollary}

\newtheorem*{cor*}{Corollary}

\newtheorem*{conj*}{Conjecture}
\newtheorem*{lem*}{Lemma}
\newtheorem{lem}[thm]{Lemma}
\newtheorem{prop}[thm]{Proposition}
\newtheorem*{prop*}{Proposition}

\newtheorem*{quest*}{Question}
\newtheorem*{claim*}{Claim}

\theoremstyle{definition}

\newtheorem{defn}[thm]{Definition}

\theoremstyle{remark}

\newtheorem{cons}[thm]{Construction}
\newtheorem{rem}[thm]{Remark}
\newtheorem{remark}[thm]{Remark}

\DeclareMathOperator{\Aut}{Aut}

\DeclareMathOperator{\Conf}{Conf}
\DeclareMathOperator{\tDiff}
{\mathrm{D}\!\widetilde{\,i\hspace{1.5mm}}\hspace{-1.5mm}\mathrm{ff}} 
\DeclareMathOperator{\Diff}{Diff}
\DeclareMathOperator{\End}{End}

\DeclareMathOperator{\Ann}{Ann}

\DeclareMathOperator{\tAnn}{A\widetilde{\!\!\phantom{\imath}n\phantom{\imath}\!\!}n}

\DeclareMathOperator{\spann}{span}
\DeclareMathOperator{\id}{id}

\DeclareMathOperator{\Mob}{M\ddot{o}b}
\DeclareMathOperator{\Univ}{Univ}
\DeclareMathOperator{\tUniv}{U\widetilde{ni}v}
\DeclareMathOperator{\Exp}{Exp}
\DeclareMathOperator{\Vir}{Vir}

\newcommand{\comment}[1]{}

\newcommand{\be}{\begin{enumerate}[label=(\arabic*)]}
\newcommand{\ee}{\end{enumerate}}

\newcommand{\cD}{\mathcal{D}}

\newcommand{\cC}{\mathcal{C}}

\newcommand{\ip}[1]{\langle #1 \rangle}

\newcommand{\norm}[1]{\left\| #1 \right\|}
\newcommand{\abs}[1]{\left| #1 \right|}

\newcommand{\cn}{\mathrm{CN}}

\def\semicolon{;}
\def\applytolist#1{
    \expandafter\def\csname multi#1\endcsname##1{
        \def\multiack{##1}\ifx\multiack\semicolon
            \def\next{\relax}
        \else
            \csname #1\endcsname{##1}
            \def\next{\csname multi#1\endcsname}
        \fi
        \next}
    \csname multi#1\endcsname}

\def\calc#1{\expandafter\def\csname c#1\endcsname{{\mathcal #1}}}
\applytolist{calc}QWERTYUIOPLKJHGFDSAZXCVBNM;
\def\bbc#1{\expandafter\def\csname bb#1\endcsname{{\mathbb #1}}}
\applytolist{bbc}QWERTYUIOPLKJHGFDSAZXCVBNM;
\def\bfc#1{\expandafter\def\csname bf#1\endcsname{{\mathbf #1}}}
\applytolist{bfc}QWERTYUIOPLKJHGFDSAZXCVBNM;
\def\sfc#1{\expandafter\def\csname s#1\endcsname{{\sf #1}}}
\applytolist{sfc}QWERTYUIOPLKJHGFDSAZXCVBNM;

\newcommand{\Emb}{\mathrm{Ann}^{\mathrm{st}}}

\newcommand{\noshow}[1]{}
\newcommand{\MR}[1]{}

\makeatletter
\newcommand{\doublewidetilde}[1]{{%
  \mathpalette\double@widetilde{#1}%
}}
\newcommand{\double@widetilde}[2]{%
  \sbox\z@{$\m@th#1\widetilde{#2}$}%
  \ht\z@=.9\ht\z@
  \widetilde{\box\z@}%
}
\makeatother

\usetikzlibrary{shapes}
\usetikzlibrary{backgrounds}
\usetikzlibrary{decorations,decorations.pathreplacing,decorations.markings}
\usetikzlibrary{fit,calc,through}
\usetikzlibrary{external}
\tikzset{
	super thick/.style={line width=3pt}
}
\tikzstyle{shaded}=[fill=red!10!blue!20!gray!30!white]
\tikzstyle{unshaded}=[fill=white]
\tikzstyle{empty box}=[circle, draw, thick, fill=white, opaque, inner sep=2mm]
\tikzstyle{annular}=[scale=.7, inner sep=1mm, baseline]
\tikzstyle{rectangular}=[scale=.75, inner sep=1mm, baseline=-.1cm]
\tikzstyle{mid>}=[decoration={markings, mark=at position 0.5 with {\arrow{>}}}, postaction={decorate}]
\tikzstyle{mid<}=[decoration={markings, mark=at position 0.5 with {\arrow{<}}}, postaction={decorate}]
\tikzstyle{over}=[double, draw=white, super thick, double=]

\newcommand{\roundregular}{\begin{tikzpicture}[scale=.4, baseline = -2]
\draw (0,0) circle (1);
\filldraw (.65,0) circle (.05);
\draw (0,0) circle (.3);
\end{tikzpicture}}
\newcommand{\integrable}{\begin{tikzpicture}[scale=.4, baseline = -2]
\draw (0,0) circle (1);
\filldraw (.5,0) circle (.05);
\draw (135:1) 
.. controls ++(45:.5) and ++(90:.8) ..
(.1,0)
.. controls ++(-90:.8) and ++(-45:.5) ..
(-135:1);
\end{tikzpicture}}
\newcommand{\pantsregular}{\begin{tikzpicture}[scale=.4, baseline = -2]
\draw (0,0) circle (1);
\draw (.4,0) circle (.3);
\draw (-.4,0) circle (.3);
\end{tikzpicture}}
\newcommand{\semidiamondregular}{\begin{tikzpicture}[scale=.4, baseline = -2]
\draw (0,0) circle (1);
\draw (.5,0) circle (.2);
\draw (145:1) 
.. controls ++(55:.5) and ++(90:.8) ..
(.1,0)
.. controls ++(-90:.8) and ++(-55:.5) ..
(-145:1);
\end{tikzpicture}}
\newcommand{\diamondregular}{\begin{tikzpicture}[scale=.4, baseline = -2]
\draw (0,0) circle (1);
\draw (155:1) 
.. controls ++(65:.5) and ++(90:.8) ..
(-.15,0)
.. controls ++(-90:.8) and ++(-65:.5) ..
(-155:1);
\draw (25:1) 
.. controls ++(115:.5) and ++(90:.8) ..
(.15,0)
.. controls ++(-90:.8) and ++(-115:.5) ..
(-25:1);
\end{tikzpicture}}
\newcommand{\triangleregular}{\begin{tikzpicture}[scale=.4, baseline = -2]
\draw (0,0) circle (1);
\draw (145:1) 
.. controls ++(55:.5) and ++(90:.8) ..
(0,.15) -- (0,-.15)
.. controls ++(-90:.8) and ++(-55:.5) ..
(-145:1);
\draw (35:1) 
.. controls ++(125:.5) and ++(90:.8) ..
(0,.15) -- (0,-.15)
.. controls ++(-90:.8) and ++(-125:.5) ..
(-35:1);
\end{tikzpicture}}

\title{Integrable VOAs}
\author{Andr\'e G. Henriques, James E. Tener}
\date{}

\begin{document}

\maketitle

\begin{abstract}
This article concerns the relationship between two well-studied axiomatizations of unitary two-dimensional chiral conformal field theory: unitary vertex operator algebras (uVOAs) and conformal nets.
In recent work, the authors showed that every conformal net arises from a uVOA.
In this article, we introduce a new analytic regularity condition on a uVOA, which we call \emph{integrability}, and show that integrability is equivalent to the uVOA arising from a conformal net.

Building on this result, we show that integrable uVOAs satisfy polynomial energy bounds in the sense of Carpi-Kawahigashi-Longo-Weiner, so that integrability is equivalent to the notion of \emph{strong locality} formulated by the same authors.
In total, we formulate a list of nine conditions on a uVOA all of which are equivalent to the uVOA corresponding to a conformal net (three of these conditions were previously studied and six are new).
\end{abstract}

\tableofcontents

\section{Introduction}\label{sec: introduction}

The mathematical study of unitary chiral $2$-dimensional conformal field theory rests on two main well-developed formalisms: \emph{unitary vertex operator algebras} \cite{DongLin14,CKLW18,KacFrajriaPapiUnitary}
 (see \cite{Kac98,FrenkelBenZvi04,LepowskyLi04} for standard textbooks on VOAs),
and \emph{(chiral) conformal nets} \cite{BuchholzMackTodorov,BuchholzSchulz-Mirbach90,FrReSc92,GabbianiFrohlich93,BrunettiGuidoLongo93,Wa98} (building on the foundational work of Haag and Kastler \cite{HaKa64}.)

In our recent paper \cite{HenriquesTenerWorms}, we explained how to associate a unitary VOA to an arbitrary conformal net\footnote{The article \cite{HenriquesTenerWorms} considered only conformal nets $\cA$ whose $L_0$-eigenspaces are finite-dimensional, but we later showed in \cite{HenriquesTenerGenusZeroax} that this property is in fact automatic.}.
We showed that a unitary VOA comes from a conformal net if and only if it is \emph{AQFT-local}, and we proved that our construction establishes a bijective correspondence between conformal nets and AQFT-local VOAs (the condition of AQFT-locality, introduced in \cite{RaymondTanimotoTener22}, is a slight weakening of the notion of \emph{strong locality} from \cite{CKLW18} --- one of our results is that AQFT-locality is in fact equivalent to strong locality).
As in \cite[Conj. 8.18]{CKLW18}, we conjecture that every unitary VOA is AQFT-local, and hence that our construction provides a bijection between conformal nets and unitary VOAs.

\subsection*{Integrable VOAs}

The AQFT-locality condition (see Definition~\ref{def: AQFT local} for more detail) is a natural consideration in the context of conformal nets and algebraic quantum field theory, but is somewhat unnatural (or, at least, extrinsic) in the world of unitary VOAs.
Roughly speaking, AQFT-locality requires that the von Neumann algebras generated by vertex operators smeared against test functions with disjoint support commute.
The von Neumann algebra generated by an unbounded smeared field, however, is opaque from the perspective of the VOA (and in fact opaque from any perspective).

A key contribution of this article is to introduce a new condition on a unitary VOA, which we call \emph{integrability}, that can be naturally formulated in the language of VOAs and is equivalent to AQFT-locality, and hence equivalent to the VOA having an associated conformal net.
We then proceed to formulate a number of variants of that condition, and prove the equivalence between all of those conditions.
We briefly outline the integrability condition for unitary VOAs.


Let $V$ be a unitary VOA, with Hilbert space completion $H$. 
Let $\bbD:=\{z\in \bbC:|z|\le 1\}$ be the closed unit disc, and let $f:\bbD\to \bbD$ be a univalent (i.e. holomorphic and injective) map whose image is a smooth Jordan domain, and which we assume for simplicity to satisfy $f(0)=0$.
We may regard $f$ as a change of local coordinate at $z=0$, and so (as in \cite[\S7.4]{Huang97book} or \cite[\S6.3]{FrenkelBenZvi04}) $f$ induces a linear isomorphism which we denote $f_*:V\to V$. 
Finally, let $v\in V$ be a vector and let $z\in\mathring \bbD\setminus f(\bbD)$ be a point in the interior of the annulus defined by $f$.
Then the map $u\mapsto Y(v,z)f_*(u)$ defines an operator $V\to H$:
\begin{equation}\label{eq: map for def of integrable VOA}
\begin{tikzpicture}[scale=1, baseline = -2]
\fill[fill=red!10!blue!20!gray!30!white]
(135:1) .. controls ++(45:.5) and ++(90:.8) ..
(.2,0)
.. controls ++(-90:.8) and ++(-45:.5) ..
(-135:1)
arc(-135:135:1)
;
\draw (0,0) circle (1);
\filldraw (.55,0) circle (.02);
\node[scale=.9] at (.55,-.2) {$z$};
\draw (135:1) 
.. controls ++(45:.5) and ++(90:.8) ..
(.2,0)
.. controls ++(-90:.8) and ++(-45:.5) ..
(-135:1);
\draw[-stealth] (.77,.77) 
.. controls ++(45:.4) and ++(65:.8) ..
(.18,.6);
\node[scale=.9] at (1.1,1) {$f$};
\end{tikzpicture}
\qquad\leadsto\qquad\quad
\begin{matrix}
V\,\to\, H\hspace{12mm}\\
u\,\mapsto\, Y(v,z)f_*(u)
\end{matrix}
\end{equation}
That operator is a priori unbounded, meaning there is no reason a priori for it to extend to a bounded linear map $H\to H$.
We call a unitary VOA $V$ \emph{integrable} if the operators~\eqref{eq: map for def of integrable VOA} are in fact all bounded.
This condition is spelled out again below in Definition~\ref{re-def: integrable VOA}.
We note that integrability can be formulated as an inequality between certain four-point functions and a product of two-point functions, and hence formulated within the natural language of VOAs.

\begin{thm*}\label{thm: intro thm integrable iff comes from net}
    A unitary VOA $V$ is integrable (Definition~\ref{re-def: integrable VOA}) if and only if $V$ arises as the unitary VOA associated to some conformal net $\cA$.
\end{thm*}

The above theorem is proven as Theorem~\ref{thm: AQFTlocal iff integrable} in the body of the article.
By \cite[Thm. 8.9]{HenriquesTenerWorms}, it follows that integrability is equivalent to AQFT-locality.

One direction of the Theorem is reasonably straightforward.
Given a conformal net $\cA$ on the Hilbert space $H$, and its associated unitary VOA $V$, we constructed in \cite[\S6.1]{HenriquesTenerWorms}  bounded operators on $H$ associated to annuli with point insertions, as depicted in \eqref{eq: map for def of integrable VOA}.
We show that $V$ is integrable by checking that the formula \eqref{eq: map for def of integrable VOA} agrees with the (a priori bounded) action of the corresponding annulus with point insertion.
For the converse direction, given an integrable VOA $V$ we explicitly construct a conformal net $\cA$, and then check that $V$ is the unitary VOA associated with $\cA$ by \cite{HenriquesTenerWorms}.

In the remainder of this subsection, we outline the construction of a conformal net from an integrable VOA.

The construction relies on a calculus of discs and annuli with point insertions (constructed in Section~\ref{sec: discs and annuli with marked points}) associated to an arbitrary unitary VOA.
Let an \emph{embedded annulus} be a closed subset $A\subset \bbC$ bounded by two smooth Jordan curves $\varphi_{in},\varphi_{out}:S^1 \to \bbC$ (the curves may `touch' but not cross), and an \emph{abstract annulus} be an equivalence class of embedded annuli under a certain natural notion of isomorphism---see Definition~\ref{def: Ann} for more details.
(The boundary parametrisations $\varphi_{in},\varphi_{out}:S^1\to A$ are part of the data of an abstract annulus.)
The following picture illustrates an example of an embedded annulus $A$ where the images of $\varphi_{in}$ and $\varphi_{out}$ overlap over roughly three quarters of the circle:
\[
A=
\begin{tikzpicture}[baseline={([yshift=-.5ex]current bounding box.center)},rotate=-35,transform shape]
	\coordinate (a) at (120:1cm);
	\coordinate (b) at (240:1cm);
	\coordinate (c) at (180:.25cm);
	\fill[fill=red!10!blue!20!gray!30!white] (0,0) circle (1cm);
	\draw (0,0) circle (1cm);
	\fill[fill=white] (a)  .. controls ++(210:.6cm) and ++(90:.4cm) .. (c) .. controls ++(270:.4cm) and ++(150:.6cm) .. (b) -- ([shift=(240:1cm)]0,0) arc (240:480:1cm);
	\draw ([shift=(240:1cm)]0,0) arc (240:480:1cm);
	\draw (a) .. controls ++(210:.6cm) and ++(90:.4cm) .. (c);
	\draw (b) .. controls ++(150:.6cm) and ++(270:.4cm) .. (c);
\end{tikzpicture}
\,\,\in\,\,\Ann.
\]
The set of all abstract annuli, denoted $\Ann$, forms a semigroup under the operation of conformal welding.
In \cite{HenriquesTener24ax, HenriquesTenerIntegratingax}, we constructed central extensions $\tAnn_c \to \Ann$ for every $c\in \bbC$, and we showed that every unitary positive energy representation of the Virasoro algebra with central charge $c$ exponentiates to a holomorphic representation of $\tAnn_c$ by bounded operators on the Hilbert space completion of the representation.
We also showed that $\tAnn_c$ is equipped with a natural involution, and that these representations are $*$-representations.

A unitary VOA $V$ carries a positive energy representation of the Virasoro algebra. Its Hilbert space completion $H$ therefore carries a holomorphic $*$-representation of $\tAnn_c$.
In fact, since $L_0$ acts on $V$ with integral spectrum, the action factors through a representation of $\Ann_c:=\tAnn_c/\bbZ$, the quotient of $\tAnn_c$ by the subgroup generated by the element ``$2\pi$-rotation''.

Let $D$ be a disc (i.e. compact Riemann surface isomorphic to the closed unit disc $\bbD$) whose boundary is equipped with a smooth orientation-preserving parametrization by the unit circle $S^1$.
Given an annulus $A$ (whose boundaries are also parametrized by $S^1$), we may produce a new parametrized disc $A \cup D$ by conformal welding.
The stabilizer of $\bbD$ is the sub-semigroup $\Univ\subset \Ann$ consisting of univalent maps (where a univalent map $f:\bbD \to \bbD$ is understood to represent the annulus $\bbD \setminus f(\mathring \bbD)$, with the boundary parametrizations $\varphi_{in}=f$ and $\varphi_{out}=\mathrm{id}$).
Isomorphism classes of parametrized discs may be uniquely identified with elements of (the smooth version of) the \emph{universal Teichm\"uller space} $\cT =\Ann/\Univ$.

The natural embedding $\Univ \hookrightarrow \Ann$ lifts to an embedding $\Univ \hookrightarrow \Ann_c$, yielding a $\bbC^\times$-torsor $\cT_c:=\Ann_c/\Univ$ over $\cT$, whose elements we call \emph{lifted discs}.
Moreover, there is a canonical action of the central extension $\Ann_c$ on $\cT_c$ lifting the action of $\Ann$ on $\cT$ by conformal welding.
Returning to our unitary VOA $V$ with Hilbert space completion $H$, we have for each lifted disc $\underline D \in \cT_c$ a corresponding vector $\Omega_{\underline D} \in H$, given by $\Omega_{\underline D} = \underline A \Omega$, where $\underline A \in \Ann_c$ is any lifted annulus representing the equivalence class of $\underline D$.
This construction is compatible with the actions of $\Ann_c$ on $\cT_c$ and $H$, in that $\underline A\Omega_{\underline D} = \Omega_{\underline A \cup \underline D}$.

Recall (see \cite[\S3.5]{FHL93}) that given distinct points $z_1, \ldots, z_n \in \bbC$ 
and choices of vectors $v_1, \ldots, v_n \in V$, the standard theory of VOAs provides a vector $|v_1(z_1) \cdots v_n(z_n) \rangle\in\widehat V$ in the algebraic completion of $V$ (the algebraic completion is $\widehat V := \prod_{n=0}^\infty V(n)$, where $V(n)$ is the $n$-th $L_0$-eigenspace of $V$).
When $\abs{z_j} < 1$ for all $j=1, \ldots, n$, this vector lies in $H \subset \widehat V$, and we denote this vector by $|v_1 \cdots v_n \rangle_{\bbD}\in H$.

In Section~\ref{sec: Discs with point insertions}, we construct analogous vectors $| v_1(z_1) \cdots v_n(z_n) \rangle_{\underline D}$ for any lifted disc $\underline D \in \cT_c$ and disjoint points $z_1, \ldots, z_n \in \mathring D$ (which are now equipped with formal local coordinates which we omit from the notation for better readability).
Let $\cD \subset H$ be the subspace algebraically spanned by the vectors $| v_1(z_1) \cdots v_n(z_n) \rangle_{\underline D}$, as $\underline D$ ranges over all possible lifted discs, $v_i \in V$, and $z_i \in \mathring D$ are points equipped with formal local coordinates.
Now let $\underline A \in \Ann_c$ be a lifted annulus, let $w_1, \ldots, w_m \in \mathring A$ be distinct points equipped with formal local coordinates, and let $u_1, \ldots, u_m \in V$ be vectors labelling those points.
In Section~\ref{sec: annuli with point insertions}, we construct a corresponding operator $\underline A[u_1(w_1) \cdots u_m(w_m)]$, with domain $\cD$, by the formula
\begin{equation}\label{eqn: intro action of annuli with point insertions}
\underline A[u_1(w_1) \cdots u_m(w_m)] |v_1(z_1) \cdots v_n(z_n) \rangle_{\underline D} := |u_1(w_1) \cdots u_m(w_m) \, v_1(z_1) \cdots v_n(z_n) \rangle_{\underline A \cup \underline D}.
\end{equation}
These operators furnish a $*$-representation of the semigroup $\Ann_c^V$ of lifted annuli with point insertions, by (potentially) unbounded operators.

The operator \eqref{eq: map for def of integrable VOA} appearing in the definition of integrability is a special case of \eqref{eqn: intro action of annuli with point insertions}.
More precisely, given a univalent map $f \in \Univ$, a point $z \in \mathring \bbD \setminus f(\bbD)$, and a vector $v \in V$, the operator \eqref{eq: map for def of integrable VOA} is $A_f[v(z)]$ restricted to the domain $V \subset \cD$, where $A_f = \bbD \setminus f(\mathring \bbD)$ is the annulus associated with $f$ and $v$ is inserted at $z$ with the standard local coordinate.
Since $\Ann_c^V$ is generated by $\Ann_c$ and marked annuli $A_f[v(z)]$, it follows that a unitary VOA is integrable precisely when the corresponding action of $\Ann_c^V$ on $\cD$ extends to an action by bounded operators on $H$.

We can now succinctly state the strategy used to prove 
that integrable VOAs come from conformal nets.
Starting with an integrable VOA $V$, we construct a conformal net $\cA$ whose local algebras $\cA(I) \subset B(H)$ are the von Neumann algebras generated by the subsemigroups $\Ann_c^V(I)$ consisting of annuli whose boundary parametrizations agree on the complementary interval $I'$. We then check that the unitary VOA associated to this conformal net by \cite{HenriquesTenerWorms} is again $V$.
It follows by loc.\;cit.\;that $V$ is AQFT-local.

Note that in \cite{HenriquesTenerWorms} we constructed a representation of $\Ann_c^V$ on $H$ by bounded operators for any conformal net $\cA$. In this paper, we show that this representation agrees with the one (by a priori unbounded operators) given by \eqref{eqn: intro action of annuli with point insertions}, constructed directly from the unitary VOA $V$.

The condition of AQFT-locality is an (apparent) weakening of the notion of \emph{strong locality} introduced in \cite{CKLW18}.
By definition, a unitary VOA is strongly local when it is AQFT-local and further satisfies \emph{polynomial energy bounds} (see Section~\ref{sec: Polynomial energy bounds} for details).
In Theorem~\ref{thm: energy bounds}, we show that polynomial energy bounds follow automatically from AQFT-locality, and hence this latter condition is equivalent to strong locality.
Together with our previous work \cite{HenriquesTenerWorms,HenriquesTenerGenusZeroax}, this resolves Conjecture 9.4 of \cite{CKLW18}, which asserts that every conformal net arises from a strongly local unitary VOA.
The proof of Theorem~\ref{thm: energy bounds} relies on new estimates  for the norms of operators associated to marked annuli in $\Ann_c^V$ (Proposition~\ref{prop: annulus independent blow up estimate}).

\subsection*{Further geometric regularity conditions on VOAs}
Let $V$ be a unitary VOA with Hilbert space completion $H$.
Recall that when $z_1, \ldots, z_n$ are disjoint points in the open unit disc $\mathring \bbD$, equipped with formal local coordinates $\zeta\mapsto z_j+h_j(\zeta)$ and labelled by vectors $\mathrm{v}_j \in V$, there is a corresponding vector
\begin{equation}\label{eq: cluttered notation}
\big| \big(h_{1*}\mathrm{v}_1\big)(z_1) \cdots \big(h_{n*}\mathrm{v}_n\big)(z_n) \big\rangle_\bbD
\end{equation}
in $H$.
To avoid the cluttered notation, we package $(h_{j*}\mathrm{v}_j)(z_j)$ in the following form: letting $v_j=(\mathrm{v}_j, z_j, h_j)$, where $\mathrm{v}_j\in V$, $z_j\in \mathring \bbD$, $h_j\in \zeta\bbC[[\zeta]]$ with $h_j'(0)\ne 0$, we simply write
\[
| v_1 \cdots v_n \rangle_\bbD\in H
\]
for the vector \eqref{eq: cluttered notation}.
We call such a triple $v_j$ an \emph{insertion datum}, and identify a vector $\mathrm{v}\in V$ with the insertion datum $(\mathrm{v},0,\zeta)$.
Given an insertion datum $v=(\mathrm{v}, z, h(\zeta))$ and a univalent map $f:\bbD\to \bbD$ we also introduce the notation $f_*(v)$ for the pushforward insertion datum $(\mathrm{v}, f(z), f(z+h(\zeta))-f(z))$.

With this notation, the condition that a unitary VOA be integrable is equivalent to the boundedness of the maps
\[
\begin{split}
V\, &\,\to\,\,\, H\\
u\,\, &\mapsto\, |f_*(u) \, v \rangle
\end{split}
\]
where $u \in V$ is identified with the insertion datum $(u,0,\zeta)$,\vspace{-.5mm} and $v=(\mathrm{v},z,\zeta)$ for some point $z \in \mathring\bbD\setminus f(\bbD)$.
The condition of a VOA being integrable is associated to the geometry\vspace{-1mm} 
\integrable\,.
We may formulate analogous regularity conditions associated with various other geometries:
\roundregular\;\!,
\pantsregular\;\!,
\semidiamondregular\;\!,
\diamondregular\;\!,
\vspace{-1mm} 
\triangleregular\;\! (and more variants certainly exist):\vspace{.5mm}

\begin{defn}\label{def: exponential energy bound}
A unitary VOA $V$ is \roundregular%
\!\;-regular if\vspace{-2.5mm} for every univalent map $f:\bbD\to \bbD$ whose image lands in $\mathring \bbD$, and every in-\hspace{1cm}sertion datum $v=(\mathrm{v},z,\zeta)$ with $z \in \mathring\bbD\setminus f(\bbD)$, the map
$V\to H$ given by $u\mapsto |f_*(u) \, v \rangle$ extends to a bounded map $H \to H$.
\end{defn}

\begin{defn}\label{re-def: integrable VOA}
A unitary VOA $V$ is \integrable\!\;-regular, also called \emph{integrable}, 
if\vspace{-2.5mm} for every univalent map $f:\bbD\to \bbD$, and every
inser-\hspace{1cm}tion datum $v=(\mathrm{v},z,\zeta)$ with $z \in \mathring\bbD\setminus f(\bbD)$, the map
$V\to H$ given by $u\mapsto |f_*(u) \, v \rangle$ extends to a bounded map $H \to H$.
\end{defn}

\begin{defn}
A unitary VOA $V$ is \pantsregular\!\;-regular if\vspace{-2mm} for every pair of univalent maps $f,g:\bbD\to \bbD$\, satisfying $f(\bbD)\cup g(\bbD)\subset \mathring \bbD$\hspace{1.4cm} and\, $f(\bbD)\cap g(\bbD) = \emptyset$,\,
the\, map\, $V\otimes V\to H$ given by $u\otimes v\mapsto |f_*(u)\, g_*(v)\rangle$
extends to a bounded linear map $H \otimes H\to H$ (where  $H \otimes H$ denotes the completed Hilbert space tensor product).
\end{defn}

\begin{defn}\label{def: thin annulus with hole regularity}
A unitary VOA $V$ is \semidiamondregular\!\;-regular if\vspace{-2mm} for every pair of univalent maps $f,g:\bbD\to \bbD$\,\, satisfying\,\, $f(\bbD)\subset \mathring \bbD$\,\, and\hspace{1.7cm} $f(\bbD)\cap g(\bbD) = \emptyset$
the map $V\otimes V\to H$ given by $u\otimes v\mapsto |f_*(u)\,g_*(v)\rangle$
extends to a bounded linear map $H\otimes H\to H$.
\end{defn}

\begin{defn}\label{def: diamond-regularity}
A unitary VOA $V$ is \diamondregular\!\;-regular if\vspace{-2mm} for every pair of univalent maps $f,g:\bbD\to \bbD$ satisfying $f(\bbD)\cap g(\bbD) = \emptyset$,\hspace{1.5cm}
the\, map\, $V\otimes V\to H$\, given\, by\, $u\otimes v\mapsto |f_*(u)\,g_*(v)\rangle$
extends to a bounded linear map $H\otimes H\to H$.
\end{defn}

\begin{defn}\label{def: Intro Def 1.6}
A unitary VOA $V$ is \triangleregular\!\;-regular if\vspace{-2mm} for every pair of univalent maps $f,g:\bbD\to \bbD$ satisfying $f(\mathring\bbD)\cap g(\mathring\bbD) = \emptyset$,\hspace{1.2cm}
the map $V\times V\to H: (u,v)\mapsto |f_*(u)\,g_*(v)\rangle$
extends to a bounded bilinear map $H \times H \to H$.
\end{defn}

The above regularity conditions are related by the following easy implications:
\begin{equation}\label{eq: 6 regularity conditions}
\begin{tikzpicture}[baseline=-28]
\node (A) at (5,-2) {
\begin{tikzpicture}[scale=.4, baseline = -2]
\draw (0,0) circle (1);
\filldraw (.5,0) circle (.05);
\draw (135:1) 
.. controls ++(45:.5) and ++(90:.8) ..
(.1,0)
.. controls ++(-90:.8) and ++(-45:.5) ..
(-135:1);
\end{tikzpicture}\!\;-regular
};
\node (B) at (10,0) {
\begin{tikzpicture}[scale=.4, baseline = -2]
\draw (0,0) circle (1);
\draw (.4,0) circle (.3);
\draw (-.4,0) circle (.3);
\end{tikzpicture}\!\;-regular
};
\node (C) at (5,0) {
\begin{tikzpicture}[scale=.4, baseline = -2]
\draw (0,0) circle (1);
\draw (.5,0) circle (.2);
\draw (145:1) 
.. controls ++(55:.5) and ++(90:.8) ..
(.1,0)
.. controls ++(-90:.8) and ++(-55:.5) ..
(-145:1);
\end{tikzpicture}\!\;-regular
};
\node (D) at (0,0) {
\begin{tikzpicture}[scale=.4, baseline = -2]
\draw (0,0) circle (1);
\draw (155:1) 
.. controls ++(65:.5) and ++(90:.8) ..
(-.15,0)
.. controls ++(-90:.8) and ++(-65:.5) ..
(-155:1);
\draw (25:1) 
.. controls ++(115:.5) and ++(90:.8) ..
(.15,0)
.. controls ++(-90:.8) and ++(-115:.5) ..
(-25:1);
\end{tikzpicture}\!\;-regular
};
\node (E) at (0,-2) {
\begin{tikzpicture}[scale=.4, baseline = -2]
\draw (0,0) circle (1);
\draw (145:1) 
.. controls ++(55:.5) and ++(90:.8) ..
(0,.15) -- (0,-.15)
.. controls ++(-90:.8) and ++(-55:.5) ..
(-145:1);
\draw (35:1) 
.. controls ++(125:.5) and ++(90:.8) ..
(0,.15) -- (0,-.15)
.. controls ++(-90:.8) and ++(-125:.5) ..
(-35:1);
\end{tikzpicture}\!\;-regular
};
\node (F) at (10,-2) {
\begin{tikzpicture}[scale=.4, baseline = -2]
\draw (0,0) circle (1);
\filldraw (.65,0) circle (.05);
\draw (0,0) circle (.3);
\end{tikzpicture}%
\!\;-regular
};
\draw[double, dashed, dash pattern=on 2pt off 100pt, ->] (A) -- (F);
\draw[double, double distance =2, shorten >=2.7] (A) -- (F);
\draw[double, dashed, dash pattern=on 2pt off 100pt, ->] (B) -- (F);
\draw[double, double distance =2, shorten >=2.7] (B) -- (F);
\draw[double, dashed, dash pattern=on 2pt off 100pt, ->] (D) -- (C);
\draw[double, double distance =2, shorten >=2.7] (D) -- (C);
\draw[double, dashed, dash pattern=on 2pt off 100pt, ->] (C) -- (B);
\draw[double, double distance =2, shorten >=2.7] (C) -- (B);
\draw[double, dashed, dash pattern=on 2pt off 100pt, ->] (C) -- (A);
\draw[double, double distance =2, shorten >=2.7] (C) -- (A);
\draw[double, dashed, dash pattern=on 2pt off 100pt, ->] (E) -- (A);
\draw[double, double distance =2, shorten >=2.7] (E) -- (A);
\end{tikzpicture}
\end{equation}

\noindent In\vspace{-1mm} Section~\ref{sec: VOA to nets}, we show that every integrable (a.k.a. \integrable\!\;-regular) unitary VOA $V$ arises as the unitary VOA associated to a conformal net (Theorem~\ref{thm: AQFTlocal iff integrable}).
As a consequence, the result \cite[Thm 3.6 + Cor. A.1]{HenriquesTenerGenusZeroax} from our earlier work applies, and it follows that every integrable VOA is also automatically \diamondregular\!\;-regular.\vspace{-2.5mm}

In Section~\ref{Sec: diamond-regularity} of this paper, we also prove that 
\diamondregular\!\;-regular 
implies
\triangleregular\!\;-regular.
Hence, for a given unitary VOA $V$, the following\vspace{2mm} four conditions are all equivalent: 
\begin{equation}\label{eq: three equivalent regularity conditions}
\text{\begin{tikzpicture}[scale=.4, baseline = -2]
\draw (0,0) circle (1);
\draw (145:1) 
.. controls ++(55:.5) and ++(90:.8) ..
(0,.15) -- (0,-.15)
.. controls ++(-90:.8) and ++(-55:.5) ..
(-145:1);
\draw (35:1) 
.. controls ++(125:.5) and ++(90:.8) ..
(0,.15) -- (0,-.15)
.. controls ++(-90:.8) and ++(-125:.5) ..
(-35:1);
\end{tikzpicture}\!\;-regular}
\quad\Leftrightarrow
\quad
\text{\begin{tikzpicture}[scale=.4, baseline = -2]
\draw (0,0) circle (1);
\draw (155:1) 
.. controls ++(65:.5) and ++(90:.8) ..
(-.15,0)
.. controls ++(-90:.8) and ++(-65:.5) ..
(-155:1);
\draw (25:1) 
.. controls ++(115:.5) and ++(90:.8) ..
(.15,0)
.. controls ++(-90:.8) and ++(-115:.5) ..
(-25:1);
\end{tikzpicture}\!\;-regular}
\quad\Leftrightarrow
\quad
\text{\begin{tikzpicture}[scale=.4, baseline = -2]
\draw (0,0) circle (1);
\draw (.5,0) circle (.2);
\draw (145:1) 
.. controls ++(55:.5) and ++(90:.8) ..
(.1,0)
.. controls ++(-90:.8) and ++(-55:.5) ..
(-145:1);
\end{tikzpicture}\!\;-regular
}
\quad\Leftrightarrow
\quad
\text{\begin{tikzpicture}[scale=.4, baseline = -2]
\draw (0,0) circle (1);
\filldraw (.5,0) circle (.05);
\draw (135:1) 
.. controls ++(45:.5) and ++(90:.8) ..
(.1,0)
.. controls ++(-90:.8) and ++(-45:.5) ..
(-135:1);
\end{tikzpicture}\!\;-regular.
}\vspace{1mm}
\end{equation}
Finally, in Section~\ref{sec: Polynomial energy bounds},
we prove that the above conditions are equivalent to the following very compact condition: for all $u \in V$, the map $V \to H$ given by
\[
v \mapsto Y\big((\tfrac{1}{3})^{L_0}v,\tfrac23\big)u
\]
is bounded.
This is a special case of the maps considered in the definition of integrability, corresponding to the univalent map $f(z) = \tfrac13 z + \tfrac23$ and marked point $z=0$.

We conjecture that every unitary VOA satisfies the regularity conditions \eqref{eq: three equivalent regularity conditions}.\medskip

\begin{remark}\label{rem: BLVO intro}
The notion studied in \cite{GRACFT1,TenerGRACFT2,TenerGRACFT3} under the name `bounded localized vertex operators' involves a regularity condition which is a slight weakening of Definition~\ref{def: thin annulus with hole regularity}.
It is implied by Definition~\ref{def: thin annulus with hole regularity}, and easily seen to imply Definition~\ref{re-def: integrable VOA}, and is thus also equivalent to the four conditions listed in~\eqref{eq: three equivalent regularity conditions}.
\end{remark}

We highlight two of the above regularity conditions which we expect to be of particular interest and therefore deserve pronounceable names.
The condition 
of \diamondregular\!\;-regularity (Definition~\ref{def: diamond-regularity})\vspace{-1mm}
will play a central role in future work concerned\vspace{-2mm} with the construction of functorial CFTs,\vspace{-3mm} and, motivated by the topological equivalence
\begin{tikzpicture}[scale=.4, baseline = -2]
\draw (0,0) circle (1);
\draw (155:1) 
.. controls ++(65:.5) and ++(90:.8) ..
(-.15,0)
.. controls ++(-90:.8) and ++(-65:.5) ..
(-155:1);
\draw (25:1) 
.. controls ++(115:.5) and ++(90:.8) ..
(.15,0)
.. controls ++(-90:.8) and ++(-115:.5) ..
(-25:1);
\end{tikzpicture}
$\approx$\hspace{-3.5mm}
\begin{tikzpicture}[scale=.4, baseline = -2]
\node at (0,0) {$\diamondsuit$};
\draw (0,.4)
.. controls ++(90:1.5) and ++(0:1.5) ..
(.3,0);
\draw (0,-.4)
.. controls ++(-90:1.5) and ++(180:1.5) ..
(-.3,0);
\end{tikzpicture}\hspace{-3.5mm}
we call 
that condition 
$\diamondsuit$-regularity (`diamond-regularity').
Similarly, we\vspace{1mm} call Definition~\ref{def: Intro Def 1.6} $\triangle$-regularity (`triangle-regularity').

If $f:\bbD \to \bbD$ is a univalent map fixing the origin, then the condition of integrability concerns the operators $u \mapsto Y(v,z)f_*(u)$. This operator depends holomorphically on $z \in \mathring \bbD \setminus f(\bbD)$, and it is natural to consider its distributional boundary values.
We formulate a regularity condition on those distributional boundary values, called `bounded one-side-mollified smeared operators', and show that this last regularity condition is also equivalent to the ones listed in \eqref{eq: three equivalent regularity conditions}.
We spell out that condition.
For $f$ as above and $g\in C^\infty(S^1;\bbC)$,
the map 
\begin{equation}\label{eq: maps for bounded one-side-mollified smeared operators}
u\,\,\mapsto\,\, \int_{z\in S^1} g(z)\, Y(v,z)f_*(u) dz
\end{equation}
was shown in \cite{RaymondTanimotoTener22} to define an operator $V\to H$ 
(even though the individual maps $u\mapsto Y(v,z)f_*(u)$ being integrated do not define operators $V\to H$).
This is a priori only an unbounded operator.
We say that $V$ has \emph{bounded one-side-mollified smeared operators} (Definition~\ref{defn: bounded one side mollified}) if the operators \eqref{eq: maps for bounded one-side-mollified smeared operators} are bounded whenever the support of $g$ is disjoint from the image of $f$.

Taken together, the results of this article assert the equivalence of the following list of conditions on a unitary VOA:

\begin{thm*}[Thm~\ref{thm: regularity summary} in the body of the article]\label{thm: intro regularity summary}
   Let $V$ be a unitary VOA, and let $H$ be its Hilbert space completion. The following are equivalent:
\begin{enumerate}[a)]

\item
$V$ comes from a conformal net, as in \cite{HenriquesTenerWorms}.

\item $V$ is AQFT-local (Definition~\ref{def: AQFT local}).

\item $V$ is strongly local (\cite[Def. 6.7]{CKLW18}).

\item $V$ is integrable (Definition~\ref{re-def: integrable VOA}), i.e. $V$ is \begin{tikzpicture}[scale=.4, baseline = -2]
\draw (0,0) circle (1);
\filldraw (.5,0) circle (.05);
\draw (135:1) 
.. controls ++(45:.5) and ++(90:.8) ..
(.1,0)
.. controls ++(-90:.8) and ++(-45:.5) ..
(-135:1);
\end{tikzpicture}\!\;-regular.

\item $V$ satisfies Definition~\ref{def: thin annulus with hole regularity}, i.e. $V$ is \begin{tikzpicture}[scale=.4, baseline = -2]
\draw (0,0) circle (1);
\draw (.5,0) circle (.2);
\draw (145:1) 
.. controls ++(55:.5) and ++(90:.8) ..
(.1,0)
.. controls ++(-90:.8) and ++(-55:.5) ..
(-145:1);
\end{tikzpicture}\!\;-regular.

\item $V$ is $\diamondsuit$-regular (Definition~\ref{def: diamond-regularity}), i.e. $V$ is 
\begin{tikzpicture}[scale=.4, baseline = -2]
\draw (0,0) circle (1);
\draw (155:1) 
.. controls ++(65:.5) and ++(90:.8) ..
(-.15,0)
.. controls ++(-90:.8) and ++(-65:.5) ..
(-155:1);
\draw (25:1) 
.. controls ++(115:.5) and ++(90:.8) ..
(.15,0)
.. controls ++(-90:.8) and ++(-115:.5) ..
(-25:1);
\end{tikzpicture}\!\;-regular.

\item
$V$ is $\triangle$-regular (Definition~\ref{def: Intro Def 1.6}), i.e. $V$ is \begin{tikzpicture}[scale=.4, baseline = -2]
\draw (0,0) circle (1);
\draw (145:1) 
.. controls ++(55:.5) and ++(90:.8) ..
(0,.15) -- (0,-.15)
.. controls ++(-90:.8) and ++(-55:.5) ..
(-145:1);
\draw (35:1) 
.. controls ++(125:.5) and ++(90:.8) ..
(0,.15) -- (0,-.15)
.. controls ++(-90:.8) and ++(-125:.5) ..
(-35:1);
\end{tikzpicture}\!\;-regular.

\item
$V$ has bounded one-side-mollified smeared operators (Definition~\ref{defn: bounded one side mollified}).

\item $V$ has bounded localized vertex operators (\cite[Def.~4.7]{GRACFT1}).

\item
$\forall u \in V$ the map
$v \mapsto Y\big((\tfrac{1}{3})^{L_0}v,\tfrac23\big)u:V\to H$
is bounded.
\end{enumerate}
\end{thm*}

\paragraph*{AI statement.}
The results outside Section~\ref{sec: Polynomial energy bounds} were obtained without AI.
The results of Section~\ref{sec: Polynomial energy bounds} (concerning polynomial energy bounds) were obtained in conversation with ChatGPT Astra.
AI was also used for proofreading.
None of our text was written by AI.

\paragraph*{Acknowledgements.}
The second author was supported by ARC Discovery Project DP200 100067.
For the purpose of Open Access, the authors have applied a CC BY public copyright licence
to any Author Accepted Manuscript (AAM) version arising from this submission.

\section{Background}\label{sec: background}

The goal of this section is to review some background about von Neumann algebras, unbounded operators, vertex operator algebras and conformal nets.
We also review our recent result \cite{HenriquesTenerWorms} which states that for 
every conformal net $\cA$ 
with vacuum sector $H_0$, the space of finite-energy vectors of $H_0$ admits the structure of a unitary VOA.

\subsection{Von Neumann algebras and unbounded operators}\label{sec: vNA and unbdd}

We give a brief account of the basics of von Neumann algebras and unbounded operators.
For a somewhat less brief account in the same context, the interested reader may consult \cite[\S2.1-2.2]{CKLW18}, or the full details may be found in standard texts,  e.g. \cite[Ch. 5]{AnalysisNOW}.
Given a Hilbert space $H$, we denote by $B(H)$ the $*$-algebra of bounded linear operators on $H$.
A unital $*$-subalgebra $A\subset B(H)$ is called a \emph{von Neumann algebra} if it is closed in the strong operator topology, equivalently if it is closed in the weak operator topology on $B(H)$.
Given a $*$-subalgebra $A\subset B(H)$, its \emph{commutant} \[
A':=\{b\in B(H):ab=ba\; \forall a\in A\}
\]
is the set of operators that commute with $A$.
The famous von Neumann bicommutant theorem states that every von Neumann algebra satisfies $A = A''$, and that this condition is equivalent to $A$ being a von Neumann algebra. It is a well known fact that every von Neumann algebra is linearly spanned by its unitary elements.
It follows that the commutant of $A$ can be equivalently described as $A'=\{b\in B(H):ub=bu \,\, \forall u\in U(A)\}$, where $U(A)$ is the group of unitary elements of $A$.

A (densely defined) \emph{unbounded operator} on $H$ is a linear map $x:\cD\to H$ defined on some dense subspace $\cD\subset H$.
The operator $x$ is called \emph{closed} if its graph $\Gamma_x:=\{(\xi,x\xi): \xi \in \cD\}$ is a closed subspace of $H \oplus H$. 
It is called \emph{closable} if the closure $\overline{\Gamma_x}$ of its graph is the graph of some unbounded operator $\overline{x}$, called the \emph{closure} of $x$.
If $\tilde x$ is an unbounded operator with domain $\tilde \cD \subset \cD$ and $x|_{\tilde \cD} = \tilde x$, then we say that $x$ is an extension of $\tilde x$ and write $\tilde x \subset x$.
A subspace $\cD' \subset \cD$ is called a \emph{core} for a closed operator $x$ if the closure of the restriction of $x$ to $\cD'$ is again $x$. 

The \emph{adjoint} of an unbounded operator $x$ is the (possibly not densely defined) unbounded operator $x^*$ with domain the set of vectors $\xi \in H$ such that $\exists \eta \in H$ with $\ip{x \psi,\xi} = \ip{\psi,\eta}$ for all $\psi \in \cD$. The operator $x^*$ maps $\xi$ to $\eta$.
The adjoint $x^*$ is always closed, and $x$ is closable if and only if $x^*$ is densely defined, in which case $\overline{x} = x^{**}$.

Given two closed unbounded operators $x$ and $y$, with respective domains $\cD_x$ and $\cD_y$, their product $xy$ is the operator with domain $y^{-1}(\cD_x)$, defined by the obvious formula $(xy)(\xi):=x(y(\xi))$. The product of two closed unbounded operators need not be closed, and need not be densely defined.

If $b \in B(H)$ is a bounded operator and $x$ is a closed operator, then the product $xb$ is again closed.
Moreover, we have 
\begin{equation}\label{eqn: adjoint bounded times closed}
(bx)^* = x^*b^*.
\end{equation}
In general, however, for a pair of unbounded operators $x$ and $y$ such that $xy$ is densely defined, we only have 
\begin{equation}\label{eqn: adjoint product unbounded operators}
y^*x^* \subset (xy)^*.
\end{equation}

We say that a densely defined operator $x$ commutes with a bounded operator $b \in B(H)$ if $bx \subset xb$, i.e. $b$ leaves the domain $\cD$ of $x$ invariant, and the two operators commute on $\cD$.
If $\mathfrak A$ is a collection of closed, unbounded operators, then the commutant $\mathfrak A'$ consists of all bounded operators which commute with $\mathfrak A$ element-wise:
\[
\mathfrak A' = \{ b \in B(H) \, : \, bx \subset xb \, \forall x \in \mathfrak A\}.
\]
If $\mathfrak A$ is closed under taking adjoints, then $\mathfrak A'$ is a von Neumann algebra.
The von Neumann algebra $W^*(\mathfrak A)$ generated by $\mathfrak A$ is defined by
\[
W^*(\mathfrak A) := (\mathfrak A \cup \mathfrak A^*)''.
\]
We say that a closed operator $x$ is affiliated with a von Neumann algebra $A$ if $W^*(x) \subset A$, or equivalently if $A = W^*(A \cup \{x\})$.
One may check that $x$ and $b$ commute if and only if $x^*$ and $b^*$ do (see \cite[\S5.2.7]{AnalysisNOW}), from which the following standard fact immediately follows.

\begin{lem}\label{lem: commute strongly}
Let $b\in B(H)$, and let $\mathfrak A$ be a collection of closed unbounded operators on $H$. Then $b \in W^*(\mathfrak A)'$ if and only if $bx\subset xb$ and $b^*x\subset xb^*$ for all $x \in \mathfrak A$.
\end{lem}

We say that closed operators $x$ and $y$ \emph{strongly commute} if the von Neumann algebras $W^*(x)$ and $W^*(y)$ commute with each other. This implies $\overline{xy}=\overline{yx}$, but strong commutation is a strictly stronger condition (which is notoriously difficult to check).


\subsection{The semigroup of annuli and its representations}\label{sec: semigroup of annuli}

The Virasoro Lie algebra admits a completion
\[
\Vir := \textstyle \bigg\{\sum_{n\in \bbZ} a_n L_n+ kC \,\bigg|\, 
\begin{aligned}
&a_n, k \in \bbC\\[-1mm]
&\text{$a_n$ is rapidly decreasing as $|n|\to\infty$}
\end{aligned}
\bigg\}
\]
which is a \emph{Fr\'echet Lie algebra}.
Its Lie bracket is given by
\[
[L_m,L_n] = (m-n)L_{n+m} + \frac{C}{12} (m^3-m) \delta_{n+m,0}.
\]
Using the energy bounds of Goodman and Wallach \cite{GoWa85}, one may show that every positive energy unitary representation $(V,\pi)$ of the Virasoro algebra extends to a representation of the Virasoro Fr\'echet Lie algebra by unbounded operators acting on the Hilbert space completion $H$ of $V$ (see \cite[Prop. 4.16]{HenriquesTenerWorms}). 
The operator $X \in \Vir$ acts on $H$ as the closure of $\pi(X)$, regarded as an unbounded operator on $H$ with domain $V$, and by abuse of notation we denote this closure by $\pi(X)$ as well.

The real subalgebra
$\Vir_\bbR := \mathrm{Span}(\{L_n - L_{-n}, iL_n + iL_{-n}\}, iC)$ is the Lie algebra of a central extension of $\Diff(S^1)$. But $\Vir$ itself is not the Lie algebra of any Fr\'echet Lie group  \cite{SegalDef,Neretin90}.
There is however an interesting semigroup that can reasonably be said to integrate the Virasoro Fr\'echet Lie algebra. This semigroup is a central extension of the 
\emph{semigroup of annuli}, that we now describe.

Given a smooth Jordan curve $\gamma:S^1\to \bbC$ with winding number $1$, let us write $\mathrm{Int}(\gamma)\subset \bbC$ for the bounded component of $\bbC\setminus \gamma(S^1)$.

\begin{defn}\label{def: Ann}
The semigroup of annuli $\Ann$ is the set of equivalence classes of pairs of smooth Jordan curves $\varphi_{in},\varphi_{out}:S^1\to \bbC$ satisfying $\mathrm{Int}(\varphi_{in})\subseteq \mathrm{Int}(\varphi_{out})$. Here, $(\varphi_{in},\varphi_{out})\sim (\varphi'_{in},\varphi'_{out})$ if there exists a diffeomorphism $f:\bbC\to \bbC$ such that $f\circ \varphi_{in/out}=\varphi'_{in/out}$ and $f|_{\mathrm{Int}(\varphi_{out}) \setminus \overline{\mathrm{Int}(\varphi_{in})}}$ is holomorphic.
\end{defn}

Given an element $[(\varphi_{in},\varphi_{out})]\in \Ann$ we can form the ringed space $(A,\cO_A)$ given by $A:=\overline{\mathrm{Int}(\varphi_{out})} \setminus \mathrm{Int}(\varphi_{in})$, where $\cO_A$ is the sheaf of $\bbC$-valued functions that are continuous, smooth on the boundary, and holomorphic in the interior.
The data of the ringed space $A=(A,\cO_A)$ (without the chosen embedding $A\hookrightarrow \bbC$) together with the two boundary parametrizations $\varphi_{in/out}:S^1\to A$ is enough to uniquely specify an element of $\Ann$, and it is convenient to think of elements of $\Ann$ as such triples $(A,\varphi_{in},\varphi_{out})$.
We refer the reader to \cite[\S2]{HenriquesTener24ax} for the equivalence between these two descriptions of the semigroup of annuli.

In \cite[\S3]{HenriquesTener24ax}, we showed that $\Ann$ is a semigroup under the operation of \emph{conformal welding}, which we now describe.
Let $A_1, A_2\in \Ann$ be annuli with boundary parameterizations $\varphi_{in/out}^i:S^1 \to A_i$.
Then 
\[
A_1\cup_{S^1} A_2:= \text{pushout}(A_1\stackrel{\varphi_{in}^1}\longleftarrow S^1\stackrel{\varphi_{out}^2}\longrightarrow A_2),
\]
with the sheaf of rings $\cO_{A_1\cup_{S^1} A_2}$ given by
\[
\cO_{A_1\cup_{S^1} A_2}(U):=\big\{f:U\to \bbC\,\big|\,f|_{U\cap A_i}\in\cO_{A_i}(U\cap A_i),\,\text{\small for}\;i=1,2\big\},
\]
is again an annulus.
When equipped with the boundary parameterizations
$\varphi_{in}^2$ and $\varphi_{out}^1$,
it defines an element $A_1\cup A_2\in\Ann$ called the conformal welding of $A_1$ and $A_2$.

The group $\Diff(S^1)$ of orientation preserving diffeomorphisms of the standard circle is naturally embedded in $\Ann$.
A diffeomorphism $\varphi \in \Diff(S^1)$ corresponds to the completely thin annulus $S^1$ with outgoing boundary parametrized by the identity, and incoming boundary parametrized by $\varphi$.

The semigroup $\Ann$ is equipped with an involution $\dagger:\Ann \to \Ann$ which sends an annulus $A$ to the same annulus equipped with the opposite complex structure (i.e. the sheaf of rings given by $\cO_{A^\dagger}(U):=\{\bar f : f\in \cO_{A}(U)\}$).
The incoming and outgoing boundaries are exchanged, but the parametrisations remain the same. 
The involution satisfies $(A \cup B)^\dagger = B^\dagger \cup A^\dagger$.

A \emph{framing} of an annulus $A=(A, \varphi_{in},
\varphi_{out})$ is  a smooth surjective map
\[
h:S^1\times[0,1]\to A
\]
whose restriction to each $S^1\times\{t\}$ is an embedding, whose Jacobian determinant is non-negative, and which satisfies  $h|_{S^1\times\{0\}}=\varphi_{in}$ and $h|_{S^1\times\{1\}}=\varphi_{out}$.
By \cite[Cor.~4.17]{HenriquesTener24ax}, every annulus $A \in \Ann$ admits a framing.
Given a framing $h$ of $A$, we say that $A$ is the time-ordered exponential of the time-dependent complex-valued vector field $X(t):= -\frac{\partial_t h}{\partial_\theta h}|_{S^1 \times \{t\}}$, and we write
\[
A = \prod_{1 \ge t \ge 0} \Exp(X(t))\, dt.
\]

In our earlier paper \cite{HenriquesTener24ax}, we constructed a central extension
\begin{equation}\label{eq: anntc}
0\to \bbC^\times \times \bbZ \to \tAnn_c \to \Ann \to 0
\end{equation}
of the semigroup of annuli for each value of the central charge $c$.
Given an annulus $A \in \Ann$, a choice of framing specifies a lift $\underline{A}$ of $A$ to $\tAnn_c$, and we write
\[
\underline{A} = \prod_{1 \ge t \ge 0} \Exp(X(t))\, dt \,\in \tAnn_c
\]
where the time-dependent vector field $X(t)$ is as above.
A general element of $\tAnn_c$ can then be written as $\underline A =  z\cdot\prod_{1\ge t\ge 0} \Exp\big(X(t)dt\big)$ with $z\in \bbC^\times$.
The centrally extended semigroup $\tAnn_c$ is equipped with an involution $\dagger:\tAnn_c\to \tAnn_c$, covering the involution $\dagger$ on $\Ann$, given by:
\[
\Big(z\cdot\!\prod_{1\ge t\ge 0} \mathrm{Exp}(X(t)) dt\Big)^\dagger
:=
\bar z\cdot\!\prod_{1\ge t\ge 0} \mathrm{Exp}(-\overline{X(1-t)}) dt.
\]

We have shown in \cite{HenriquesTenerIntegratingax}
that every positive energy unitary representation $(V,\pi)$ of $\Vir$ with central charge $c$ (i.e. one where $C$ acts by the scalar $c$) integrates to a holomorphic $*$-representation of $\tAnn_c$, denoted again $\pi$, on the Hilbert space completion of $V$.
For $\underline A\in \tAnn_c$ represented 
as $\underline A =  z\cdot\prod_{1\ge t\ge 0} \Exp\big(X(t)dt\big)$, the definition in loc.~cit.~reads:
\begin{equation}\label{eq: def how annuli act}
\pi(\underline A)=\pi\Big(z\cdot\! \prod_{1\ge t \ge 0} \Exp( X(t)dt)\Big)
\,:=z\cdot\!\prod_{1\ge t \ge 0} \Exp\big(\pi(X(t))dt\big).
\end{equation}
Here, the time-ordered exponential in the right-hand side 
is, by definition, the value at $t=1$ of the solution of the evolution equation
$\tfrac d{dt} Y_t = \pi(X(t))Y_t$.
In the remainder of the article, we will usually write $\underline{A}$ instead of $\pi(\underline{A})$ for the operator associated to an annulus $\underline{A}\in \tAnn_c$, as the particular representation will typically be clear from context.

\begin{remark}
The central extension \eqref{eq: anntc} 
reduces to a central extension of $\Diff(S^1) \subset \Ann$ by $U(1)\times \bbZ$ which we denote by $\tDiff_c(S^1)$, and the representations of $\tAnn_c$ described in \eqref{eq: def how annuli act} restrict to unitary representations of $\tDiff_c(S^1)$.
\end{remark}

The semigroup of annuli admits an important sub-semigroup known as the \emph{semigroup of univalent maps}, which behaves in many respects like the Borel subgroup of an algebraic group.

\begin{defn}
The semigroup of univalent maps $\Univ$ is the set of holomorphic embeddings $f : \bbD \to \bbD$ (meaning the derivative of $f$ is non-zero everywhere, including on $\partial \bbD$);
the inclusion $\Univ \to \Ann$ sends a univalent map $f$ to the annulus
$A_f := \bbD \setminus f(\mathring{\bbD})$,
with boundary parametrisations $\varphi_{in} = f$ and $\varphi_{out} = \id$.
\end{defn}

Let $\tUniv$ denote the universal cover of $\Univ$.
Then the inclusion $\Univ \hookrightarrow \Ann$ uniquely lifts to an inclusion $\tUniv \hookrightarrow \tAnn_c$ \cite[\S4.2]{HenriquesTenerWorms}, and
the image of the central $\bbZ = Z(\tUniv)$ under that embedding singles out a canonical copy of $\bbZ$ inside the center $\bbC^\times\times \bbZ$ of $\tAnn_c$.
The quotient of $\tAnn_c$ by this central $\bbZ$ is denoted $\Ann_c$ and fits into a central extension
\begin{equation}\label{eq: 1st appearance of Annc}
0\to \bbC^\times \to \Ann_c \to \Ann \to 0.
\end{equation}
Similarly, the $\bbZ$-quotient of $\tDiff_c(S^1)\subset \tAnn_c$ is denoted $\Diff_c(S^1)$. It fits into a central extension $0\to U(1) \to \Diff_c(S^1) \to \Diff(S^1) \to 0$.

\begin{defn}\label{def:lifted annulus}
An element of $\Ann_c$ is called a \emph{lifted annulus}.
\end{defn}

The generator of $Z(\tUniv)$
is $e^{2\pi iL_0}$.
It follows that when $V$ is a representation of the Virasoro algebra where $L_0$ acts with integer spectrum, then the action \eqref{eq: def how annuli act} of $\tAnn_c$ on the Hilbert space completion of $V$ descends to an action of $\Ann_c$.
In particular, the underlying vector space $V$ of a unitary VOA is such a representation where $L_0$ acts with integer spectrum.

\subsection{Unitary vertex operator algebras}\label{sec: VOAs}

\begin{defn}\label{def: definition of N-graded VOA}
An $\mathbb N$-graded \emph{vertex operator algebra} (VOA) consists of a vector space $V = \bigoplus_{n=0}^\infty V(n)$ with $\dim(V(0))=1$, $\dim(V(n))<\infty$, two distinguished vectors $\Omega\in V(0)$ and $\nu\in V(2)$, and a \emph{state-field correspondence}
\[
v\,\,\mapsto\,\, Y(v,z)\in\End(V)[[z,z^{-1}]]
\] 
satisfying:
\begin{itemize}
\item For any vector $v\in V$, we have
$Y(\Omega,z)v=v$ and $Y(v,z)\Omega=v+\mathcal O(z)$.
\item (\emph{locality axiom}) $\forall u,v\in V$, the commutator $[Y(u,z),Y(v,w)]$ is killed by $(z-w)^N$ for $N>\!\!>0$.
\item The operators $L_n$ defined by
$\sum_{n\in \bbZ}L_nz^{-n-2} =Y(\nu,z)$ satisfy the Virasoro algebra relations: $[L_m,L_n]=(m-n)L_{m+n}+\tfrac c{12}(m^3-m)\delta_{m+n,0}$ for some scalar $c$.
\item $L_0$ is the grading operator
\item $Y(L_{-1}v,z)=\tfrac{d}{dz}Y(v,z)$.
\end{itemize}
The number $c$ is called the \emph{central charge} of the VOA.
\end{defn}

Given an $\mathbb N$-graded vertex operator algebra $V$, we write $\widehat V:= \prod_{n=0}^\infty V(n)$, and call it the \emph{algebraic completion} of $V$.

Let $\mathrm{Conf}_n(\mathbb C):=\{(z_1,\ldots,z_n)\in \bbC^n\,:\,z_i\neq z_j\}$.
Given a vertex algebra $V$ and a finite collection of vectors $v_1\ldots v_n\in V$, the expression $Y(v_1,z_1)\ldots Y(v_n,z_n)\Omega$ converges in $\widehat V$ when $|z_1|>\ldots>|z_n|$, and extends to a meromorphic $\widehat V$-valued function $\mathrm{Conf}_n(\mathbb C)\to \widehat V$ \cite[Prop. 3.5.1]{FHL93}.
We write
\begin{align}
\label{eq: (z_1,..., z_n) mapsto |v1(z1)...vn(zn)>}
\mathrm{Conf}_n&(\mathbb C)\,\to\, \widehat V
\\\notag
(z_1,\ldots, z_n) &\,\mapsto\, 
|v_1(z_1) \cdots v_n(z_n) \rangle
\end{align}
for that meromorphic extension.
The locality axiom implies that for any permutation $\sigma\in S_n$, 
we have
$|v_1(z_1) \cdots v_n(z_n) \rangle=|v_{\sigma(1)}(z_{\sigma(1)}) \cdots v_{\sigma(n)}(z_{\sigma(n)}) \rangle$.

\begin{defn}\label{def: unitary vertex operator algebra}
A \emph{unitary vertex operator algebra} is an $\mathbb N$-graded vertex operator algebra equipped with an inner product $\langle\,,\,\rangle:V\times V\to \bbC$ and an involution $\Theta:V\to V$, called the \emph{PCT involution}.
The involution $\Theta$ is an anti-linear VOA automorphism, and the inner product\footnote{The inner product in the LHS is a map $V\times\widehat V\to \bbC$, while the one in the RHS is a map $\widehat V\times V\to\bbC$.} satisfies 
\[
\big\langle v,Y(u,z)v'\big\rangle = \big\langle Y(u,z)^\dagger v,v'\big\rangle
\]
for all $u,v,v'\in V$, where
\begin{align}\label{eq: not: Y(v,z)^dagger}
Y(u,z)^\dagger\;\!:=&\;Y\big(\Theta\;\! e^{zL_1}(-z^{-2})^{L_0}u,\bar z^{-1}\big)\\
                        =&\;Y(e^{\bar zL_1}(-\bar z^{-2})^{L_0}\Theta u,\bar z^{-1}).\notag
\end{align}
We also require $\|\Omega\|=1$.
\end{defn}

\begin{rem}\label{rem: theta unique}
By \cite[Prop. 5.1]{CKLW18}, there is at most one PCT involution $\Theta$ compatible with a given inner product.
\end{rem}

\begin{rem}
For points $z_i\in \bbC$ satisfying $|z_i|<1$, 
the vectors \eqref{eq: (z_1,..., z_n) mapsto |v1(z1)...vn(zn)>} land in the Hilbert space completion $H\subset \widehat V$ of $V$ (see Proposition~\ref{prop: VOA insertions holomorphic in H}).
\end{rem}

The Virasoro operators $L_n$ for $n>0$ act locally nilpotently on $V$. The Lie algebra $\Vir_{\ge 0} := \spann\{L_n:n\ge 0\}$ therefore integrates to an action of the pro-algebraic group $\Aut(\bbC[[x]])$ on $V$, characterised by the equation
\begin{equation}\label{eqn: derivative of bar ft}
\tfrac{d}{dt}\, f_t v = ((\tfrac{d}{dt} f_t)\circ f_t^{-1})\partial_z \cdot f_t v
\end{equation}
%
%
%
for $v\in V$. Here, $f_t\in \Aut(\bbC[[x]])$ for $t\in (a,b)$ is a smooth one-parameter family of group elements, and the vector field $((\tfrac{d}{dt} f_t)\circ f_t^{-1})\partial_z$ is identified with a formal linear combination of $L_n$ for $n\ge 0$ via the correspondence $L_n \leftrightarrow z^{n+1}\partial_z$.

The antilinear PCT involution $\Theta:V\to V$ commutes with the operators $L_n$. The action of $\Aut(\bbC[[t]])$ together with $\Theta$ therefore assemble to an action on $V$ of the semidirect product
\[
\Aut_\bbR(\bbC[[x]]) = \Aut(\bbC[[x]])\rtimes \bbZ/2 = \left\{\parbox{8cm}{\centerline{Formal changes of coordinate that are either} \centerline{holomorphic, or anti-holomorphic}}\right\}.
\]
Following \cite[Ch. 6]{FrenkelBenZvi04}, given a point $z\in\Sigma$ in some Riemann surface, we define
\begin{equation}\label{eq: def V(z) number 2}
V(z) := V \times_{\Aut(\bbC[[x]])} \mathrm{Isom}(\cO_z(\Sigma),\bbC[[x]])
\end{equation}
where $\cO_z(\Sigma)$ denotes the formal completion at $z$ of the ring of holomorphic functions on $\Sigma$, and $\mathrm{Isom}(\cdot,\cdot)$ denotes $\bbC$-algebra isomorphisms.
This construction is functorial in the sense that
given a point $z\in \Sigma$ and a locally defined map $f:\Sigma\to \Sigma'$ to some other Riemann surface which is either holomorphic or anti-holomorphic and satisfies $f'(z)\ne0$, we have an induced map
\[
f_*:V(z) \to V(f(z)).
\]
The map $f_*$ is linear when $f$ is holomorphic, and anti-linear when $f$ is anti-holomorphic.

For $z=0\in \bbC$,
there is a canonical isomorphism between $V$ and $V(0)$ provided by the formula $v\mapsto (v,\mathrm{id}_{\bbC[[x]]})$, and it is convenient to identify these two vector spaces.
More generally, given $z\in \bbC$,
the linear map $V(0) \to V(z)$ induced by the map $\zeta\mapsto \zeta+z$ is an isomorphism, so all these vector spaces are canonically isomorphic to $V$. Nevertheless, it is useful to think of them as distinct vector spaces:
given $v\in V$, we shall write $v(z)\in V(z)$ for its image under the isomorphism
$V=V(0) \to V(z)$ induced by translation.

\subsection{Conformal nets}\label{sec: conformal nets}

Let $\Diff(S^1)$ be the group of orientation preserving diffeomorphisms of $S^1$, and let $\Mob:=\Aut(\bbD)\cong \mathit{PSU}(1,1)$ be its subgroup of M\"obius transformations.

\begin{defn}\label{def: definition of conformal net}
A \emph{conformal net} $\cA$ consists of:
\begin{itemize}
\item
A Hilbert space $H_0$ called the \emph{vacuum sector}.
\item
A unit vector $\Omega \in H_0$ called the \emph{vacuum vector}.
\item An assignment
\[
(I \subset S^1)\,\,\,\mapsto\,\,\, (\cA(I)\subset B(H_0))
\]
of a von Neumann algebra to every interval $I\subset S^1$.
\item
A strongly continuous representation $\Mob\to U(H_0)$, and a strongly continuous projective representation $\Diff(S^1)\to PU(H_0)$ extending the action of $\Mob$.
\end{itemize}
This data is required to satisfy:
\begin{itemize}
\item (Isotony) If $I \subset J$ then $\cA(I) \subset \cA(J)$.
\item (Locality) If $\mathring I \cap \mathring J = \emptyset$ then $[\cA(I),\cA(J)]=0$.
\item (Diffeomorphism covariance) 
The assignment $I \mapsto \cA(I)$ is $\Diff(S^1)$-equivariant, and if $\varphi\in \Diff(S^1)$ fixes $I$ pointwise then $\varphi$ acts as the identity on $\cA(I)$.
\item (Positivity of energy) The infinitesimal generator of rotations $L_0$ is required to have nonnegative spectrum.
\item (Vacuum) The vacuum vector $\Omega$ is invariant under $\Mob$, and cyclic for the joint actions of the algebras $\cA(I)$.
\item (Irreducibility) The vacuum vector is the unique (up to scalar) vector fixed by $\Mob$.
\end{itemize}
\end{defn}

\begin{rem}
As a consequence of \cite[Thm. 4.1]{HenriquesTenerGenusZeroax}, the eigenspaces of $L_0$ are necessarily finite-dimensional.
\end{rem}

We now describe a general procedure (first studied systematically in this context in \cite{CKLW18}) which takes as input a unitary vertex operator algebra $V$, satisfying a certain technical condition called \emph{AQFT-locality}, and produces a conformal net.
For $f \in C^\infty(S^1)$ and $v\in V$, let us define the corresponding \emph{smeared field} to be formally given by the formula
\begin{equation}\label{eqn: smeared field formula}
Y(v,f) = \int_{S^1} f(z) Y(z^{L_0}v,z) \frac{dz}{2\pi i z}.
\end{equation}
This is a priori a map $V\to \widehat V$, but it was shown in \cite{RaymondTanimotoTener22} (see also \cite{CKLW18} for the case of polynomial energy bounds) that this formula in fact defines a map from $V$ into its Hilbert space completion $H$, and moreover that this map is closable.

\begin{defn}\label{def: smeared field}
    The \textit{smeared field} $Y(v,f)$ is the closure of the map \eqref{eqn: smeared field formula} defined on $V \subset H$.
\end{defn}

The domain of the product $Y(v,f)Y(u,g)$ contains $V$, and when the two functions $f$ and $g$ have disjoint support the operators $Y(v,f)$ and $Y(u,g)$ commute in the sense that $Y(v,f)Y(u,g)$ and $Y(u,g)Y(v,f)$ agree as maps $V \to H$ (see \cite[Prop. 2.9]{RaymondTanimotoTener22}).
The question of whether $Y(v,f)$ and $Y(u,g)$ strongly commute (i.e. whether the von Neumann algebras generated by these operators commute) is a major open question. Unitary VOAs for which this is the case are called \emph{AQFT-local}:

\begin{defn}\label{def: AQFT local}
    A unitary VOA is called \textit{AQFT-local} if whenever $f,g \in C^\infty(S^1)$ have disjoint support, the von Neumann algebras $W^*(Y(v,f))$ and $W^*(Y(u,g))$ commute.  
\end{defn}

\begin{cons}\label{ex: CN from AQFT local VOA}
If $V$ is AQFT-local, then by \cite[Prop. 4.8]{RaymondTanimotoTener22} (proven first in \cite{CKLW18} under the assumption of polynomial energy bounds) the assignment
\begin{equation}\label{eqn: cn from smeared fields}
I \,\,\mapsto\,\, W^*\big\{ Y(v,f) : \mathrm{supp}(f) \subseteq I\big\} 
\end{equation}
defines a conformal net $\cA_V$ on the Hilbert space completion of $V$.
This conformal net is covariant for the representation of $\Diff(S^1)$ obtained by integrating the canonical representation of the Virasoro algebra associated with $V$.  
\end{cons}

\begin{rem}
In \cite{HenriquesTenerWorms}, we showed that every conformal net arises from the above construction;  we describe this result in more detail in Section~\ref{sec: CN --> VOA}.
\end{rem}

Given a conformal net $\cA$, with vacuum Hilbert space $H_0$, there is a corresponding \emph{coordinate-free conformal net} \cite[Prop. 4.3]{BartelsDouglasHenriques15}, denoted again $\cA$. It assigns von Neumann algebras to abstract intervals (no longer
subsets of $S^1$), and Hilbert spaces to
abstract discs.
Given an abstract interval $I$, the coordinate-free conformal net assigns to it the von Neumann algebra $\cA(I)$ whose elements are equivalence classes of pairs $(f,a)$ where $f:I\to S^1$ is an embedding, and $a\in \cA(f(I))$:
\[
\cA(I) := \big\{
(f,a)\,\big|\,f:I\hookrightarrow S^1,\, a\in \cA(f(I))
\big\}/\sim.
\]
Two pairs $(f,a)$ and $(f',a')$ are equivalent if there exists $\varphi\in \Diff(S^1)$ such that $\varphi\circ f=f'$ and $U_\varphi a U_\varphi^*=a'$ (where the projective representation $\Diff(S^1)\to PU(H_0)$ in Definition~\ref{def: definition of conformal net} maps $\varphi\mapsto[U_\varphi]$).
If $I\subset S^1$, then the two possible meanings of $\cA(I)$ are canonically identified via the bijection $a \leftrightarrow [(\id,a)]$.
Given a diffeomorphism $\varphi:I_1 \to I_2$, we have an associated isomorphism $\varphi_*:\cA(I_1) \to \cA(I_2)$\footnote{In \cite{HenriquesTenerWorms}, the map $\varphi_*$ was denoted $\cA(\varphi)$.}.

Similarly, given an abstract disc $D$, the coordinate free conformal net assigns to it a Hilbert space $H_0(D)$. Vectors in it are equivalence classes $(f,\xi)$ where $f:D\to \bbD$ is a biholomorphic map, and $\xi \in H_0$:
\begin{equation}\label{eq: H_0(D) def}
H_0(D) := \big\{
(f,\xi)\,\big|\,f:D\stackrel{\cong}\to \bbD,\, \xi \in H_0
\big\}/\sim.
\end{equation}
Two pairs $(f,\xi)$ and $(f',\xi')$ are equivalent if $\varphi:=f'\circ f^{-1}$ satisfies $U_\varphi(\xi)=\xi'$ (where $\Mob\to U(H_0)$ in Definition~\ref{def: definition of conformal net} maps $\varphi\mapsto U_\varphi$). For $I\subset \partial D$, the algebra $\cA(I)$ acts on $H_0(D)$ by $[(f,a)]{\cdot} [(f,\xi)]:=[(f,a\xi)]$.
Observe that we have a canonical identification $H_0 \cong H_0(\bbD)$ given by $\xi \mapsto (\mathrm{id},\xi)$, which is compatible with the actions of algebras $\cA(I)$.

By \cite[Thm 2.13, Prop. 4.3]{BartelsDouglasHenriques15} the assignments $I\mapsto \cA(I)$ and $D\mapsto H_0(D)$ are not only functorial with respect to orientation preserving maps, but also with respect to orientation reversing maps.
Given an orientation reversing diffeomorphism $\varphi:I_1\to I_2$, we have an associated $\bbC$-linear $*$-algebra anti-homomorphism\footnote{A different convention would be to assign to an orientation reversing diffeomorphism $\varphi:I_1\to I_2$ an anti-linear algebra homomorphism $\cA(I_1) \to \cA(I_2)$. The two conventions differ by an application of $*$.} $\varphi_*:\cA(I_1) \to \cA(I_2)$, and given an anti-holomorphic isomorphism $D_1\to D_2$ between two discs we have a corresponding anti-unitary $H_0(D_1) \to H_0(D_2)$.

If $D_1$ and $D_2$ are discs and $\varphi:\partial D_1 \to \partial D_2$ is an orientation-preserving diffeomorphism (not assumed to extend holomorphically to the disc $D_1$), then there exists a unique-up-to-scalar unitary
\[
U_\varphi:H_0(D_1) \to H_0(D_2)
\]
which \emph{implements} $\varphi$, in the sense that for every interval $I \subset \partial D_1$ and every $a \in \cA(I)$ we have
\[
U_\varphi a U_\varphi^* = \varphi_*(a).
\]
When $D_1 = D_2 = \bbD$, implementing unitaries are furnished by the projective representation $\Diff(S^1) \to PU(H_0)$ associated with the conformal net, and when $\varphi$ extends to a biholomorphic map $\varphi:D_1 \to D_2$, there is a canonical implementing unitary given by $U_\varphi(f,\xi) = (f \circ \varphi^{-1}, \xi)$; more generally, implementing unitaries for arbitrary $\varphi$ may be obtained by composing operators of the preceding two types.

Given an annulus \emph{without} boundary parametrizations, written as $A= D_{out}\setminus \mathring D_{in}$ for some discs $D_{in}\subset D_{out}$, then in 
\cite[Section~4.4]{HenriquesTenerWorms} we introduced a bounded operator
\begin{equation}\label{eqY}
Y_A:H_0(D_{in})\to H_0(D_{out})
\end{equation}
defined as follows.
Pick biholomorphic maps $f_{in} : D_{in} \to \bbD$ and $f_{out} : D_{out} \to \bbD$,
so that $f_{out}\circ f_{in}^{-1}\in \Univ$.
We then set
\[
Y_A\big([(f_{in}, \xi)]\big) := \big[\big(f_{out}, \pi(f_{out}\circ f_{in}^{-1}) \xi\big)\big],
\]
where $\pi:\Univ\subset \Ann_c\to B(H_0)$ is the action discussed in the last paragraph of Section~\ref{sec: semigroup of annuli}.
By \cite[Lem 4.15]{HenriquesTenerWorms}, the map $Y_A$ is injective with dense image.

\subsection{From conformal nets to unitary vertex operator algebras}\label{sec: CN --> VOA}

The main result of our recent paper \cite{HenriquesTenerWorms} states that every conformal net has an associated unitary vertex operator algebra.
A crucial lemma that makes this possible is \cite[Lemma 6.1]{HenriquesTenerWorms} according to which for every finite energy vector $v\in H_0$ and every pair of intervals $I,J\subset S^1$ whose interiors  cover $S^1$,
there exist $x\in \cA(I)$ and $y\in \cA(J)$ such that $v=x\Omega+y\Omega$.

The construction of the vertex algebra is somewhat involved; we provide an executive summary.
Given disjoint intervals $I_1,\ldots, I_n \subset \mathring\bbD$ and elements $x_j\in\cA(I_j)$, one first constructs a vector denoted $|x_1x_2 \cdots x_n \rangle\in H_0$. This is done by picking a sequence $D_1 \subset D_2 \subset \ldots \subset D_{n+1} = \bbD$ of disks with $I_j\subset \partial D_j$, setting $A_j:=D_j\setminus \mathring D_{j-1}$, and letting
\[
|x_1x_2 \ldots x_n\rangle
:= Y_{A_{n+1}}x_{n} \ldots Y_{A_3}x_2 Y_{A_2}x_1\Omega_1
\]
where $\Omega_1$ is the vacuum vector in $H_0(D_1)$, and 
$Y_{A_j}:H_0(D_{j-1})\to H_0(D_{j})$ are as in \eqref{eqY}.
Similarly, given an annulus $A\in \Ann$, a lift $\underline A\in\Ann_c$, a
collection of disjoint intervals $I_j \subset \mathring A$ and elements $x_j\in\cA(I_j)$, one constructs a bounded operator $\underline A[x_1x_2 \ldots x_n]:H_0\to H_0$.

Given points $z_1,\ldots z_n \in\mathring \bbD$ and finite energy vectors $v_i\in H_0$, the next step is to construct a vector denoted 
$|v_1(z_1) \ldots v_n(z_n) \rangle\in H_0$.
Pick $\varepsilon>0$ such that the $\varepsilon$-balls around $z_i$ do not overlap. By \cite[Lemma 6.1]{HenriquesTenerWorms}, $\varepsilon^{-L_0}v_i$ may be written as $\tilde x_i\Omega+\tilde y_i\Omega$
for suitable elements $\tilde x_i\in \cA(I)$, $\tilde y_i\in \cA(J)$ and intervals $I,J$ covering $S^1$.
Let $I_i,J_i\subset \mathring\bbD$ be the images of $I$ and $J$ under the map $\zeta\mapsto \varepsilon \zeta+ z_i$,
and let 
$x_i\in \cA(I_i)$, $y_i\in \cA(J_i)$ be the images of $\tilde x_i$ and $\tilde y_i$ under the corresponding map of algebras.
We then set
\[
|v_1(z_1) \ldots v_n(z_n) \rangle
:=
|x_1x_2x_3\ldots x_n \rangle
+
|y_1x_2x_3\ldots x_n \rangle
+
|x_1y_2x_3\ldots x_n \rangle
+
|y_1y_2x_3\ldots x_n \rangle
+
\ldots
\]
which is a sum of $2^n$ terms.
(This ends up agreeing with \eqref{eq: (z_1,..., z_n) mapsto |v1(z1)...vn(zn)>} for the VOA constructed from $\cA$.)
Similarly, given an annulus $A\in \Ann$, a lift $\underline A\in\Ann_c$, a
collection of points $z_i \in \mathring A$ plus local coordinates, and elements $v_i\in V$, one similarly defines a bounded operator $\underline A[v_1(z_1) \ldots v_n(z_n)]:H_0\to H_0$ as a sum of $2^n$ terms.
See \cite[\S6]{HenriquesTenerWorms} for more details.

With the above notions and notations in place, we can state the main results of \cite{HenriquesTenerWorms}:

\begin{thm}\label{thm: worms}
Let $\cA$ be a conformal net with vacuum Hilbert space $H_0$. Let $L_n$ be the Virasoro generators coming from the projective action of $\Diff(S^1)$ on $H_0$.
Then the maps
\[
Y(v,z)u := | v(z)u(0)
\rangle,
\]
the conformal vector $\nu := L_{-2}\Omega$,
and the involution $\Theta: H_0 \to H_0$ coming from the Bisognano-Wichmann theorem
equip the space $V\subset H_0$ of finite-energy vectors with the structure of a unitary vertex operator algebra.
Moreover:
\begin{itemize}
\item[i)] $Y(\nu,z) = \sum_{n \in \bbZ} L_n z^{-n-2}$ and $L_{-1}v = \frac{d}{dz} | v(z) \rangle\Big|_{z=0}$.
    \item[ii)] If $\cA$ is constructed from an AQFT-local unitary VOA $W$ as in Construction~\ref{ex: CN from AQFT local VOA}, then the identity map $W\stackrel{=}\to V$ is an isomorphism of unitary VOAs.
    \item[iii)] $V$ is AQFT-local and $\cA_V = \cA$. 
    In particular, the
    smeared fields $Y(v,f)$ are affiliated with local algebras $\cA(I)$ when $f$ is supported in $I$.
    \item[iv)] Let $A \subset \bbC$ be an annulus localised in an interval $I$, and let $\underline{A} \in \Ann_c$ be a lift. 
    Then for any $v_j \in V$ and distinct points $z_j \in \mathring A$ we have $\underline{A}[v_1(z_1) \cdots v_n(z_n)] \in \cA(I)$. 
    \item[v)] Let $A \subset \bbD \setminus \{0\}$ be an annulus whose outgoing boundary is the unit circle, parametrized by the identity map, and let $\underline{A} \in \Ann_c$ be a lift.
    Let $f \in C^\infty(S^1)$ be a function whose support is disjoint from $\partial^{in}A$.
    Then $Y(v,f)\underline{A}$ is a bounded operator.
    If $A$ is localised in an interval $I$ then this operator furthermore lies in $\cA(I)$.
    \end{itemize}
\end{thm}

\begin{rem}Theorem~\ref{thm: worms} was originally proven in \cite{HenriquesTenerWorms} under the additional assumption that the eigenspaces of $L_0$ were finite-dimensional. In \cite[Thm. 4.1]{HenriquesTenerGenusZeroax}, this assumption was shown to be redundant and automatically satisfied.
\end{rem}

\section{Discs and annuli with marked points}\label{sec: discs and annuli with marked points}
Let $V$ be a unitary VOA, and $H$ its Hilbert space completion.
The goal of this section is to construct certain vectors in $H$ associated to discs with point insertions, and certain (a priori unbounded) operators on $H$ associated to annuli with point insertions.

From the basic data of a VOA, we may associate to a collection of points $z_1,\ldots, z_n\in \mathring \bbD$ labelled by elements $v_1, \ldots, v_n \in V$ a vector
$| v_1(z_1) \ldots v_n(z_n) \rangle_\bbD$ in $H$.
In this section, we upgrade this construction to the more general situation where $\bbD$ is replaced by an abstract disc (a Riemann surface equivalent to $\bbD$) equipped with a parametrisation of its boundary by $S^1$, together with an extra piece of data called a \emph{lift} of the disc (analogous to lifted annuli, c.f.~Definition~\ref{def:lifted annulus}).
Let $\underline D$ be a lifted disc with underlying disc $D$, and let $z_1, \ldots, z_n \in \mathring D$ be points.
Recall from \eqref{eq: def V(z) number 2} that to each such point $z_j$ there is a corresponding vector space $V(z_j)$ which is isomorphic (but not canonically isomorphic) to $V$.\footnote{Every holomorphic map $f:U\to D$ satisfying $f(0)=z$ and $f'(0)\ne0$ defined on a (formal) neighborhood $U$ of $0 \in \bbC$ induces an isomorphism $f_*:V\to V(z)$.}
Given vectors $v_1, \ldots, v_n$ with $v_j \in V(z_j)$, we will construct in Section~\ref{sec: Discs with point insertions} a corresponding vector
\[
| v_1 \cdots v_n \rangle_{\underline{D}} \in H
\]
in the Hilbert completion of $V$.

Consider now a lifted annulus $\underline A \in \Ann_c$ along with marked points $z_1,\ldots, z_n\in \mathring A$ labelled by vectors $v_j \in V(z_j)$.
In Section~\ref{sec: annuli with point insertions}, we associate to this data a closable operator $\underline{A}[v_1  \cdots v_n]$ on $H$.
By definition, these operators satisfy 
\[
\underline{A}[v_1 \cdots v_n] | u_1 \cdots u_m\rangle _{\underline{D}} = | v_1  \cdots v_n \, u_1 \cdots u_m\rangle_{\underline{A} \cup \underline{D}},
\]
where $\underline{A} \cup \underline{D}$ is the lifted disc obtained via conformal welding (c.f.~Definition~\ref{def:lifted discs}).

\subsection{Lifted discs}\label{subsec: lifted discs}

There is a fruitful analogy where one thinks of the semigroup of annuli as analogous to a complex algebraic group $G$.
In that analogy, the role of the Borel subgroup is played by the semigroup of univalent maps, and
the analog of the flag manifold $G/B$ is the \emph{universal Teichm\"uller space} $\cT=\Ann/\Univ$.

Let us define a \emph{disc} to be a Riemann surface with boundary $D$ which is equivalent to the standard unit disc $\bbD$ (i.e.,~$D$ is a ringed space isomorphic to $(\bbD,\cO_{\bbD})$, where $\cO_{\bbD}$ is the sheaf of $\bbC$-valued functions on $\bbD$ that are continuous, smooth on the boundary, and holomorphic in the interior).
A \emph{disc with parametrised boundary} is a disc $D$ equipped with an orientation preserving diffeomorphism $S^1\to\partial D$.

\begin{defn}
The ($C^\infty$ version of the) \emph{universal Teichm\"uller space} $\cT$ is the set of isomorphism classes of discs with parametrised boundary.
\end{defn}

The semigroup of annuli acts on the universal Teichm\"uller space by conformal welding (c.f. \cite[\S3]{HenriquesTener24ax}), and the map
\begin{equation}\label{eq: action of Ann on T}
\Ann\to\cT:A\mapsto A\cup\bbD
\end{equation}
identifies $\cT$ with the quotient $\Ann/\Univ$ (the quotient of $\Ann$ by the equivalence relation generated by $A\cup B\sim A$, for all $B\in \Univ$).

\begin{defn}\label{def:lifted discs}
The quotient space
\[
\cT_c\,:=\,\Ann_c/\Univ. 
\]
is a $\bbC^\times$-torsor over the universal Teichm\"uller space $\cT$.
Its elements are called \emph{lifted discs}.
\end{defn}
Since the action of $\Ann_c$ on $\cT_c$ covers the action by conformal welding of $\Ann$ on $\cT$, we shall denote that action by the same symbol:
given $\underline A\in\Ann_c$ and $\underline{D}\in \cT_c$, we write $\underline A\cup \underline{D}\in \cT_c$ for the result of $\underline A$ acting on $\underline{D}$.
We shall also abuse notation and write $\bbD\in\cT_c$ for the standard lift of the standard disc $\bbD\in\cT$ (the image of $1\in\Ann_c$ under the quotient map $\Ann_c\to\cT_c$).

Given a lifted disc $\underline{D}\in \cT_c$ with underlying disc $D$, and given an embedding $f:\bbD\to D$, there is a unique lift $\underline A \in \Ann_c$ of 
$A:=D\setminus f(\mathring \bbD)$ that satisfies $\underline A \cup \bbD = \underline{D}$. 
We write $\underline{D}\setminus f(\bbD)$ for this unique element of $\Ann_c$ so that,
by definition, we have
\[
(\underline{D}\setminus f(\bbD))\cup \bbD \,=\, \underline{D}.
\]

\begin{defn}
A \emph{sphere} is a Riemann surface $P$ isomorphic to $\bbC\bbP^1$.
A disc $D\subset P$ is a \emph{round disc} if there exists an isomorphism $f:P\to \bbC \bbP^1$ such that
$f(\partial D)=S^1$ (the image of the unit circle under the natural inclusion $\bbC\hookrightarrow \bbC \bbP^1$).
\end{defn}
Let ${\cT\;\!^\dagger}$ be the set of isomorphism classes of discs equipped with an orientation \emph{reversing} diffeomorphism from $S^1$ to their boundary.
For $D\in \cT$, we denote by $D^\dagger\in{\cT\;\!^\dagger}$ that same manifold, with same boundary parametrisation, but opposite complex structure.

\begin{defn}\label{def: geometric inner product of discs}
Given lifted discs $\underline{D}_1,\underline{D}_2 \in \cT_c$, with underlying discs $D_1$ and $D_2$, their \emph{geometric inner product} $\langle\underline{D}_1,\underline{D}_2\rangle\in\bbC^\times$ is the scalar characterised in the following two equivalent ways.
Let $P = D_2^\dagger \cup D_1$.
\begin{itemize}
\item Pick an embedding $f:\bbD\to D_1$ whose image in $P$ is a round disc.
Then we have
\begin{equation}\label{eq: geom inner prod (1)}
\big(\underline{D}_1\setminus f(\bbD)\big)^\dagger \cup \underline{D}_2 = 
\overline{\langle\underline{D}_1,\underline{D}_2\rangle} \cdot \bbD
\end{equation}
\item Pick an embedding $g:\bbD \to D_2$ whose image in $P$ is a round disc.
Then we have
\begin{equation}\label{eq: geom inner prod (2)}
\big(\underline{D}_2 \setminus g(\bbD)\big)^\dagger \cup \underline{D}_1 = \langle\underline{D}_1,\underline{D}_2\rangle \cdot \bbD .
\end{equation}
\end{itemize}
\end{defn}
To see that \eqref{eq: geom inner prod (1)} and \eqref{eq: geom inner prod (2)} are equivalent 
(hence independent of $f$ and $g$), pick $f:\bbD \to D_1$ and $g:\bbD\to D_2$ as above. The annulus 
$A:=(D_1\setminus f(\bbD))^\dagger \cup (D_2 \setminus g(\bbD))$ is a sphere minus two round discs
(it belongs to $\Mob_\bbC:=\Univ\cap\Univ^\dagger$), and thus admits a canonical lift $\underline{A}$ to $\Ann_c$. We
then have:
\begin{align*}
&
(\underline{D}_1\setminus f(\bbD))^\dagger \cup \underline{D}_2 = \overline{\langle\underline{D}_1,\underline{D}_2\rangle} \cdot \bbD.
\\\Leftrightarrow\,\,\,\, &
(\underline{D}_1 \setminus f(\bbD))^\dagger \cup (\underline{D}_2\setminus g(\bbD)) \cup \bbD = \overline{\langle\underline{D}_1,\underline{D}_2\rangle} \cdot \underline{A} \cup \bbD
\\\Leftrightarrow\,\,\,\, &
(\underline{D}_1 \setminus f(\bbD))^\dagger \cup (\underline{D}_2\setminus g(\bbD)) = \overline{\langle\underline{D}_1,\underline{D}_2\rangle} \cdot \underline{A}
\\\Leftrightarrow\,\,\,\, &
(\underline{D}_2 \setminus g(\bbD))^\dagger \cup (\underline{D}_1\setminus f(\bbD)) = \langle\underline{D}_1,\underline{D}_2\rangle \cdot \underline{A}^\dagger
\\\Leftrightarrow\,\,\,\, &
(\underline{D}_2 \setminus g(\bbD))^\dagger \cup (\underline{D}_1\setminus f(\bbD)) \cup \bbD = \langle\underline{D}_1,\underline{D}_2\rangle \cdot \underline{A}^\dagger \cup \bbD
\\\Leftrightarrow\,\,\,\, &
(\underline{D}_2 \setminus g(\bbD))^\dagger \cup \underline{D}_1 = \langle\underline{D}_1,\underline{D}_2\rangle \cdot \bbD.
\end{align*}
As a consequence of the equivalence between \eqref{eq: geom inner prod (1)} and \eqref{eq: geom inner prod (2)}, the geometric inner product is hermitian:
\[
\langle \underline{D}_1, \underline{D}_2 \rangle \,=\,
\overline{\langle \underline{D}_2, \underline{D}_1 \rangle}.
\]
\begin{lem}
Let $\underline{D}_1$, $\underline{D}_2$ be lifted discs, and let $\underline{A}$ be a lifted annulus.
Then
\[
\langle \underline{A} \cup \underline{D}_2, \underline{D}_1 \rangle = \langle \underline{D}_2, \underline{A}^\dagger \cup \underline{D}_1 \rangle.
\]
\end{lem}
\begin{proof}
Let $A$ be the underlying annulus of $\underline A$, and $D_1$, $D_2$ be the underlying discs of $\underline{D}_1$ and $\underline{D}_2$.
Pick an embedding $f:\bbD \to D_1$ whose image in $D_1^\dagger\cup A \cup D_2$ is a round disc.
The geometric inner products satisfy
\begin{gather*}
\big(\underline{D}_1 \setminus f(\bbD)\big)^\dagger \cup \underline{A} \cup \underline{D}_2 = \langle \underline{A} \cup \underline{D}_2, \underline{D}_1\rangle \cdot \bbD,
\\
\big((\underline{A}^\dagger \cup\underline{D}_1) \setminus f(\bbD)\big)^\dagger \cup  \underline{D}_2 = \langle \underline{D}_2, \underline{A}^\dagger\cup \underline{D}_1\rangle \cdot \bbD.
\end{gather*}
Since $(\underline{A}^\dagger \cup\underline{D}_1) \setminus f(\bbD) =\underline{A}^\dagger\cup(\underline{D}_1 \setminus f(\bbD))$, the desired equality follows.
\end{proof}

\subsection{Discs with point insertions}
\label{sec: Discs with point insertions}




Let $V$ be a unitary VOA with Hilbert space completion $H$, and algebraic completion $\widehat V$.
Given elements $v_1, \ldots, v_n\in V$, it is a standard fact in VOA theory \cite[Prop. 3.5.1]{FHL93} that the expression $Y(v_1,z_1) \ldots Y(v_n,z_n)\Omega$  is the power series expansion in the domain $\abs{z_1} > \abs{z_2} > \cdots > \abs{z_n}$ of a holomorphic function $\Conf_n(\bbC) \to \widehat V$, where $\Conf_n(\bbC):= \{(z_i) \in \bbC^n : z_i \ne z_j\}$.
We write this function as $| v_1(z_1) \cdots v_n(z_n) \rangle_{\widehat V}$, and note that it is independent of the ordering of the pairs $(v_j,z_j)$ by loc. cit.

\begin{prop}\label{prop: VOA insertions holomorphic in H}
If $z_1, \ldots, z_n$ are distinct points in the open unit disc $\mathring{\bbD}$, then the vector $| v_1(z_1) \cdots v_n(z_n) \rangle_{\widehat V}$ lies in $H \subset \widehat V$.
The induced map $\Conf_n(\mathring{\bbD}) \to H$ is holomorphic, and does not depend on the ordering of the pairs $(v_j,z_j)$.
\end{prop}
\begin{proof}
We first show that $| v_1(z_1) \cdots v_n(z_n) \rangle_{\widehat V}$ lands in $H \subset \widehat V$.
Observe that the formal power series corresponding to
\[
\langle Y(v_1,z'_1) \ldots Y(v_n,z'_n)\Omega, Y(v_1,z_1) \ldots Y(v_n,z_n)\Omega\rangle
\]
converges absolutely when $1>|z_1| > \ldots > |z_n|\ge 0$ and $1>|z'_1| > \ldots > |z'_n|\ge 0$  because it is equal to the series 
\[
\langle 
Y(v_n,z_n)^\dagger\ldots
Y(v_1,z_1)^\dagger
Y(v_1,z'_1) \ldots
Y(v_n,z'_n)\Omega, \Omega\rangle
\]
(where $Y(v_i,z_i)^\dagger$ is as in \eqref{eq: not: Y(v,z)^dagger}),
which converges absolutely by VOA theory \cite[Prop. 3.5.1]{FHL93}. 
Setting $z_i=z'_i$, we learn that the series defining
\[
\big\| Y(v_1,z_1) \ldots Y(v_n,z_n)\Omega \big\|^2
\]
converges absolutely for $1>|z_1| > \ldots > |z_n|\ge 0$.
Therefore $|v_1(z_1) \cdots v_n(z_n) \rangle_{\widehat V} \in H$.

Let $p(z_1, \ldots, z_n) = \prod_{1\le i<j\le n}(z_i-z_j)^N$ for $N$ large enough so that
\begin{equation}\label{eqn: power series for n insertions}
p(z_1, \ldots, z_n) Y(v_1,z_1) \ldots Y(v_n,z_n)\Omega
\end{equation}
is a power series in the $z_i$ (as opposed to a Laurent series).
This power series converges in $H$ for $1>|z_1| > \ldots > |z_n|\ge 0$.
It therefore converges in $H$ in the multidisc $|z_i|<1$.
It follows that $p(z_1, \ldots, z_n) |v_1(z_1) \cdots v_n(z_n) \rangle_{\widehat V}$ defines a holomorphic map $\mathring{\bbD}^n \to H$, and thus $|v_1(z_1) \cdots v_n(z_n) \rangle_{\widehat V}$ furnishes a holomorphic map $\Conf_n(\mathring{\bbD}) \to H$.
This map is symmetric in the $(v_j,z_j)$ by the corresponding property of $|v_1(z_1) \cdots v_n(z_n) \rangle_{\widehat V}$.
\end{proof}

\begin{defn}\label{def: | v_1(z_1) cdots v_n(z_n) rangle}
Given $u_1, \ldots, u_n \in V$, we write $| u_1(z_1) \cdots u_n(z_n) \rangle$ for the holomorphic function $\Conf_n(\mathring{\bbD}) \to H$ provided by Proposition~\ref{prop: VOA insertions holomorphic in H}.
Alternatively, given $(z_1, \ldots, z_n)\in \Conf_n(\mathring{\bbD})$, and
$v_1\in V(z_1)$, $\ldots$, $v_n\in V(z_n)$, we write
\[
| v_1 \cdots v_n \rangle \in H
\]
for the vector $| u_1(z_1) \cdots u_n(z_n)\rangle$,
where $u_j \in V$ is the preimage of $v_j\in V(z_j)$ under the isomorphism $V=V(0)\to V(z_j)$ induced by translation. 
\end{defn}

\begin{remark}
Recall that $u(z)\in V(z)$ denotes the image of $u\in V$ under the isomorphism
$V=V(0) \to V(z)$ induced by translation and
note that given $u_1, \ldots, u_n \in V$ and $(z_1, \ldots, z_n)\in \Conf_n(\mathring{\bbD})$,
the two possible meanings for $| u_1(z_1) \cdots u_n(z_n) \rangle \in H$ agree.
\end{remark}

We will demonstrate below (Proposition~\ref{prop: covariance for univ maps}) that the functions $| v_1(z_1) v_2(z_2) \cdots v_n(z_n) \rangle$ transform appropriately under univalent transformations of the standard disc, but we first require the following technical lemmas.
Recall that a vector $\xi \in H$ is a \emph{smooth vector for $L_0$} if $\xi$ lies in the domain of $L_0^k$ for all $k=1,2,\ldots$.
We denote the smooth vectors by $H^\infty\subset H$, and equip $H^\infty$ with the Fr\'echet topology induced by the seminorms $\xi \mapsto \norm{L_0^k\xi}$, for $k=0,1,2,\ldots$.

\begin{lem}\label{lem: voa insertions are smooth vectors}
For any distinct points $z_1, \ldots, z_n \in \mathring \bbD$ and $v_j \in V$, we have  $| v_1(z_1) \cdots v_n(z_n)\rangle \in H^\infty$, and this function is holomorphic in the $z_j$ as a map into the Fr\'echet space $H^\infty$.
\end{lem}
\begin{proof}
We must show that the vectors $| v_1(z_1) \cdots v_n(z_n)\rangle$ lie in the domain of the operator $L_0^k$ for all $k=1,2,\ldots$, and moreover that the expressions $L_0^k | v_1(z_1) \cdots v_n(z_n)\rangle$ are $H$-valued holomorphic functions.
Recall that when $\abs{z_1} > \cdots > \abs{z_n}$ we have
\[
| v_1(z_1) \cdots v_n(z_n)\rangle = Y(v_1, z_1) \cdots Y(v_n, z_n) \Omega.
\]
A priori, the expression $L_0 | v_1(z_1) \cdots v_n(z_n)\rangle$ only defines a vector in $\widehat V$.
However, the $L_0$-commutator formula for a VOA asserts that
\[
[L_0, Y(v,z)] = z Y(L_{-1}v,z) + Y(L_0v,z),
\]
and it follows that $L_0 | v_1(z_1) \cdots v_n(z_n)\rangle$ may be written as a finite sum of terms of the form $z_1^{m_1} \cdots z_n^{m_n} | v_1'(z_1) \cdots v_n'(z_n)\rangle$.
It follows by induction that $L_0^k | v_1(z_1) \cdots v_n(z_n)\rangle$ may also be written as a finite sum of such terms,
and as we have shown that such expressions define holomorphic maps with values in $H$, we are done.
\end{proof}

Given $z\in \bbC$, recall the notation $V(z)$ from \eqref{eq: def V(z) number 2}, and recall that
the isomorphism $V = V(0) \to V(z)$ induced by the translation is denoted $v\mapsto v(z)$.
Let us define $L_n^{(z)}:V(z)\to V(z)$ to be the conjugates of the standard Virasoro generators $L_n:V\to V$ under the above isomorphism $V \cong V(z)$.

Given a point $z\in \bbC$ and a holomorphic vector field $X$ defined on some open neighbourhood of $z$, with power series expansion $X=\sum_{m=-1}^\infty a_m (\zeta-z)^{m+1}\tfrac{\partial}{\partial \zeta}$, we define the action\footnote{We equip the vector space of holomorphic vector fields with the Lie algebra structure afforded by minus the usual Lie bracket of vector fields. That is the Lie algebra structure which is compatible with the usual left-right convention for composition of diffeomorphisms.} of $X$ on $V(z)$ by the formula
\begin{equation}\label{eq: action on V(z)}
X \cdot v := \sum_{m=-1}^\infty a_m L_m^{(z)} v.
\end{equation}

If $X$ is a vector field which is smooth on $\bbD$ and holomorphic on $\mathring \bbD$, then the action of $X$ on $V(0)$ agrees with the standard Virasoro action of $X$ on $V$.
By Lemma~\ref{lem: voa insertions are smooth vectors} and the energy bounds of Goodman-Wallach \cite[\S2]{GoWa85}, vectors $|v(z)\rangle$ lie in the domain of $X$ when $\abs{z} < 1$. One may show that $X|v(z)\rangle = |X\cdot \big(v(z)\big)\rangle$.
Indeed, we have the following stronger statement for multiple insertions.
\begin{lem}\label{lem: action of Vir on voa insertions}
Let $X$ be a smooth vector field on $\bbD$, holomorphic in the interior.
Let $z_1, \ldots, z_n \in \mathring \bbD$ be distinct points, and let $v_i \in V(z_i)$. We then have
\begin{equation}\label{eqn: X on multiple insertions}
X\cdot |v_1 \cdots v_n \rangle = \sum_{j=1}^n |v_1 \cdots (X\cdot v_j) \cdots v_n\rangle,
\end{equation}
where $X\cdot v_j$ is as in \eqref{eq: action on V(z)}.
\end{lem}
\begin{proof}
Write $X=\sum_{m\ge-1}a_m z^{m+1}\partial_z$. Using the notation introduced in \eqref{eq: action on V(z)}, the equation \eqref{eqn: X on multiple insertions} reads:
\[
\sum a_m L_m | v_1(z_1) \cdots v_n(z_n) \rangle
=
\sum_{m\ge -1} a_m
\sum_{j=1}^n | v_1(z_1) \cdots (z^{m+1}\partial_z \cdot v_j)(z_j) \cdots v_n(z_n) \rangle.
\]
The sum on the left-hand side converges because $| v_1(z_1) \cdots v_n(z_n) \rangle \in H^\infty$ by Lemma~\ref{lem: voa insertions are smooth vectors}, and the representation of $\Vir$ on $H^\infty$ is continuous.
Each summand in the right-hand side lives in the finite-dimensional vector space
\[
\spann_{m\ge -1}\{| v_1(z_1) \cdots L_m v_j(z_j) \cdots v_n(z_n) \rangle\}
\]
and is visibly convergent there.
We are therefore reduced to showing that
\[
L_m \cdot | v_1(z_1) \cdots v_n(z_n) \rangle
=
\sum_{j=1}^n | v_1(z_1) \cdots (z^{m+1}\partial_z \cdot v_j)(z_j) \cdots v_n(z_n) \rangle.
\]
By holomorphicity, it suffices to consider the case when $|z_1| > \cdots > |z_n|$.
In this case, the desired equality is
\begin{align*}
L_m &Y(v_1,z_1)Y(v_2,z_2) \cdots Y(v_n,z_n) \Omega\\
&=
\sum_{j=1}^n Y(v_1,z_1)Y(v_2,z_2) \cdots Y(\sum_{k=0}^{m+1} \binom{m+1}{k}z_j^k L_{m-k}v_j,z_j) \cdots Y(v_n,z_n)\Omega
\end{align*}
for $m \ge -1$, which follows from the commutator formula for vertex algebras (see \cite[Eqn. (4.6.8)]{Kac98}).
\end{proof}

Recall from \eqref{eqn: derivative of bar ft} that for every smooth one-parameter family of local diffeomorphisms $\{f_t\}_{t\in(a,b)}$
of the form $f_t(z)=\sum_{i\ge 1} c_i(t)z^i$, and every $v\in V$, we have
\[
\tfrac{d}{dt}\, f_t v = ((\tfrac{d}{dt}f_t)\circ f_t^{-1})\partial_z \cdot f_t v.
\]
The next lemma establishes a variant of the above equation where the diffeomorphisms are no longer required to fix the origin:

\begin{lem} \label{lem: differentiating VOA insertions}
Let $z_1,\ldots, z_n\in\mathring{\bbD}$ be points, and
let $(a,b)\to\mathring{\bbD}:t\mapsto w(t)$ be a smooth path depending on some real parameter $t$.
Assume that for every $t\in(a,b)$ the points $z_1,\ldots, z_n$ and $w(t)$ are all distinct.
For each $t$ let $f_t$ be a local coordinate at $w(t)$, i.e. a map of the form 
$f_t(z)=w(t)+\sum_{i\ge 1} c_i(t)z^i$, with $c_1(t)\neq0$, and assume that each coefficient $c_i(t)$ depends smoothly on $t$.
\\\indent
Fix $v_i\in V(z_i)$ and $v_0\in V$. Then we have
\begin{equation}\label{eq: differentiability with values in H}
\tfrac{d}{dt}\, \big| {f_t}_*(v_0) \, v_1 \ldots v_n \big\rangle
=  
\big| \Big(
((\tfrac{d}{dt}f_t)\circ f_t^{-1})\partial_z
\cdot {f_{t}}_*(v_0)\Big) \, v_1 \ldots v_n \big\rangle.
\end{equation}
\end{lem}

%

\begin{proof}
Let $\bar f_t := f_t - w(t)$, so that $f_t = \bar f_t + w(t)$.
Recall that ${f_t}_*(v_0) = (\bar f _t v_0)(w(t))$, and note that the vector space $\Vir_{\ge 0} v_0$ in which $\bar f_t v_0$ lives is finite-dimensional.
By Proposition~\ref{prop: VOA insertions holomorphic in H}, for every vector $u \in \Vir_{\ge 0} v_0$, the expression 
\[
| u(w(t)) v_1(z_1) \ldots v_n(z_n) \rangle \in H
\]
is smooth as an $H$-valued function of $(t,z_1, \ldots, z_n)$, and holomorphic in the $z_j$.
It follows that the same is true of the left-hand side of \eqref{eq: differentiability with values in H}.

To compute the value of the derivative of this map, we may as well compose with the embedding $H\hookrightarrow \widehat{V}$.
As both sides of \eqref{eq: differentiability with values in H} depend holomorphically on the $z_j$, it suffices to establish the identity when $\abs{z_1} > \cdots > \abs{z_n} > \abs{w(t)}$. 
Under the above conditions, the series expansion of the left-hand side of \eqref{eq: differentiability with values in H} as a function of the $z_j$ is given by
\[
\tfrac{d}{dt} Y(v_1,z_1) \cdots Y(v_n,z_n)Y(\bar f_t \cdot v_0, w(t))\Omega,
\]
and the one for the right-hand side of \eqref{eq: differentiability with values in H} is given by
\[
Y(v_1,z_1) \cdots Y(v_n,z_n)Y\big(((\tfrac{d}{dt} f_t)\circ \bar f_{t}^{-1})\partial_z \cdot (\bar f_t v_0), w(t)\big)\Omega.
\]
Working coefficient-by-coefficient, the problem reduces to showing 
\[
\tfrac{d}{dt} Y\big(\bar f_t \cdot v_0, w(t)\big)\Omega = Y\big(((\tfrac{d}{dt} f_t) \circ \bar f_{t}^{-1})\partial_z \cdot (\bar f_t v_0), w(t)\big)\Omega.
\]
And indeed, we may verify this identity:
\begin{align*}
\tfrac{d}{dt} Y(\bar f_t \cdot v_0, w(t))\Omega &= \tfrac{d}{dt} e^{w(t)L_{-1}} \, \bar f_t \cdot v_0\\
&= e^{w(t)L_{-1}}\big((\tfrac{d}{dt} \bar f_t) \circ \bar f_t^{-1} + \tfrac{d}{dt} w(t)\big)\partial_z \cdot \bar f_t v_0\\
&= e^{w(t)L_{-1}}\big((\tfrac{d}{dt} f_t) \circ \bar f_t^{-1}\big)\partial_z \cdot \bar f_t v_0\\
&=Y\big( ((\tfrac{d}{dt} f_t) \circ \bar f_t^{-1})\partial_z \cdot \bar f_t v_0, w(t)\big)\Omega,
\end{align*}
where the second equality holds by \eqref{eqn: derivative of bar ft}. 
\end{proof}

\begin{rem}\label{rem: slight generalization of lemma}
The conclusion \eqref{eq: differentiability with values in H} of Lemma~\ref{lem: differentiating VOA insertions} holds just the same when $v_0 \in V(z_0)$ for some $z_0 \in \mathring{\bbD}$ (and the local coordinates $f_t$ are now maps from a formal neighbourhood of $z_0$ to a formal neighbourhood of $w(t)$).
This more general statement may be deduced by applying  \eqref{eq: differentiability with values in H} to the image of $v_0$ in $V$ under the isomorphism $V \cong V(z_0)$ induced by translation, and replacing $f_t$ by $f_t(z+z_0)$.
\end{rem}

We are now ready to prove the covariance relation for vectors $|v_1(z_1) \cdots v_n(z_n)\rangle$ under univalent transformations of $\bbD$.
Recall from Section~\ref{sec: background} that $V$ carries a positive energy unitary representation of the Virasoro algebra, which exponentiates to a holomorphic representation of the centrally extended semigroup of annuli $\Ann_c$ on $H$.
As described in Section~\ref{sec: semigroup of annuli}, if $f:\bbD \to \bbD$ is a univalent map, then we denote by $A_f$ the annulus $\bbD \setminus f(\mathring{\bbD})$, with outgoing boundary parametrized by the identity and incoming boundary parametrized by $f$.
We use the same symbol $A_f$ to denote the canonical lift of $A_f$ to $\Ann_c$, which will fix the vacuum vector $\Omega \in V$.

\begin{prop} \label{prop: covariance for univ maps}
Let $V$ be a unitary VOA, and let $H$ be its Hilbert space completion.
Let $z_i$ be distinct points in the open unit disc, let $v_i \in V(z_i)$, 
and let $f \in \Univ$. 
Let $A_f$ be the annulus $\bbD \setminus f(\mathring \bbD)$, regarded as an operator on $H$.
Then
\[
A_f | v_1 v_2 \cdots v_n \rangle =
| f_*(v_1) f_*(v_2) \cdots f_*(v_n) \rangle .
\]
\end{prop}
\begin{proof}
By \cite[Prop. 4.22]{HenriquesTener24ax}, we may write $f\in \Univ$ as
\[
f = \prod_{1\ge\tau\ge 0} \Exp(X_\tau) 
\]
for inward-pointing vector fields $X_\tau \in \spann\{L_n\}_{n\ge -1}$. 
Let $f_t := \prod_{t\ge\tau\ge 0} \Exp(X_\tau)$.
We will show that both
\[
F^1(t) := A_{f_t} | v_1 v_2 \cdots v_n \rangle
\]
and
\[
F^2(t) := | {f_t}_*(v_1) {f_t}_* (v_2) \cdots {f_t}_*(v_n) \rangle
\]
satisfy the initial value problem
\begin{equation}\label{eqn: ODE}
\tfrac{d}{dt}F(t) = X_t F(t), \qquad F(0)=|v_1 \cdots v_n\rangle.
\end{equation}
Let us assume for the moment that we have done so, and describe the remainder of the proof.
A uniqueness result for the initial value problem \eqref{eqn: ODE} is provided by \cite[Thm. 5.4.2]{Pazy}.
In order to apply this theorem, we must first check that the family of operators $X_\tau$ satisfies conditions $(H_1)$-$(H_3)$ of that theorem - this is precisely the content of \cite[\S4]{HenriquesTenerIntegratingax}, as set out in the proof of \cite[Thm. 4.8]{HenriquesTenerIntegratingax}.
Second, we must check that the functions $F^j$ are ``$Y$-valued solutions'' (following the terminology of \cite[Thm. 5.4.2]{Pazy}), which amounts to checking that the functions $F^j$ are $C^1$ as functions into $H$ and continuous as functions into $D(L_0)$ (equipped with its graph norm).
These regularity conditions for $F^1$ follow from the definition of $A_f$ (see \cite[Thm. 3.3 and 4.8]{HenriquesTenerIntegratingax}).
For $F^2$, the regularity conditions follow from Lemma~\ref{lem: voa insertions are smooth vectors}.
Thus if we establish that $F^1$ and $F^2$ satisfy the ODE \eqref{eqn: ODE}, we are done.

For $F^1$, the ODE \eqref{eqn: ODE} holds by definition of the action of $f_t$ (see \cite[Def. 3.4]{HenriquesTenerIntegratingax}), and the fact that $| v_1 v_2 \cdots v_n \rangle$ is a smooth vector for $L_0$ (by Lemma \ref{lem: voa insertions are smooth vectors}).
We now consider $F^2$.
If we write $X_t = Y_t \partial_z$, where $Y_t$ is a holomorphic function on $\bbD$, then we have 
\begin{equation}\label{eqn: time dependent flow equation}
    \tfrac{d}{dt} f_t = Y_t \circ f_t.
\end{equation}
We thus have
\[
    \tfrac{d}{dt}F^2(t) =
\sum_{j=1}^n  | f_{t*}(v_1) \cdots \big(X_t \cdot f_{t*}(v_j)\big) \cdots f_{t*}(v_n)  \rangle = X_t F^2(t)
\]
where the first equality is Lemma~\ref{lem: differentiating VOA insertions} and \eqref{eqn: time dependent flow equation}, and the second equality is Lemma~\ref{lem: action of Vir on voa insertions}.
This shows that $F^2$ satisfies the indicated initial value problem \eqref{eqn: ODE}, completing the proof.
\end{proof}

Now given a (non-standard) disc $D$ with boundary parametrization and point insertions and a lift $\underline{D} \in \cT_c$, we explain how to associate a corresponding vector in the Hilbert space completion $H$ of $V$. 
Let $z_1, \ldots, z_n \in \mathring D$ be distinct points, and let $v_j \in V(z_j)$.
Pick an embedding from the standard disc $f:\bbD\to D$ whose image contains the points $z_j$ in its interior (for example, an isomorphism between $\bbD$ and $D$).
Recall from Section~\ref{subsec: lifted discs} that the annulus $A=D \setminus f(\mathring \bbD)$ has a unique lift $\underline{A} = \underline{D} \setminus f(\mathring \bbD) \in \Ann_c$ such that $\underline{A} \cup \bbD = \underline{D}$.
By pulling back along the map $f$, we get points $f^{-1}(z_j)\in \mathring{\bbD}$, and vectors $f^*(v_j)\in V(f^{-1}(z_j))$.
Here, $f^*$ is by definition the operation $f^{-1}_*$. 

\begin{defn}\label{def: point insertion in lifted disc}
Given $\underline{D} \in \cT_c$, distinct points $z_1, \ldots, z_n \in \mathring D$, and vectors $v_j \in V(z_j)$, we  define
\begin{equation}\label{eq: VOA insertions in abstract disc}
| v_1 \cdots v_n \rangle_{\underline D} := \underline{A} | f^*(v_1) \cdots f^*(v_n) \rangle,
\end{equation}
where $\underline{A} := \underline{D} \setminus f(\mathring \bbD)$, and $f:\bbD \to D$ is any embedding such that $f(\mathring \bbD)$ contains the $z_j$.
\end{defn}

\begin{lem}
    The vector $| v_1 \cdots v_n \rangle_{\underline D}$ defined in \eqref{eq: VOA insertions in abstract disc} is independent of the choice of embedding $f:\bbD \to D$.
\end{lem}
\begin{proof}
It suffices to show that the right-hand side of \eqref{eq: VOA insertions in abstract disc} is unchanged if we replace $f$ by an embedding $f \circ g$, where $g:\bbD \to \bbD$ is a univalent map such that $f(g(\mathring\bbD))$ contains the points $z_j$, or equivalently $g(\mathring\bbD)$ contains the points $f^{-1}(z_j)$.
Let $A_g = \bbD \setminus g(\mathring \bbD)\in\Univ$, with its canonical lift to $\Ann_c$, and let $\underline{\tilde A} := \underline{A} \cup A_g$.
We then have
\begin{align*}
\underline{\tilde A}  | (f \circ g)^*(v_1) \cdots (f \circ g)^*( v_n) \rangle
&=
\underline{A} A_g | (f \circ g)^* (v_1) \cdots (f \circ g)^*(v_n) \rangle\\
&=
\underline{A} | f^*(v_1) \cdots f^*(v_n) \rangle
\end{align*}
where the last equality holds by Proposition~\ref{prop: covariance for univ maps}.
\end{proof}

We finish this section by defining VOA correlators on arbitrary closed genus zero Riemann surfaces.

\begin{defn}\label{def: correlators on P}
Let $V$ be a unitary VOA.
Let $P$ be a closed genus zero Riemann surface, let $z_1,\ldots, z_n\in P$ be distinct points, and let $v_j\in V(z_j)$.
We then define
\begin{equation}\label{eq: correlator on P}
\langle v_1 \cdots v_n\rangle_P:=
\big \langle | f_*(v_1) \cdots f_*(v_n)\rangle_{\widehat V}, \Omega \big \rangle
\end{equation}
where $f:P\to \bbC P^1$ is any uniformising map with the property that none of the points $z_j$ map to $\infty$.

Here, as before, $f_*(v_j)\in V(f(z_j))$ is identified with some vector $u_j \in V=V(0)\cong V(f(z_j))$ (where the last isomorphism is induced by translation). The ket in the right-hand side of \eqref{eq: correlator on P} can be equivalently rewritten as $|u_1(f(z_1))
\ldots u_n(f(z_n))\rangle_{\widehat V}$.
\end{defn}

The fact that \eqref{eq: correlator on P} does not depend on the uniformising map $f$ is a standard fact in VOA theory. We provide a short proof based on Proposition~\ref{prop: covariance for univ maps}:

\begin{lem}
    The right-hand side of \eqref{eq: correlator on P} is independent of the uniformising map $f$.
\end{lem}
\begin{proof}
    The right-hand side depends holomorphically on the uniformising map $f$.
    It therefore suffices to consider the case when $f$ maps the points $z_j$ into the interior $\mathring \bbD$ of the unit disc, in which case  
    \[
    | f_*(v_1) \cdots f_*(v_n)\rangle_{\widehat V} = | f_*(v_1) \cdots f_*(v_n)\rangle \in H.
    \]
By Proposition~\ref{prop: covariance for univ maps} and the fact that univalent annuli fix the vacuum, for every M\"obius transformation $g$ which maps $\bbD$ into itself, we have:
\begin{align*}
\big\langle| f_*(v_1) \cdots f_*(v_n)\rangle,\Omega\big\rangle 
&=
\big\langle| f_*(v_1) \cdots f_*(v_n)\rangle,A^\dagger_g\Omega\big\rangle\\ 
&=
\big\langle A_g| f_*(v_1) \cdots f_*(v_n)\rangle,\Omega\big\rangle\\ 
&= \big\langle| (g\circ f)_*(v_1) \cdots (g\circ f)_*(v_n)\rangle,\Omega\big\rangle.
\end{align*}
By holomorphicity, this identity holds for every  automorphism $g$ of $\bbC P^1$ provided $g$ does not map any of the points $f(z_j)$ to $\infty$.
\end{proof}

\subsection{Annuli with point insertions}\label{sec: annuli with point insertions}

We continue to fix a unitary VOA $V$ and to write $H$ for its Hilbert space completion.
Recall that, by virtue of the action of the Virasoro algebra on $V$, the Hilbert space $H$ carries a $*$-representation of the semigroup $\Ann_c$ defined in \eqref{eq: 1st appearance of Annc}.
We now describe an enlargement of this semigroup, in which annuli are equipped with point insertions from $V$.

\begin{defn}\label{def: AnnV}
    An \emph{annulus with marked points from $V$} is a triple $(A, \{z_i\}_{i=1}^n, \{v_i\}_{i=1}^n)$ where $A$ is a parametrized annulus, $z_i \in \mathring A$ are (unordered) distinct points, and $v_i \in V(z_i)$. 
    We write such a triple as $A[v_1 \cdots v_n]$.
    The semigroup $\Ann^V$ consists of isomorphism classes of such triples, where an isomorphism $A'[v_1' \cdots v_n'] \cong A[v_1 \cdots v_n]$ is an isomorphism $A' \cong A$ which identifies the sets of marked points $\{z_j\}$ and $\{z_j'\}$, and whose pushforward identifies the sets of vectors $\{v_j\}$ and $\{v_j'\}$.
    
    The involution $\dagger: \Ann^V \to \Ann^V$ is given by $A[v_1 \cdots v_n]^\dagger = A^\dagger[\bar v_1 \cdots \bar v_n]$.
    Here, $A^\dagger$ is the involution on $\Ann$ whose underlying annulus has the reversed complex structure, and $\bar v_j$ is the image of $v_j$ under the antilinear isomorphism $\iota_*:V(z_j) \to V(\iota(z_j))$ induced by the antiholomorphic `identity' map  $\iota:A \to A^\dagger$.
    
    The $\dagger$-semigroup $\Ann_c^V$ is similarly defined, with $A$ replaced by a lift $\underline{A}$ of $A$ to $\Ann_c$.
\end{defn}

In this section we will construct a $*$-representation of $\Ann_c^V$ on the subspace $\cD \subset H$ spanned by discs with point insertions:
\begin{equation}\label{eqn:domain D}
\cD := \operatorname{span} \big\{ |v_1 \cdots v_n \rangle_{\underline{D}} \,\, \big| \,\, \underline D \in \cT_c, \, z_j \in \mathring D \text{ distinct}, \, v_j \in V(z_j)\big\}.
\end{equation}
The action of $\underline{A}[v_1 \cdots v_n]$ on $\cD$ is given by 
\begin{equation}\label{eq: def annulus acts with points - VOA}
\underline{A}[v_1 \cdots v_n] | u_1 \cdots u_m\rangle_{\underline{D}} \,:=\, | v_1 \cdots v_n \, u_1 \cdots u_m\rangle_{\underline{A} \cup \underline{D}},
\end{equation}
where the action $\underline D \mapsto \underline A \cup \underline D$ of $\Ann_c$ on $\cT_c$ is as discussed in Section~\ref{subsec: lifted discs}.
It is not clear, a priori, that this action is well-defined, as the same element of $H$ might theoretically admit more than one representation as a linear combination of vectors of the form $| u_1 \cdots u_m\rangle_{\underline D}$. 
Below, in Corollary \ref{cor: adjoint of voa annulus with insertion}, we will show that these operators are indeed well-defined.

We first consider \eqref{eq: def annulus acts with points - VOA} in the special case where the annulus does not have point insertions, i.e. $n=0$.
Recall from Definition~\ref{def: point insertion in lifted disc} that
\[
| u_1 \cdots u_m \rangle_{\underline D} = \underline{B} | f^*(u_1)  \cdots f^*(u_m) \rangle
\]
where $u_j\in V(z_j)$, $f:\bbD\to D$ is a univalent map such that $z_j\in f(\mathring \bbD)$, and $\underline{B} = \underline{D} \setminus f(\mathring \bbD)$.
For any annulus $\underline A\in\Ann_c$, we can thus evaluate
\[
\underline{A} | u_1 \cdots u_m \rangle_{\underline{D}}
= \underline{A}\;\!\underline{B} | f^*(u_1) \cdots f^*(u_m) \rangle
= | u_1 \cdots u_m \rangle_{\underline{A} \cup \underline{D}} 
\]
where the last equality is an instance of \eqref{eq: VOA insertions in abstract disc} using the equality $(\underline{A} \cup \underline{D}) \setminus f(\mathring \bbD) = \underline{A}\;\! \underline{B}$ in $\Ann_c$.
This shows that, in the special case without point insertions, the definition \eqref{eq: def annulus acts with points - VOA} agrees with the action of $\underline{A}$ coming from the representation of $\Ann_c$ on $H$:
\begin{equation}\label{eqn: annulus acting on lifted disc with insertions}
\underline{A} \cdot |u_1 \cdots u_m\rangle_{\underline{D}} \,=\, |u_1 \cdots u_m \rangle_{\underline A \cup \underline D}.
\end{equation}
In particular, this shows that the assignment \eqref{eq: def annulus acts with points - VOA} is well-defined in the absence of point insertions in the annulus.

Our next goal is to show that the operators $\underline{A}[v_1 \cdots  v_n]^\dagger$ and $\underline{A}[v_1 \cdots v_n]$, as defined in \eqref{eq: def annulus acts with points - VOA}, are adjoint to one another as endomorphisms of $\cD$. 
The key step is the following lemma.

\begin{lem}\label{lem: inner product of lifted discs with insertions}
Let $\underline{D}_1, \underline{D}_2 \in \cT_c$ be lifted discs, let $z_1, \ldots, z_n \in \mathring D_1$ and $w_1, \ldots, w_m \in \mathring D_2$ be distinct points, and let $u_j \in V(z_j)$ and $v_j \in V(w_j)$.
Then
we have
\begin{equation}\label{eq: <<><>> = <><>}
\big \langle | u_1 \ldots u_n \rangle_{\underline{D}_1}, | v_1 \ldots v_m \rangle_{\underline{D}_2} \big\rangle = 
\langle \underline{D}_1, \underline{D}_2 \rangle \cdot \langle u_1 \cdots u_n \, \bar v_1 \cdots \bar v_m \rangle_{D_2^\dagger \cup D_1}
\end{equation}
where $\bar v_j$ is the image of $v_j$ under the anti-holomorphic `identity' map $D_2 \to D_2^\dagger$.
\end{lem}
\begin{proof}
Choose an isomorphism $f:D_2^\dagger \cup D_1 \to \bbC P^1$ which doesn't send any of the marked points to $\infty$, and has the property that $f(D_1)$ contains $\bbD$.
From now on, we suppress the isomorphism $f$, and assume that $D_1$ and $D_2^\dagger$ are embedded in $\bbC P^1$ in such a way that $\partial D_1 = \partial D_2^\dagger$ and that $\bbC P^1 = D_2^\dagger \cup D_1$.
We also identify $D_2$ with the image of $D_2^\dagger$ under the reflection $z \mapsto \overline{z}^{-1}$.
Writing $v_j \mapsto v_j^\dagger$ for the pushforward under this reflection\footnote{This is essentially the same as the map $v_j\mapsto \bar v_j$ which appears in \eqref{eq: <<><>> = <><>}.}, we must show that
\begin{equation}\label{eq: <<><>> = <><> embedded}
    \big \langle | u_1 \cdots u_n \rangle_{\underline{D}_1}, | v_1 \cdots v_m \rangle_{\underline{D}_2} \big\rangle = 
\langle \underline{D}_1, \underline{D}_2 \rangle \cdot \big \langle | u_1 \cdots u_n \,  v_1^\dagger \cdots v_m^\dagger\rangle_{\widehat V}, \Omega \big \rangle.
\end{equation}
By holomorphicity, it is enough to prove \eqref{eq: <<><>> = <><> embedded} when the $z_j$ lie in $\mathring \bbD$.

Let $\underline{A} = \underline{D}_1 \setminus \mathring \bbD$, so that 
\[
| u_1\cdots u_n \rangle_{\underline{D}_1} = 
\underline{A} \cdot | u_1 \cdots u_n \rangle_{\bbD}
\]
by \eqref{eqn: annulus acting on lifted disc with insertions}.
Moreover, by the definition \eqref{eq: geom inner prod (1)} of the geometric inner product of lifted discs, we have
\begin{equation}\label{eqn: Adagger D2 geometric ip}
\underline{A}^\dagger \cup \underline{D}_2 = \overline{\ip{\underline{D}_1, \underline{D}_2}} \cdot \bbD.
\end{equation}
We then have: 
\begin{align*}
\big\langle | u_1 \cdots u_n \rangle_{\underline{D}_1}, | v_1 \cdots v_m \rangle_{\underline{D}_2} \big\rangle
&= 
\big \langle \underline{A} \cdot | u_1 \cdots u_n \rangle_{\bbD}, | v_1 \cdots v_m \rangle_{\underline{D}_2} \big\rangle\\
&= 
\big \langle | u_1 \cdots u_n \rangle_{\bbD}, \underline{A}^\dagger \cdot | v_1 \cdots v_m \rangle_{\underline{D}_2} \big\rangle\\
&= 
\big \langle | u_1 \cdots u_n \rangle_{\bbD}, | v_1 \cdots v_m \rangle_{\underline{A}^\dagger \cup \underline{D}_2} \big\rangle\\
&= 
\ip{\underline D_1, \underline D_2} \cdot \big \langle | u_1 \cdots u_n \rangle_{\bbD}, | v_1 \cdots v_m \rangle_{\bbD} \big\rangle
\end{align*}
where the first and third equalities are \eqref{eqn: annulus acting on lifted disc with insertions} and the fourth equality is \eqref{eqn: Adagger D2 geometric ip}.
We are therefore reduced to establishing \eqref{eq: <<><>> = <><> embedded} in the special case $\underline D_1 = \bbD = \underline D_2$.
By analyticity, it suffices to show this under the assumption $1 > \abs{z_1} > \cdots > \abs{z_n}$ and $1 > \abs{w_1} > \cdots > \abs{w_m} > 0$.\vspace{-1.5mm}
Let $\phantom{.}\hspace{-1mm}\begin{matrix}\\[-3.7mm]u\\[-3.7mm] \scriptstyle \cdot\end{matrix}{}_j,\begin{matrix}\\[-3.7mm]v\\[-3.7mm] \scriptstyle \cdot\end{matrix}{}_j \in V$ be such that $\begin{matrix}\\[-3.7mm]u\\[-3.7mm] \scriptstyle \cdot\end{matrix}{}_j(z_j) = u_j$ and $\begin{matrix}\\[-3.7mm]v\\[-3.7mm] \scriptstyle \cdot\end{matrix}{}_j(w_j) = v_j$.
We then have the required identity
\begin{align*}
  \big \langle | u_1 \cdots u_n \rangle, | v_1 \cdots v_m \rangle \big\rangle 
  &=
  \big \langle Y(\begin{matrix}\\[-3.7mm]u\\[-3.7mm] \scriptstyle \cdot\end{matrix}{}_1,z_1) \cdots Y(\begin{matrix}\\[-3.7mm]u\\[-3.7mm] \scriptstyle \cdot\end{matrix}{}_n,z_n)\Omega, Y(\begin{matrix}\\[-3.7mm]v\\[-3.7mm] \scriptstyle \cdot\end{matrix}{}_1, w_1) \cdots Y(\begin{matrix}\\[-3.7mm]v\\[-3.7mm] \scriptstyle \cdot\end{matrix}{}_m,w_m)\Omega \big \rangle\\[-1.9mm]
  &=
  \big \langle Y(\begin{matrix}\\[-3.7mm]v\\[-3.7mm] \scriptstyle \cdot\end{matrix}{}_m,w_m)^\dagger \cdots Y(\begin{matrix}\\[-3.7mm]v\\[-3.7mm] \scriptstyle \cdot\end{matrix}{}_1,w_1)^\dagger Y(\begin{matrix}\\[-3.7mm]u\\[-3.7mm] \scriptstyle \cdot\end{matrix}{}_1,z_1) \cdots Y(\begin{matrix}\\[-3.7mm]u\\[-3.7mm] \scriptstyle \cdot\end{matrix}{}_n,z_n)\Omega, \Omega \big \rangle\\[-1mm]
  &=
  \big \langle | u_1 \cdots u_n \,  v_1^\dagger \cdots v_m^\dagger\rangle_{\widehat V}, \Omega \big \rangle,
\end{align*}
where the second equality is the unitarity of the VOA (and $Y(\cdot,\cdot)^\dagger$ is as in \eqref{eq: not: Y(v,z)^dagger}), and the pairing in the last two terms is the one between $\widehat V$ with $V$.
\end{proof}

\begin{cor}
\label{cor: adjoint of voa annulus with insertion}
The potentially multi-valued linear operator $\underline{A}[v_1 \cdots v_n]: \cD\to \cD$, as defined in \eqref{eq: def annulus acts with points - VOA}, satisfies:
\begin{equation}\label{eq: adj of A[v...v]}
\big\langle \underline{A}[v_1 \cdots v_n] | u_1 \cdots u_k \rangle_{\underline D_1},
| w_1 \cdots w_\ell \rangle_{\underline D_2} \big\rangle =
\big\langle | u_1 \cdots u_k \rangle_{\underline D_1}, \underline{A}[v_1 \cdots v_n]^\dagger
| w_1 \cdots w_\ell \rangle_{\underline D_2} \big\rangle
\end{equation}
and is consequently single-valued.
\end{cor}
\begin{proof}
The identity \eqref{eq: adj of A[v...v]} follows immediately from Lemma~\ref{lem: inner product of lifted discs with insertions}.
To prove that $\underline{A}[v_1 \cdots v_n]$ is single-valued, we must show that whenever a linear combination of elements of the form $| u_1 \cdots u_k \rangle_{\underline D_1}$ is zero in $H$, the corresponding linear combination of  $\underline{A} [v_1 \cdots v_n] | u_1 \cdots u_k \rangle_{\underline D_1}$ is again zero in $H$.
Since $\cD$ is dense in $H$, this can be tested against vectors of the form $| w_1 \cdots w_\ell \rangle_{\underline D_2}$, in which case the right hand side of \eqref{eq: adj of A[v...v]} is visibly zero.
\end{proof}

We have shown that $\cD$ carries a $*$-representation of $\Ann^V_c$, given by \eqref{eq: def annulus acts with points - VOA}.
The question of whether this representation extends to a representation on $H$ by bounded operators is precisely the question of integrability of the VOA.

\section{From unitary VOAs to conformal nets}\label{sec: VOA to nets}

In this section we will study two of the regularity conditions for a unitary VOA $V$ discussed in the introduction: \emph{integrability} (Definition~\ref{re-def: integrable VOA}) and \emph{bounded one-side-mollified smeared operators} (Definition~\ref{defn: bounded one side mollified} below).
The goal of this section is to show that each of these conditions is equivalent to AQFT-locality (Definition~\ref{def: AQFT local}). We treat integrability in Section~\ref{sec:integrability} and bounded one-side-mollified smeared operators in Section~\ref{sec: smeared fields}.
As a result, both conditions are equivalent to the unitary VOA $V$ arising as the VOA associated to a conformal net, as explained in Theorem~\ref{thm: worms}.

The arguments that each of these two regularity conditions is equivalent to AQFT-locality follow the same general outline.
The regularity conditions each assert that certain regularized versions of vertex operators define bounded operators on the Hilbert space completion $H$ of $V$.
If we assume that $V$ is AQFT-local, we can build the conformal net $\cA_V$ as in Construction~\ref{ex: CN from AQFT local VOA}.
We then identify the regularized vertex operator with an (a priori) bounded operator constructed from $\cA_V$.
Conversely, if we assume the regularity condition for $V$, our strategy is to use the (assumed bounded) regularized vertex operators to build a conformal net $\cA$, and then show that the AQFT-local VOA associated to $\cA$ by \cite{HenriquesTenerWorms} (Theorem~\ref{thm: worms}) coincides with $V$.

\subsection{Integrable VOAs}\label{sec:integrability}

A unitary VOA is integrable if for every univalent map $f:\bbD \to \bbD$ satisfying $f(0)=0$,  $z \in \mathring \bbD \setminus f(\bbD)$, and $v \in V$ the operator $V \to H$ defined by
\begin{equation}\label{eqn: integrable map in section 4}
u \mapsto Y(v,z)f_*(u)
\end{equation}
is bounded.\footnote{%
This is a slight reformulation of Definition~\ref{re-def: integrable VOA} which is easily seen to be equivalent to the original by composing each map \eqref{eqn: integrable map in section 4} with a suitable M\"obius transformation.}

\begin{lem}\label{lem: integrable iff all marked annuli bounded}
    A unitary VOA $V$ is integrable if and only if for every $\underline{A}[v_1(z_1) \cdots v_n(z_n)] \in \Ann^V_c$ the corresponding operator $\cD \to \cD$ defined in \eqref{eq: def annulus acts with points - VOA} is bounded.
\end{lem}
\begin{proof}
The semigroup $\Ann^V_c$ is generated by $\Ann_c$ and by annuli with a single insertion, as any annulus with a nonzero number of marked points may be written as a product of annuli $\underline{A}[v(z)]$ with a single insertion.
The action of $\Ann_c$ is always by bounded operators (see Section~\ref{sec: semigroup of annuli}), so it is enough to show that $V$ is integrable if and only if the operators $\underline{A}[v(z)] \in \Ann^V_c$ are bounded.

We begin by identifying the operators \eqref{eqn: integrable map in section 4} appearing in the definition of integrability with operators arising from annuli with point insertions.
Let $f:\bbD \to \bbD$ be a univalent map with $f(0) = 0$, let $A_f = \bbD \setminus f(\mathring \bbD) \in \Univ$ be the associated annulus, and let $z \in \mathring A_f$.
Let $A_f[v(z)]:\cD \to \cD$ be as in \eqref{eq: def annulus acts with points - VOA}.
Observe that
\begin{equation}\label{eqn: Afvzu is yvzfu}
A_f[v(z)]u = A_f[v(z)]|u \rangle_\bbD = A_f[v(z)]|f_*(u)\rangle_{f(\bbD)} = |v(z) f_*(u) \rangle_\bbD = Y(v,z)f_*(u),
\end{equation}
where the first equality is the definition of point insertions in $\bbD$, the second equality is the definition \eqref{eq: VOA insertions in abstract disc} of point insertions in a disc, the third equality is the definition \eqref{eq: def annulus acts with points - VOA} of the action of annuli with point insertions, and the fourth equality is again the definition of point insertions in $\bbD$.
Thus the map \eqref{eqn: integrable map in section 4} appearing in the definition of integrability coincides with $A_f[v(z)]$, or more precisely, with its restriction $A_f[v(z)]|_V$ to $V$.
Note that $A_f[v(z)]$ has a densely defined adjoint by Corollary~\ref{cor: adjoint of voa annulus with insertion}, and is therefore closable.
It follows that $A_f[v(z)]|_V$ is bounded if and only if $A_f[v(z)]$ is, and thus integrability is equivalent to the boundedness of the operators $A_f[v(z)]$.

From the above characterization of integrability, it immediately follows that the boundedness of operators $\underline{A}[v(z)] \in \Ann_c^V$ implies that $V$ is integrable. It remains to establish the reverse implication.
Assume $V$ is integrable.
Given a lifted annulus $\underline{A} \in \Ann_c$, with underlying annulus $A \in \Ann$, we may identify $A \cup \bbD \cong \bbD$ via a Riemann map which fixes $0 \in \bbD$. Hence there exists a diffeomorphism $\varphi\in \Diff(S^1)$ and univalent map $f:\bbD \to \bbD$ that fixes $0$ such that $A_\varphi \cup A = A_f$.
Pick a lift $\underline{A}_\varphi \in \Ann_c$ such that $\underline{A}_\varphi \underline{A} = A_f$.
It follows that $\underline{A}_\varphi \underline{A}[v(z)] = A_f[v(z)]$, and
since the operator $\underline{A}_\varphi$ is invertible (as a scalar multiple of a unitary), we see that $\underline{A}[v(z)]$ is bounded, as required. 
\end{proof}

We have just seen that when $V$ is an integrable VOA, the operators $\underline{A}[v_1(z_1) \cdots v_n(z_n)]$ extend to bounded operators on the Hilbert space completion $H$ of $V$. 
We will next show that integrable VOAs produce conformal nets.

\begin{defn}\label{def: Ann I}
    Given an interval $I \subset S^1$, let us denote by $\Ann(I)$ the subsemigroup of parametrized annuli whose boundary parametrizations agree on the complementary interval $I'$.
    We write $\Ann_c(I)$ for the corresponding central extension of $\Ann(I)$, and similarly write $\Ann^V(I)$ (resp. $\Ann_c^V(I)$) for the corresponding subsemigroup of $\Ann^V$ (resp. $\Ann_c^V$).
\end{defn}

\begin{prop}\label{Prop: Def Conf Net associated to an integrable VOA}
Let $V$ be an integrable unitary VOA and $H$ its Hilbert space completion.
Let $\cB_V(I) \subset B(H)$ be the von Neumann algebra generated by the bounded operators $\underline{A}[v_1 \cdots v_n] \in \Ann_c^V(I)$.
Then $\cB_V$ is a conformal net, diffeomorphism covariant with respect to the representation of $\Diff_c$ integrated from the stress-energy tensor of $V$.
\end{prop}
\begin{proof}
The algebra $\cB_V(I)$ is closed under taking adjoints by Corollary \ref{cor: adjoint of voa annulus with insertion}.
The isotony, positive energy, and irreducibility axioms of a conformal net are immediate.
When $I$ and $J$ have disjoint interior, the sub-semigroups $\Ann^V_c(I)$ and $\Ann^V_c(J)$ commute with each other, so $\cB_V$ satisfies the locality axiom.
If $\gamma \in \Diff_c(S^1)$, then $\gamma \Ann^V_c(I) \gamma^{-1} = \Ann^V_c(\gamma(I))$, and moreover $\cB_V(I)$ contains $\Ann_c(I)$, which gives the diffeomorphism covariance axiom.
Finally, for any given $\underline{A} \in \Ann_c$ with a marked point $z \in \mathring A$, the subspace $\{\underline{A}[v]\Omega : v \in V(z)\}$ is dense in $H$, so the vacuum axiom follows.
\end{proof}

We can now prove the main result of this subsection: 

\begin{thm}\label{thm: AQFTlocal iff integrable}
Let $V$ be a unitary VOA.
Then $V$ is integrable if and only if $V$ is AQFT-local, if and only if $V$ arises as the unitary VOA associated to a conformal net.
If $V$ satisfies these conditions, then the conformal net $\cB_V$ constructed in Proposition~\ref{Prop: Def Conf Net associated to an integrable VOA} using integrability coincides with the conformal net $\cA_V$ constructed in Construction~\ref{ex: CN from AQFT local VOA} using AQFT-locality.
\end{thm}
\begin{proof}
A unitary VOA is AQFT-local if and only if it arises as the unitary VOA associated to a conformal net by Theorem~\ref{thm: worms}, and so we need only consider the equivalence between integrability and AQFT-locality.
First assume that $V$ is AQFT-local, and
let $\cA_V$ denote the conformal net associated to $V$, as in Construction~\ref{ex: CN from AQFT local VOA}.
By Theorem~\ref{thm: worms} (specifically \cite[Thm. 8.9]{HenriquesTenerWorms}), $V$ is the VOA associated to the conformal net $\cA_V$.
In \cite[Prop. 6.19]{HenriquesTenerWorms} we showed that associated to $\cA_V$ there is a representation of $\Ann_c^V$ on $H$. We write $\underline{A}[v_1 \cdots v_n]^{\cn}$ for the operator on $H$ induced by $\underline{A}[v_1 \cdots v_n] \in \Ann_c^V$ under this representation.

If $f:\bbD \to \bbD$ is univalent and $f(0) = 0$, $v \in V$, and $z \in \mathring A_f$, then we have
\begin{equation}\label{eqn: compare CN to VOA annuli reps}
A_f[v(z)]^\cn u = Y(v,z)f_*(u) = A_f[v(z)]u,
\end{equation}
where the first equality is \cite[Lem. 6.12]{HenriquesTenerWorms} (and the definition of the VOA associated to $\cA_V$ as in Theorem~\ref{thm: worms}), and the second equality is \eqref{eqn: Afvzu is yvzfu}.
Since $A_f[v(z)]^\cn$ is bounded (by construction) and $A_f[v(z)]$ is closable (by Corollary~\ref{cor: adjoint of voa annulus with insertion}), it follows that $A_f[v(z)]^\cn = A_f[v(z)]$ as bounded operators on $H$.

Since the operator \eqref{eqn: compare CN to VOA annuli reps} is bounded, it follows that $V$ is integrable.
Since $\Ann_c^V$ is generated by $\Ann_c$ along with annuli of the form $A_f[v(z)]$, it follows that
\begin{equation}\label{eq: VOA annulus with insertions equals CN annulus with insertions}
\underline{A}[v_1 \cdots v_n]^\cn = \underline{A}[v_1 \cdots v_n]
\end{equation}
for all $\underline{A}[v_1 \cdots v_n] \in \Ann_c^V$.
By Theorem~\ref{thm: worms} (specifically \cite[Lem. 6.8]{HenriquesTenerWorms}), we have $\underline{A}[v_1 \cdots v_n]^\cn \in \cA_V(I)$ whenever $\underline{A} \in \Ann_c^V(I)$, and thus $\cB_V(I) \subseteq \cA_V(I)$ for all intervals $I$.
Hence by \cite[Lem. 2.2]{KawahigashiLongo04} we have $\cB_V = \cA_V$, as claimed.

It remains to show that integrability implies AQFT-locality. Let $V$ be an integrable VOA, 
let $\cB_V$ be the associated net as in Proposition~\ref{Prop: Def Conf Net associated to an integrable VOA}, and let $W$ be the VOA associated to $\cB_V$ by Theorem~\ref{thm: worms} (with same underlying vector space as $V$).
The VOA $W$ is AQFT-local by Theorem~\ref{thm: worms}, so it is enough to show $V=W$.
By construction, $V$ and $W$ have the same Virasoro field and vacuum vector; it remains to check that the state-field correspondences coincide (see Remark~\ref{rem: theta unique}).
We have $\cB_V = \cA_{W}$ by Theorem~\ref{thm: worms}, and $\cA_{W} = \cB_{W}$ by the first part of the proof.

Fix an interval $I$, and choose some $\underline A \in \Ann_c(I)$ with nonempty interior.
As in the proof of Lemma~\ref{lem: integrable iff all marked annuli bounded}, we may write $\underline A = \underline A_\varphi A_f$, where $\varphi \in \Diff(S^1)$ and $A_f \in \Univ$ and $f(0)=0$.
Given $v \in V$ and $z \in \mathring A_f$, let us write $\underline A[v(z)]_V$ for the bounded operator \eqref{eq: def annulus acts with points - VOA} on $H$ arising from the fact that $V$ is integrable (see Lemma~\ref{lem: integrable iff all marked annuli bounded}).
As in \eqref{eqn: Afvzu is yvzfu}, we have 
\[
\underline A[v(z)]_V\Omega = \underline A_\varphi A_f[v(z)]\Omega = \underline A_\varphi Y^V(v,z)\Omega = \underline A_\varphi e^{z L_{-1}}v.
\]
Since the VOAs $V$ and $W$ have the same Virasoro field, the same calculation shows
\[
\underline A[v(z)]_{W}\Omega = \underline A_\varphi e^{z L_{-1}}v = \underline A[v(z)]_V\Omega.
\]
Both $\underline A[v(z)]_V$ and $\underline A[v(z)]_{W}$ lie in the von Neumann algebra $\cB_V(I) = \cB_{W}(I)$.
By the Reeh-Schlieder theorem for conformal nets, the vacuum vector $\Omega$ is separating for this von Neumann algebra. It follows that $\underline A[v(z)]_{V} = \underline A[v(z)]_{W}$ for all $\underline A[v(z)] \in \Ann_c^V(I)$.
Applying these operators to $u \in V$, and noting that $\underline A_\varphi$ is invertible, we conclude that
\[
Y^V(v,z)f_*(u) = Y^{W}(v,z)f_*(u).
\]
Since $f_*$ acts invertibly on $V$, we conclude that $Y^V(v,z) = Y^{W}(v,z)$, as required.
\end{proof}

\begin{rem}\label{rem: VOA and CN annuli reps coincide}
    Given a unitary VOA $V$, we constructed in Section~\ref{sec: annuli with point insertions} a $*$-representation of $\Ann_c^V$ as endomorphisms of the dense subspace $\cD \subset H$ spanned by discs with point insertions.
    When $V$ is an integrable VOA this representation extends to a $*$-representation of $\Ann_c^V$ by bounded operators on $H$, by Lemma~\ref{lem: integrable iff all marked annuli bounded}.
    As a consequence of the proof of Theorem~\ref{thm: AQFTlocal iff integrable} (specifically \eqref{eq: VOA annulus with insertions equals CN annulus with insertions}), this representation coincides with the one associated to the conformal net $\cA_V$ ($=\cB_V$) by \cite[Prop. 6.19]{HenriquesTenerWorms}.
\end{rem}    
\begin{rem}\label{rem: point insertions VOA vs CN}
Similarly, given a conformal net $\cA$, distinct points $z_j \in \mathring \bbD$, and vectors $u_j \in V(z_j)$, we constructed in \cite[\S6.1]{HenriquesTenerWorms} vectors $|u_1 \cdots u_n \rangle_\bbD^{\cn} \in H$.
These vectors agree with the vectors $|u_1 \cdots u_n\rangle_\bbD$ constructed in Section~\ref{sec: Discs with point insertions}, by the definition of the VOA associated to $\cA$ in \cite[\S7]{HenriquesTenerWorms}.
\end{rem}

\subsection{Smeared fields and integrability} \label{sec: smeared fields}

Let $V$ be a unitary VOA, with Hilbert space completion $H$. 
Recall (Definition~\ref{def: smeared field}) that for $v \in V$ and $f \in C^\infty(S^1)$, the smeared field $Y(v,f)$ is the closed unbounded operator on $H$ defined as the closure of the map $V \to H$ given by
\[
Y(v,f)|_V = \int_{S^1} f(z) Y(z^{L_0}v,z) \frac{dz}{2\pi i z}.
\]
The unitarity of the VOA implies that for every $v \in V$ there exists a vector $v' \in V$ such that
\begin{equation}\label{eqn: smeared field adjoint}
Y(v,f)^*u = Y(v', \bar f)u
\end{equation}
for all $u \in V$ (where $\bar f$ is the complex conjugate of $f$), see \cite[Eq (2.6)]{RaymondTanimotoTener22}\footnote{%
The vector $v'\in V$ is the image of $v$ under
the coordinate transformation $t \mapsto \overline{(t + 1)}^{-1}
- 1$ (i.e., the germ of the inversion map $z \mapsto \bar z^{-1}$ around the point $z = 1$).}.
In \cite[Prop. 8.4]{HenriquesTenerWorms}, we showed that when $V$ is the unitary VOA associated to a conformal net $\cA$, its smeared fields have the following property:

\begin{defn}\label{defn: bounded one side mollified}
    A unitary VOA has \emph{bounded one-side-mollified smeared operators} if for every univalent map $f:\bbD \to \bbD$ with $f(0)=0$ and every function $g \in C^\infty(S^1)$ whose support is disjoint from $f(\bbD)$, and every $v \in V$, the map $V \to H$ given by
    \begin{equation}\label{u mapsto Y(v,g)f_*(u)}
    u \mapsto Y(v,g)f_*(u)
    \end{equation}
    extends to a bounded operator on $H$.
\end{defn}

\begin{rem}
The condition $f(0)=0$ above ensures that the map \eqref{u mapsto Y(v,g)f_*(u)} is visibly well-defined. For general univalent maps $f$, it is still the case that \eqref{u mapsto Y(v,g)f_*(u)} is well-defined, but this requires an argument:
it follows from the fact that
the domain of $Y(v,g)$ contains $A_\varphi V$ for any $\varphi \in \Mob$ (by the M\"obius covariance of the smeared fields \cite[Thm. 3.8]{RaymondTanimotoTener22}) and that $|f_*u \rangle$ lands in $A_\varphi V$ for some $\varphi \in \Mob$.
\end{rem}

Recall that a brief overview of terminology related to unbounded operators may be found in Section~\ref{sec: vNA and unbdd}.

Definition~\ref{defn: bounded one side mollified} can be phrased alternatively as saying that the operators $Y(v,g)A_f|_V$ are bounded when $f$ and $g$ are as indicated.
Recall that if $X$ is a closed unbounded operator and $B$ is a bounded operator, then the product $XB$ is automatically closed (so long as it is densely defined).
The product $Y(v,g)A_f$ is therefore always closed, and the condition of Definition~\ref{defn: bounded one side mollified} is equivalent to the boundedness of the operators $Y(v,g)A_f$.
By the closed graph theorem, a closed operator is bounded if and only if it is everywhere defined. The condition that $Y(v,g)A_f$ be bounded is therefore equivalent to the domain of $Y(v,g)$ containing the image of $A_f$.

We say that an annulus has \emph{standard outgoing boundary} if it can be embedded in the unit disc $\bbD$ in such a way that $\partial_{out}A = S^1$, and the parametrization of the outgoing boundary of $A$ is the identity map $\id_{S^1}$.
(Such an embedding $A\hookrightarrow \bbD$ is unique, and so we typically assume such annuli to be embedded in this way.)
We write $\Emb \subset \Ann$ for the collection of annuli with standard outgoing boundary, and  $\Emb_c \subset \Ann_c$ for the corresponding collection of lifted annuli.

\begin{lem}\label{lem: BOSMSO basic properties}
    \begin{enumerate}
    \item[i)]
    A unitary VOA $V$ has bounded one-side-mollified smeared operators iff\linebreak for all $\underline{A} \in \Emb_c$ and $g \in C^\infty(S^1)$ with support disjoint from $\partial_{in} A$, the operators $Y(v,g)\underline{A}$ are bounded (and, in particular, defined on all of $H$) $\forall v \in V$.
    
    \item[ii)] Let $V$ be as above. Then the adjoint of $Y(v,g)\underline{A}$ is the closure of $\underline{A}^\dagger Y(v',\bar g)$, where $v' \in V$ is as in \eqref{eqn: smeared field adjoint}, and $\bar g$ is the complex conjugate of $g$.
    \end{enumerate}
\end{lem}
\begin{proof}
    (i) One direction is immediate.
    For the other direction, suppose $V$ has bounded one-side-mollified smeared operators. Let $\underline{A} \in \Emb_c$, and let $g \in C^\infty(S^1)$ have support disjoint from $\partial_{in}A$.
    Write $A = \bbD \setminus \mathring D$ for some disc $D \subset \bbD$, and
    pick an intermediate disc $D\subset D_+ \subset \bbD$ such that $0 \in \mathring D_+$ and $\partial D\cap S^1=\partial D_+\cap S^1$.
    Choose a Riemann map $f:\bbD \to D_+$ which fixes $0$.
    Let $B = D_+ \setminus \mathring D$, with outgoing boundary parametrized by $f$ and incoming boundary $\partial_{in}B = \partial D = \partial_{in}A$ parametrized in the same way as $A$, so that $A = A_f \cup B$ .
    Let $\underline{B} \in \Emb_c$ be the lift such that $\underline{A} = A_f \underline{B}$.
    By the definition of bounded one-side-mollified smeared operators, the operator $Y(v,g)A_f$ is bounded. It follows that $Y(v,g)\underline{A} = (Y(v,g)A_f)\underline{B}$ is bounded as well.

    (ii) Let $V$ be a VOA with bounded one-side-mollified smeared operators, and let $g$ and $\underline{A}$ be as above.
    The adjoint of $Y(v,g)\underline{A}$ satisfies
 \[
\big( Y(v,g) \underline{A} \big)^* \supset \underline{A}^\dagger Y(v,g)^* \supset \underline{A}^\dagger Y(v',\bar g),
\]
    where the first inclusion is the standard formula for the adjoint of a product, and the second inclusion is \eqref{eqn: smeared field adjoint}.
    Since $(Y(v,g)\underline{A})^*$ is closed and bounded, it is everywhere-defined.
    It follows that $\underline{A}^\dagger Y(v', \bar g)$ is bounded as well, and that its closure coincides with $(Y(v,g)\underline{A})^*$.
\end{proof}

Let $\Emb(I) := \Emb \cap \Ann(I)$ be the set of annuli with standard outgoing boundary localised in $I$, and let 
$\Emb_c(I) := \Emb_c \cap \Ann_c(I)$.

%
%
%

Let $V$ be a unitary VOA with bounded one-side-mollified smeared operators.
Given an interval $I\subset S^1$, let $\cC_V(I)$ be the von Neumann algebra 
generated by $\Ann_c(I)$ along with the operators $Y(v,f)\underline{A}$ and $(Y(v,f)\underline{A})^*$, where $\underline{A} \in \Emb_c(I)$ has standard outgoing boundary and the support of $f$ is disjoint from $\partial_{in}A$.
The main result of this section (Theorem~\ref{thm: BOSMSO iff AQFT local}) shows that a unitary VOA $V$ is AQFT-local if and only if it has bounded one-side-mollified smeared operators, in which case the net of algebras $\cC_V$ coincides with the conformal net $\cA_V$ constructed as in Construction~\ref{ex: CN from AQFT local VOA} from the smeared fields of $V$.

Our next step is to show, assuming $V$ has bounded one-side-mollified smeared operators, that $\cC_V$ is a conformal net.
The following lemma is used to show that $\cC_V$ satisfies the locality axiom of conformal nets:

\begin{lem}\label{lem: BOSMSO commuting}
    Let $V$ be a unitary VOA with bounded one-side-mollified smeared operators.
    Let $I$ and $J$ be disjoint intervals,
    let $\underline{A} \in \Emb_c(I)$, and let $f \in C^\infty(S^1)$ be a function whose support is disjoint from $\partial_{in} A$. 
    Then for every $v \in V$, we have:
    \begin{enumerate}
        \item[i)] $Y(v,f)\underline{A}$ commutes with $\Ann_c(J)$.
        \item[ii)] If $u \in V$ and $g \in C^\infty(S^1)$ is supported in the interior of $J$, then $Y(v,f)\underline{A}$ and $Y(u,g)$ commute:
        \[
        \big(Y(v,f)\underline{A}\big)Y(u,g) \subset Y(u,g)\big(Y(v,f)\underline{A}\big).
        \]
    \end{enumerate}
\end{lem}
\begin{proof}
    We begin by proving (ii) in the special case that $u = \nu$ is the conformal vector of the VOA.
    Let $X = -ig \tfrac{d}{d\theta} \in \Vir$, so that $X = Y(\nu,g)$.
    We must show that $Y(v,f)\underline{A}$ leaves the domain of $X$ invariant, and that these operators commute on the domain of $X$.

The Hilbert space $H$ is a direct sum of irreducible positive energy representations of $\Vir$, and therefore carries a representation $\rho$ of the Virasoro conformal net $\cA_c$. 
    The von Neumann algebra $\rho_J(\cA_c(J))$ is generated by such $X \in \Vir$ supported in $J$, and the operator $\underline{A}$ lies in $\rho_I(\cA_c(I))$. 
    Hence by the locality property of a representation of $\cA_c$, we have $\underline{A}X \subset X\underline{A}$.
    
    Now, as in \eqref{eqn: smeared field adjoint}, let $v' \in V$ be such that $Y(v,f)^* \supset Y(v', \bar f)$, and recall that we have an identity of unbounded operators $X^* = Y(\nu,g)^* = Y(\nu,\bar g)$
    which is to say that $V$ is a core for $X^*$ (by the estimates of Goodman-Wallach \cite{GoWa85} and Nelson's commutator theorem).
    By \cite[Prop. 2.9]{RaymondTanimotoTener22}, the domains of the unbounded operators $Y(\nu, \bar g)Y(v', \bar f)$ and $Y(v', \bar f)Y(\nu, \bar g)$ contain $V$, and since $f$ and $g$ have disjoint support, these agree as maps $V \to H$ \cite[Thm. 3.8]{RaymondTanimotoTener22}.
    For $\xi$ in the domain of $X$ and $a \in V$ we thus have
    \begin{align*}
        \ip{Y(v,f)\underline{A}X\xi, a}
        &=
        \ip{X\underline{A}\xi,Y(v',\bar f)a}\\
        &= \ip{\underline{A}\xi, Y(\nu, \bar g) Y(v', \bar f)a}\\
        &= \ip{\underline{A}\xi, Y(v', \bar f) Y(\nu, \bar g)a}\\
        &= \ip{Y(v,f)\underline{A}\xi, Y(\nu, \bar g)a},
    \end{align*}
    where the first equality uses the fact that $\underline{A}X \subset X\underline{A}$, the second equality uses the fact that $Y(v',\bar f)a$ lies in the domain of $Y(\nu, \bar g) = X^*$, and the fourth equality uses the fact that the image of $\underline{A}$ is contained in the domain of $Y(v,f)$ along with the fact that $Y(v,f) \subset Y(v', \bar f)^*$.
    Comparing  the first and last term of the above calculation, we see that $Y(v,f)\underline{A}\xi$ lies in the domain of $Y(\nu,\bar g)^* = X$, and that 
    \[
    Y(v,f)\underline{A}X\xi = XY(v,f)\underline{A}\xi.
    \]
    This completes the proof of (ii) in the special case of $u = \nu$.

    We now turn our attention to (i). 
    The first part of the proof shows that when $X \in \Vir$ is supported in $J$ we have:
    \begin{equation}\label{eqn: strong commutativity part 1}
    \big(Y(v,f)\underline{A}\big)X \subset X\big(Y(v,f)\underline{A}\big).
    \end{equation}
    Replacing $X$ by $X^* \in \Vir$, we also have:
    \begin{equation}\label{eqn: strong commutativity part 1 adjoint}
        \big(Y(v,f)\underline{A}\big)X^* \subset X^*\big(Y(v,f)\underline{A}\big).
    \end{equation} 
    It follows that
    \begin{equation}\label{eqn: strong commutativity part 2}
    \big(Y(v,f)\underline{A}\big)^*X \subset \big(X^*Y(v,f)\underline{A}\big)^* \subset \big(Y(v,f)\underline{A}X^*\big)^* = X\big(Y(v,f)\underline{A}\big)^*,
    \end{equation}
    where the first inclusion is \eqref{eqn: adjoint product unbounded operators}, the second inclusion is the adjoint of \eqref{eqn: strong commutativity part 1 adjoint}, and the final equality is \eqref{eqn: adjoint bounded times closed}.
    The von Neumann algebra $\rho_J(\cA_c(J))$ is generated by $X \in \Vir$ supported in $J$. By Lemma~\ref{lem: commute strongly}, the equations \eqref{eqn: strong commutativity part 1} and \eqref{eqn: strong commutativity part 2} together imply that $Y(v,f)\underline{A}\in \rho_J(\cA_c(J))'$.
    Since $\rho_J(\cA_c(J))$ contains $\Ann_c(J)$ (\cite[Thm. 7.4]{HenriquesTenerIntegratingax}), it follows that $Y(v,f)\underline{A}$ commutes with $\Ann_c(J)$, as claimed.

    We now return to (ii) for a general vector $u \in V$.
    Recall that $I$ and $J$ are disjoint, that $\underline{A} \in \Emb_c(I)$, and that $g$ is supported in the interior of $J$.
    Pick $\underline{B} \in \Emb_c(J)$ such that $0 \not \in B$, and the support of $g$ is disjoint from $\partial_{in}B$. Since $0 \not \in B$, the image of the operator $\underline{B}$ contains $V$ \cite[Lem~7.9]{HenriquesTenerWorms}.
    Since $\Ann_c(I)$ and $\Ann_c(J)$ commute, the operators $\underline{A}$ and $\underline{B}$ commute.
    Moreover, $Y(u,g)\underline{B}$ commutes with $\underline{A}$ by part (i).
    Hence
    \[
    \underline{A} Y(u,g)\underline{B} = Y(u,g)\underline{B}\;\! \underline{A} = Y(u,g)\underline{A}\;\! \underline{B}.
    \]
    The operators $\underline{A}$ and $Y(u,g)$ commute on the image of $\underline{B}$, and in particular commute on $V$.
    Now if the support of $f \in C^\infty(S^1)$ is disjoint from $\partial_{in}A$, and in particular from the support of $g$, we have for all $v' \in V$
    \[
    \big(Y(v,f)\underline A\big) Y(u,g)v' = Y(v,f)Y(u,g)\underline A v' = Y(u,g)\big(Y(v,f)\underline A\big)v'.
    \]
    Since $V$ is (by definition) a core for $Y(u,g)$, given $\xi$ in the domain of $Y(u,g)$ we may choose a sequence $v_n \in V$ such that $v_n \to \xi$ and $Y(u,g)v_n \to Y(u,g)\xi$.
    Then
    \[
    Y(u,g)\big(Y(v,f)\underline A\big)v_n = \big(Y(v,f)\underline A\big) Y(u,g)v_n \to \big(Y(v,f)\underline A\big) Y(u,g)\xi
    \]
    since $Y(v,f) \underline A$ is bounded.
    Hence $\lim Y(v,f)\underline Av_n = Y(v,f)\underline A\xi$ lies in the domain of $Y(u,g)$, and we have $Y(u,g)\big(Y(v,f)\underline A\big)\xi = \big(Y(v,f)\underline A\big) Y(u,g)\xi$.
\end{proof}

We can now show that the local algebras $\cC_V(I)$ generated by $\Ann_c(I)$ together with the one-side-mollified smeared operators define a conformal net:

\begin{lem}\label{lem: BOSMSO net}
    Let $V$ be a unitary VOA with bounded one-side-mollified smeared operators. Then $\cC_V$ is a conformal net, with diffeomorphism symmetry given by the representation of $\Diff_c(S^1)$ obtained by integrating the representation of $\Vir$ furnished by the conformal vector of $V$.
\end{lem}
\begin{proof}

    All of the properties of a conformal net are clear, except for locality and diffeomorphism covariance, which we now address.
    Recall that $\cC_V(I)$ is generated by $\Ann_c(I)$ along with the operators $Y(v,f)\underline{A}$ and $(Y(v,f)\underline{A})^*$, where $\underline{A} \in \Emb_c(I)$ has standard outgoing boundary and the support of $f$ is disjoint from $\partial_{in}A$.
    We know that $\Ann_c(I)$ commutes with $\Ann_c(J)$, and $Y(v,f)\underline{A}$ commutes with $\Ann_c(J)$ by Lemma~\ref{lem: BOSMSO commuting}.
    Since $\Ann_c(J)$ is closed under taking adjoints, $(Y(v,f)\underline{A})^*$ commutes with $\Ann_c(J)$ as well.
    It remains to show that $Y(v,f)\underline{A}$ commutes with $Y(u,g)\underline{B}$ and $(Y(u,g)\underline{B})^*$ where $\underline{B} \in \Emb_c(J)$, and the support of $g$ is disjoint from $\partial_{in}B$.
    The first statement holds by:
    \[
    Y(v,f)\underline{A}Y(u,g)\underline{B} = Y(u,g)\big(Y(v,f)\underline{A}\big)\underline{B} = Y(u,g)\underline{B}Y(v,f)\underline{A},
    \]
    where the first equality is part (ii) of Lemma~\ref{lem: BOSMSO commuting}, and the second equality is part (i) of the same Lemma (and one may observe that each product of operators is defined on all of $H$).

    We now show that $Y(v,f)\underline{A}$ commutes with $(Y(u,g)\underline{B})^*$ (the latter is the closure of $\underline{B}^\dagger Y(u',\bar g)$ by Lemma~\ref{lem: BOSMSO basic properties}).
    We have:
    \[
     Y(v,f)\underline{A}\;\! \underline{B}^\dagger Y(u',\bar g) = \underline{B}^\dagger \big(Y(v,f)\underline{A}\big) Y(u',\bar g) \subset \underline{B}^\dagger Y(u', \bar g)  Y(v,f)\underline{A},
    \]
    where the first step is part (i) of Lemma~\ref{lem: BOSMSO commuting}, and the second step is part (ii) of the same Lemma.
    Each term of the above is a bounded operator, and the left-hand side is densely defined (on all of the domain of $Y(u',\bar g)$). 
    Hence taking closures yields that $Y(v,f)\underline{A}$ commutes with $(Y(u,g)\underline{B})^*$. This completes the proof of the locality axiom.

    We now consider covariance of the net. We begin by showing that $\cC_V$ is a \emph{M\"obius-covariant} net, i.e., we show that the assignment $I \mapsto \cC_V(I)$ is equivariant with respect to $\Mob = \Aut(\bbD)$.
    Fix an interval $I$ and a M\"obius transformation $\varphi \in \Mob$.
    The action of $\varphi$ on $H$ is given by $A_\varphi$, and we must show that $A_\varphi \cC_V(I) A_\varphi^\dagger \subset \cC_V(\varphi(I))$.
    Since $A_\varphi \Ann_c(I) A_\varphi^\dagger = \Ann_c(\varphi(I))$, this amounts to showing that 
    \begin{equation}\label{eqn: bosmso transform under mob}
    A_\varphi Y(v,f)\underline{A} A_\varphi^\dagger \in \cC_V(\varphi(I))        
    \end{equation}
     when $\underline{A} \in \Emb_c(I)$ and the support of $f$ is disjoint from $\partial_{in} A$.
    
    Recall that a vector $u \in V$ is called quasiprimary if it is an eigenvector for $L_0$ and annihilated by $L_1$.
    We claim that it is enough to establish \eqref{eqn: bosmso transform under mob} when $v$ is quasiprimary.
    Indeed, every vector $v \in V$ is a linear combination of vectors $L_{-1}^k u$ with $u$ quasiprimary, and it is straightforward to verify that when $v$ has conformal dimension $d$, we have the relation $Y(L_{-1}v,f) = Y(v,if'-df)$, where $f'=\tfrac{df}{d\theta}$.
    It follows that every operator of the form $Y(v,f)\underline{A}$ is a linear combination of other operators of the same form with $v$ quasiprimary, and it therefore suffices to establish \eqref{eqn: bosmso transform under mob} under the additional assumption that $v$ is quasiprimary.

    Let $v\in V$ be quasiprimary, and let $\varphi\in \Mob$. We first note that
    \[
    A_\varphi \big(Y(v,f)\underline{A}\big) A_\varphi^\dagger = \big(A_\varphi Y(v,f) A_\varphi^\dagger \big) \big(A_\varphi\underline{A}A_\varphi^\dagger \big).
    \]
    It is clear by definition that $A_\varphi \underline{A} A_\varphi^\dagger \in \Emb_c(\varphi(I))$.
    By \cite[Thm. 3.8]{RaymondTanimotoTener22}, there is a function $\tilde f \in C^\infty(S^1)$ with $\mathrm{supp} \tilde f = \varphi(\mathrm{supp} f)$  such that the identity $A_\varphi Y(v,f) A_\varphi^\dagger = Y(v,\tilde f)$
    holds on a common core of both operators, and therefore holds as an identity of unbounded operators.
    Hence
    \begin{equation}\label{eqn: mobius covariance of BOSMSO}
    A_\varphi Y(v,f)\underline{A} A_\varphi^\dagger = Y(v,\tilde f) \big( A_\varphi \underline{A} A_\varphi^\dagger \big)
    \end{equation}
    lies in the generating set of $\cC_V(\varphi(I))$.

    We have now shown that $\cC_V$ is a M\"obius-covariant net.
    As in the proof of Lemma~\ref{lem: BOSMSO commuting}, let $\rho$ be the representation of the Virasoro conformal net $\cA_c$ on $H$ induced by the positive energy representation of $\Vir$.
    By construction, $\cC_V(I)$ contains $\rho_I(\cA_c(I))$ for each interval $I$, and this net of inclusions is a local extension in the sense of \cite[Def. 3.1]{Carpi04}.
    Hence, by \cite[Prop. 3.7]{Carpi04}, the net $\cC_V$ is diffeomorphism covariant with respect to the representation of $\Diff_c(S^1)$ induced by $\rho$, completing the proof.
\end{proof}

We can now prove the main result of this section.

\begin{thm}\label{thm: BOSMSO iff AQFT local}
    Let $V$ be a unitary VOA.
    Then $V$ has bounded one-side-mollified smeared operators if and only if $V$ is AQFT-local.
    If $V$ satisfies these conditions, then the conformal net $\cC_V$ constructed from bounded one-side-mollified smeared operators (Lemma~\ref{lem: BOSMSO net}) coincides with the conformal net $\cA_V$ constructed from AQFT-locality (Construction~\ref{ex: CN from AQFT local VOA}).
\end{thm}
\begin{proof}
First assume that $V$ is AQFT-local, and let $\cA_V$ be the corresponding conformal net.
As $V$ is equal to the VOA associated to the conformal net $\cA_V$ (by \cite[Thm. 8.9]{HenriquesTenerWorms}), it follows from \cite[Prop. 8.4]{HenriquesTenerWorms} that $V$ has bounded one-side-mollified smeared operators.
The algebra $\cA_V(I)$ contains $\Ann_c(I)$ by \cite[Thm. 7.4]{HenriquesTenerIntegratingax}, and contains $Y(v,f)\underline{A}$ by \cite[Prop. 8.4]{HenriquesTenerWorms}\footnote{%
The cited Proposition only asserts that $Y(v,f)\underline{A} \in \cA_V(I)$ under the additional assumption that $0 \not \in A$. However, it follows from \eqref{eqn: mobius covariance of BOSMSO} and the M\"obius covariance of $\cA_V$ that $Y(v,f)\underline{A} \in \cA_V(I)$ without this additional requirement.}%
.
Hence $\cC_V(I) \subset \cA_V(I)$ for all intervals $I$, and so $\cA_V = \cC_V$ by \cite[Lem. 2.2]{KawahigashiLongo04}.

Let us now assume that $V$ has bounded one-side-mollified smeared operators.
We wish to show that $V$ is AQFT local.
Let $\cC_V$ be the corresponding conformal net, and let $W$ be the unitary VOA associated to this conformal net by \cite{HenriquesTenerWorms}, with the same underlying vector space as $V$.
The VOA $W$ is AQFT-local by Theorem~\ref{thm: worms}, so it is enough to show that $V=W$.
By construction, $W$ has the same inner product, Virasoro field and vacuum vector as $V$. It remains to check that the state-field correspondences coincide.
We have
\[
\cC_V = \cA_{W} = \cC_{W}=:\cA,
\]
where the first equality is Theorem~\ref{thm: worms}, and the second equality follows from the first part of this proof.
Fix $v \in V$, and $f \in C^\infty(S^1)$ supported in some interval $J$.
Pick an interval $I$ whose interior contains $J$, and an annulus $\underline{A} \in \Emb_c(I)$ with standard outgoing boundary such that the support of $f$ is disjoint from $\partial_{in} A$.
By choosing $A$ sufficiently small, we may assume that the image of $\underline{A}$ contains $V$ (\cite[Lem~7.9]{HenriquesTenerWorms}).
Write $\underline{A} = A_g \underline{A}_\varphi$ where $A_g \in \Univ$, $\varphi \in \Diff(S^1)$, and $\underline{A}_\varphi$ is an appropriate lift.

Observe that $\underline{A}_\varphi^\dagger\Omega$ is a separating vector for $\cA(I)$.
Indeed, if $x\underline{A}_\varphi^\dagger\Omega = 0$ for some $x \in \cA(I)$, then $(\underline{A}_\varphi x \underline{A}_\varphi^\dagger)\Omega = 0$, whence $\underline{A}_\varphi x \underline{A}_\varphi^\dagger = 0$ since $\Omega$ is separating for $\cA(\varphi(I))$.
It follows that $x = 0$, as claimed.

The value of $Y^V(v,f)\Omega$ is determined by $v$, $f$, and the operators $L_n$ (in fact just $L_0$ and $L_{-1}$). Hence $Y^V(v,f)\Omega = Y^{W}(v,f)\Omega$.
It follows that
\[
Y^V(v,f)\underline{A}\;\! \underline{A}_\varphi^\dagger\Omega = Y^V(v,f)\Omega = Y^{W}(v,f)\Omega = Y^{W}(v,f)\underline{A}\;\! \underline{A}_\varphi^\dagger\Omega.
\]
Since $Y^V(v,f)\underline{A}$ and $Y^{W}(v,f)\underline{A}$ both lie in $\cA(I)$, and $ \underline{A}_\varphi^\dagger\Omega$ is separating for this algebra, we conclude that the two operators are identical.
Since the image of $\underline{A}$ contains $V$, it follows that $Y^V(v,f)u = Y^{W}(v,f)u$ for all $u \in V$.
This identity was established for functions $f$ supported in some interval, but using a partition of unity we may extend it to all $f \in C^{\infty}(S^1)$.
In particular the modes of the vector $v$ for the vertex algebra structures $V$ and $W$ coincide, and we conclude that $V$ and $W$ have the same state-field correspondence, as required.
\end{proof}

\begin{rem}\label{rem: alternate proof}
The most involved step in the proof of Theorem~\ref{thm: BOSMSO iff AQFT local} is to show that having bounded one-side-mollified smeared operators implies AQFT-locality, which is accomplished by constructing the conformal net $\cC_V$ (and checking that this is a conformal net in Lemma~\ref{lem: BOSMSO net}).
We briefly remark on a less direct proof which avoids the construction of $\cC_V$.
Let $V$ be a unitary VOA with bounded one-side-mollified smeared operators, and let $\cA_V$ be the net of algebras generated by smeared fields (as in Construction~\ref{ex: CN from AQFT local VOA}). 
It was shown in \cite[Cor. 6.6]{TenerBisognanoWichmann} that AQFT-locality of $V$ is equivalent to the vacuum vector $\Omega$ being separating for the von Neumann algebra $\cA_V(I)$ for any fixed interval $I$, which is in turn equivalent to $\Omega$ being cyclic for $\cA_V(I)'$.
Lemma~\ref{lem: BOSMSO commuting}(ii) implies that the bounded operators $Y(v,f)\underline{A}$ lie in $\cA_V(I)'$ when $f$ and $\underline{A}$ are supported in an interval disjoint from $I$.
From here, one may deduce that $\Omega$ is cyclic for $\cA_V(I)'$, and it follows that $V$ is AQFT-local.
We have given a more direct argument in Lemma~\ref{lem: BOSMSO net} and Theorem~\ref{thm: BOSMSO iff AQFT local} to avoid appearing to depend on the entire content of the article \cite{TenerBisognanoWichmann}\footnote{The article \cite{TenerBisognanoWichmann} is concerned with both unitary and non-unitary VOAs. If one is only concerned with unitary VOAs, then a much more direct argument may be given for \cite[Cor. 6.6]{TenerBisognanoWichmann}; in fact, similar statements appear in much earlier works, such as \cite[Thm. 3(f)]{BisognanoWichmann75}.}%
.
\end{rem}

\section{Equivalence of regularity conditions}
\label{Sec: diamond-regularity}

Recall (Definitions~\ref{re-def: integrable VOA} to~\ref{def: Intro Def 1.6}) that we have introduced a family of functional-analytic regularity conditions on a unitary VOA. 
The first goal of this section is to address the equivalence of the following regularity conditions for a unitary VOA $V$:
\begin{equation}
\label{eq; 4 <=>'s}
\text{\begin{tikzpicture}[scale=.4, baseline = -2]
\draw (0,0) circle (1);
\draw (145:1) 
.. controls ++(55:.5) and ++(90:.8) ..
(0,.15) -- (0,-.15)
.. controls ++(-90:.8) and ++(-55:.5) ..
(-145:1);
\draw (35:1) 
.. controls ++(125:.5) and ++(90:.8) ..
(0,.15) -- (0,-.15)
.. controls ++(-90:.8) and ++(-125:.5) ..
(-35:1);
\end{tikzpicture}\!\;-regular}
\quad\Leftrightarrow
\quad
\text{\begin{tikzpicture}[scale=.4, baseline = -2]
\draw (0,0) circle (1);
\draw (155:1) 
.. controls ++(65:.5) and ++(90:.8) ..
(-.15,0)
.. controls ++(-90:.8) and ++(-65:.5) ..
(-155:1);
\draw (25:1) 
.. controls ++(115:.5) and ++(90:.8) ..
(.15,0)
.. controls ++(-90:.8) and ++(-115:.5) ..
(-25:1);
\end{tikzpicture}\!\;-regular}
\quad\Leftrightarrow
\quad
\text{\begin{tikzpicture}[scale=.4, baseline = -2]
\draw (0,0) circle (1);
\draw (.5,0) circle (.2);
\draw (145:1) 
.. controls ++(55:.5) and ++(90:.8) ..
(.1,0)
.. controls ++(-90:.8) and ++(-55:.5) ..
(-145:1);
\end{tikzpicture}\!\;-regular
}
\quad\Leftrightarrow
\quad
\text{\begin{tikzpicture}[scale=.4, baseline = -2]
\draw (0,0) circle (1);
\filldraw (.5,0) circle (.05);
\draw (135:1) 
.. controls ++(45:.5) and ++(90:.8) ..
(.1,0)
.. controls ++(-90:.8) and ++(-45:.5) ..
(-135:1);
\end{tikzpicture}\!\;-regular.
}\vspace{1mm}
\end{equation}
Reading from left-to-right, the first of these conditions we also call $\triangle$-regularity, the second we call $\diamondsuit$-regularity, and the fourth we call integrability.
We first note that, as a consequence of Theorem~\ref{thm: AQFTlocal iff integrable} and \cite[Thm 3.6 + Cor. A.1]{HenriquesTenerGenusZeroax}, integrability implies $\diamondsuit$-regularity.
The new contribution of this section is the fact that $\diamondsuit$-regularity also implies $\triangle$-regularity (Proposition~\ref{prop: integrable implies triangle regular}).
Together with the obvious implications listed in \eqref{eq: 6 regularity conditions}, this establishes all the equivalences in \eqref{eq; 4 <=>'s}.

The second goal of this section is to show that integrable VOAs automatically satisfy the condition `polynomial energy bounds' introduced in \cite{CKLW18}, and thereby show that integrability is equivalent to the notion of \emph{strong locality} introduced in the same article. The main idea in that subsection was obtained by conversation with ChatGPT Astra (the exposition is ours).

Finally, at the end of this section, we summarize the various conditions which are known to be equivalent to integrability.

\subsection{$\diamondsuit$- and $\triangle$-regularity}

Let $V$ be a unitary VOA, with Hilbert space completion $H$.
Recall from Definition~\ref{def: point insertion in lifted disc} that we have vectors $| v_1 \cdots v_n \rangle_{\underline D}\in H$ associated to every lifted disc $\underline D$ together with points $z_1,\ldots,z_n\in\mathring D$ in the interior and vectors $v_j \in V(z_j)$.
There is a related construction which does not require a lift of $D$, and instead produces vectors 
\begin{equation}\label{eq: points in discs}
| v_1 \cdots v_n \rangle_D := [(f, | f_*v_1 \cdots f_*v_n \rangle_{\bbD})]\in H(D)
\end{equation}
in the `coordinate-free Hilbert space' 
\[
H(D)=
\big\{
(f,\xi)\,\big|\,f:D\stackrel{\cong}\to \bbD,\, \xi \in H
\big\}\big/\!\!\tikz[baseline=0]{\node[scale=.9] at (0,0){$(f,\xi)\sim(\gamma\circ f,U_\gamma(\xi))$ for $\gamma\in \Mob$};}
\]
associated to $D$.
Note that when $D=\bbD$, this construction agrees with the one in Definition~\ref{def: point insertion in lifted disc}.

By construction, the vectors \eqref{eq: points in discs} are evidently functorial with respect to holomorphic isomorphisms of discs.
They are also functorial with respect to antiholomorphic isomorphisms:

\begin{lem}\label{lem: antiunitary functoriality}
Let $f:D_1\to D_2$ be an antiholomorphic isomorphism of discs.
Then the map $V:H(D_1)\to H(D_2)$ given by $V([(g,\xi)]) = [(\vartheta \circ g \circ f^{-1}, \Theta \xi)]$, where $\vartheta(z)=\bar z$, is antiunitary and
satisfies
\begin{equation}\label{eq: with vartheta}
V(|v_1 \cdots v_n \rangle_{D_1}) = | f_*v_1 \cdots f_* v_n \rangle_{D_2}.
\end{equation}
\end{lem}
\begin{proof}
We may assume without loss of generality that $D_1=D_2=\bbD$, and that $f=\vartheta$, in which case equation \eqref{eq: with vartheta} becomes
\[
\Theta (|v_1 \cdots v_n \rangle) = |\vartheta_* v_1 \cdots \vartheta_* v_n \rangle.
\]
By holomorphicity, it suffices to establish this relation when $\abs{z_1} > \cdots > \abs{z_n}$, in which case the statement becomes (in standard vertex algebra notation)
\[
\Theta\big(Y(v_1,z_1) \ldots Y(v_n,z_n)\Omega\big)
=
Y(\Theta v_1,\bar z_1) \ldots Y(\Theta v_n,\bar z_n)\Omega,
\]
which follows from the fact that $\Theta$ is an antilinear VOA automorphism.
\end{proof}

We also have the following comparison of point insertions in parametrised versus unparametrised discs:

\begin{lem}\label{lem: unitary implementing diffeomorphism VOA} 
Let $D$ be a disc, with boundary parametrisation $\varphi:S^1\to \partial D$, and let $\underline D$ be a
lift of $(D,\varphi)$.
Then there exists a unitary operator $U:H \to H(D)$ and scalar $c \in \bbC^\times$ such that
\[
U| v_1 \cdots v_n \rangle_{\underline D} = c \cdot |v_1 \cdots v_n\rangle_D
\]
for all collections of distinct points $z_1, \ldots, z_n \in \mathring D$  and vectors $v_j \in V(z_j)$.
\end{lem}
\begin{proof}
We assume without loss of generality that $D = \bbD$, so that $\varphi \in \Diff(S^1)$.
In this case, by setting $f=\id$ in \eqref{eq: VOA insertions in abstract disc},
\[
|v_1 \cdots v_n \rangle_{\underline D} =  \underline A \cdot |v_1 \cdots v_n\rangle
\]
where $\underline A = \underline D \setminus \mathring \bbD$.
By definition of $\underline D$, the annulus $\underline A$ is a lift of $\varphi$, and hence acts on $H$ by a scalar multiple of a unitary.
\end{proof}

By definition, a unitary VOA $V$ is $\diamondsuit$-regular (Definition~\ref{def: diamond-regularity}) if
for every disc $D$, every pair of disjoint subdiscs $D_1, D_2 \subset D$, and every pair of interior points $z_1\in \mathring D_1$, $z_2\in \mathring D_2$
the map $V(z_1)\otimes V(z_2)\to H(D):u\otimes v\mapsto |u \, v\rangle_D$
extends to a bounded linear map
$H(D_1) \otimes H(D_2) \to H(D)$.
The crucial result \cite[Thm 3.6 + Cor. A.1]{HenriquesTenerGenusZeroax}\footnote{The vectors associated to point insertions appearing in the statement of \cite[Cor. A.1]{HenriquesTenerGenusZeroax} are defined to be the ones associated to the conformal net $\cA$. These coincide with the notion of point insertion associated with the VOA $V$  (see Remark~\ref{rem: point insertions VOA vs CN}).
} from our earlier paper shows that every integrable VOA is $\diamondsuit$-regular.
It in fact proves something slightly stronger:

\begin{lem}\label{lem: strengthened diamond regularity}
Let $V$ be an integrable VOA.
Then for every disc $D$ and every pair of disjoint subdiscs $D_1, D_2 \subset D$, the densely defined map
\[
\begin{split}
H(D_1) \otimes H(D_2) &\dashrightarrow H(D)\\
| u_1 \cdots u_n \rangle_{D_1} \otimes
| v_1 \cdots v_m \rangle_{D_2}
&\mapsto
| u_1 \cdots u_n \,
v_1 \cdots v_m \rangle_{D}
\end{split}
\]
extends to a bounded linear map
\[
H(D_1) \otimes H(D_2) \to H(D).
\]
\end{lem}

The goal of this section is to prove $\triangle$-regularity as a consequence of $\diamondsuit$-regularity.
By definition, $V$ is $\triangle$-regular (Definition~\ref{def: Intro Def 1.6}) if
for every disc $D$, every pair of subdiscs with disjoint interiors $D_1, D_2 \subset D$, and every pair of interior points $z_1\in \mathring D_1$, $z_2\in \mathring D_2$
the map $V(z_1)\times V(z_2)\to H(D):(u,v)\mapsto |u \, v\rangle_D$
extends to a bounded bilinear map
$H(D_1) \times H(D_2) \to H(D)$.
As $\triangle$-regularity evidently implies integrability, this will establish the equivalence between these notions.
We will prove the following slightly stronger statement:
\begin{prop}\label{prop: integrable implies triangle regular}
Let $V$ be an integrable VOA.
Then for every disc $D$ and every pair of subdiscs $D_1, D_2 \subset D$ with disjoint interiors, the densely defined bilinear map
\[
\begin{split}
H(D_1) \times H(D_2) &\dashrightarrow H(D)\\
\big(| u_1 \cdots u_n \rangle_{D_1}, \,\,
| v_1 \cdots v_m \rangle_{D_2}\big)
&\mapsto
| u_1 \cdots u_n \,
v_1 \cdots v_m \rangle_{D}
\end{split}
\]
extends to a bounded bilinear map
\[
H(D_1) \times H(D_2) \to H(D).
\]
\end{prop}

Before proving Proposition~\ref{prop: integrable implies triangle regular}, we establish an analog of Lemma~\ref{lem: inner product of lifted discs with insertions} for 
the vectors
$| v_1 \cdots v_n \rangle_D \in H(D)$
defined in \eqref{eq: points in discs}.
Recall that given a closed genus zero Riemann surface $P$, distinct points $z_1, \ldots, z_n \in P$, and vectors $v_j \in V(z_j)$, we defined the correlator $\langle v_1 \cdots v_n \rangle_P$ in Definition~\ref{def: correlators on P}.

\begin{lem}\label{lem: pairing of unlifted discs with insertions}
Let $V$ be a unitary VOA.
Let $D_1$ and $D_2$ be two discs, and let $\varphi:\partial D_1\to \partial D_2$ be an orientation reversing diffeomorphism.
Then there exists a unique bilinear perfect pairing
\begin{equation}\label{eq: inner product with <...>_P}
(\, - \,,\, - \,)_\varphi:H(D_1)\times H(D_2)\to \bbC
\end{equation}
satisfying
\[
( | u_1 \cdots u_n \rangle_{D_1}, |v_1 \cdots v_m \rangle_{D_2})_\varphi = \langle u_1 \cdots u_n \, v_1 \cdots  v_m \rangle_{D_1\cup_\varphi D_2}
\]
for all $z_j \in \mathring D_1$, $w_j \in \mathring D_2$, $u_j \in V(z_j)$, $v_j \in V(w_j)$.

The resulting isomorphism $H(D_2) \to \overline{H(D_1)}$ is a scalar multiple of a unitary.
\end{lem}
\begin{proof}
    Let $\iota:D_2 \to D_2^\dagger$ be the antiholomorphic `identity' map, and for point insertions $v_j$ in $\mathring D_2$ we write $\bar v_j$ for the pushforward of $v_j$ under $\iota$.
    Let $V:H(D_2) \to H(D_2^\dagger)$ be the antiunitary map induced by $\iota$, which satisfies
     \begin{equation}\label{eqn: V on lifted disc insertions}
    V|v_1 \cdots v_m \rangle_{D_2} = |\bar v_1 \cdots \bar v_m \rangle_{D_2^\dagger}
    \end{equation}
    by Lemma~\ref{lem: antiunitary functoriality}.
    
    Let $\gamma: S^1 \to \partial D_1$ be an orientation preserving diffeomorphism.
    Then both
    $(D_1,\gamma)$ and $(D^\dagger_2,\varphi\circ \gamma)$ represent elements of $\cT$.
    By Lemma~\ref{lem: unitary implementing diffeomorphism VOA}, we may choose lifts $\underline D_1$ and $\underline D_2^\dagger$ and unitary operators
    $U_1:H(\bbD) \to H(D_1)$ and $U_2:H(\bbD) \to H(D_2^\dagger)$
    such that
    \begin{equation}\label{eqn: U1 and U2 on lifted disc insertion}
    U_1| u_1 \cdots u_n \rangle_{\underline D_1} = | u_1 \cdots u_n \rangle_{D_1}, \qquad
    U_2| \bar v_1 \cdots \bar v_m \rangle_{\underline D_2^\dagger} = | \bar v_1 \cdots \bar v_m \rangle_{D_2^\dagger}.
    \end{equation}
    
    The bilinear form
    \[
    ( \, - \, , \, - \,) := \ip{\underline D_1, \underline D_2^\dagger}^{-1} \cdot  \big\langle\, - \, , U_1U_2^*V \, - \,\big\rangle_{H(D_1)},
    \]
    is a perfect pairing, and
    satisfies
    \begin{align*}
        ( | u_1 \cdots u_n \rangle_{D_1}, |v_1 \cdots v_m \rangle_{D_2}) &= 
        \ip{\underline D_1, \underline D_2^\dagger}^{-1} \big\langle U_1^*| u_1 \cdots u_n \rangle_{D_1}, U_2^*V|v_1 \cdots v_m \rangle_{D_2}\big\rangle\\
        &= \ip{\underline D_1, \underline D_2^\dagger}^{-1} \big\langle | u_1 \cdots u_n \rangle_{\underline D_1}, |\bar v_1 \cdots  \bar v_m \rangle_{\underline D_2^\dagger}\big \rangle\\
        &= \langle u_1 \cdots u_n \, v_1 \cdots v_m \rangle_{D_1 \cup_\varphi D_2},
    \end{align*}
    where the first equality is the definition of the bilinear form, the second equality is \eqref{eqn: V on lifted disc insertions} and \eqref{eqn: U1 and U2 on lifted disc insertion}, and the third equality is Lemma~\ref{lem: inner product of lifted discs with insertions}.
\end{proof}

We can now give the proof of the main result of this subsection:

\noindent
\begin{proof}[Proof of Proposition~\ref{prop: integrable implies triangle regular}.\,]
Identify $D$ with the standard unit disc $\bbD$, and assume without loss of generality that $\partial \bbD \cap \partial D_1$, $\partial \bbD \cap \partial D_2$ and
$\partial D_1 \cap \partial D_2$ are all intervals (otherwise replace $D_1$ and $D_2$ by larger discs satisfying those properties, and invoke the fact that the map~\eqref{eqY} is bounded).

Let $\imath:\bbC P^1\to \bbC P^1, \imath(z):=\bar z^{-1}$ be the inversion map.
We must show that there exists a constant $C>0$ such that
$\big\|\,|u_1\ldots u_n \, v_1\ldots v_m\rangle_{\bbD}\big\|^2
\le 
C
\big\||u_1\ldots u_n\rangle_{D_1}\big\|^2
\big\||v_1\ldots v_m\rangle_{D_2}\big\|^2$.
By Lemma~\ref{lem: inner product of lifted discs with insertions},
we can rewrite the left-hand side of that inequality as 
\[
\big\|\,|u_1\ldots u_n \, v_1\ldots v_m\rangle_{\bbD}\big\|^2 = \big\langle u_1\ldots u_n \, v_1\ldots v_m \, \imath_*(u_1)\ldots \imath_*(u_n) \, \imath_*(v_1)\ldots \imath_*(v_m)\big\rangle_{\bbC P^1}
\]
and so we must show
\begin{equation}\label{EQ bounded}
\Big\langle u_1 \ldots u_n \, v_1 \ldots v_m \, \imath_*(u_1) \ldots \imath_*(u_n) \, \imath_*(v_1) \ldots \imath_*(v_m)\Big\rangle_{\bbC P^1} 
\le
C
\Big\||u_1 \ldots u_n\rangle_{D_1}\Big\|^2
\Big\||v_1 \ldots v_m\rangle_{D_2}\Big\|^2 .
\end{equation}
Consider the decomposition $\bbC P^1=\widehat D_1\cup \widehat D_2$ of the Riemann sphere into the following two discs $\widehat D_1$, $\widehat D_2$, with 
$\partial \widehat D_1=\partial \widehat D_2$:
\[
\widehat D_1:=\,\,\begin{tikzpicture}[baseline = -2]
\fill [fill=gray!25]
(0,.15) -- (0,-.15)
.. controls ++(-90:.8) and ++(-55:.5) ..
(-145:1) arc (360-145:145:1)
.. controls ++(57:.6) and ++(-90:.7) ..
(0,1.8) -- (0,2.5) -- (2.5,2.5) -- (2.5,-2.5) -- (0,-2.5) -- (0,-1.8)
.. controls ++(90:.7) and ++(180+57:.6) .. (-35:1) arc (-35:35:1)
.. controls ++(125:.5) and ++(90:.8) ..
(0,.15)
;
\draw [line width=1]
(0,.15) -- (0,-.15)
.. controls ++(-90:.8) and ++(-55:.5) ..
(-145:1) arc (360-145:145:1)
.. controls ++(57:.6) and ++(-90:.7) ..
(0,1.8) -- (0,2.5)(0,-2.5) -- (0,-1.8)
.. controls ++(90:.7) and ++(180+57:.6) .. (-35:1) arc (-35:35:1)
.. controls ++(125:.5) and ++(90:.8) ..
(0,.15)
;
\draw[dashed] (2.5,2.5) rectangle (-2.5,-2.5);
\draw (0,0) circle (1);
\draw (145:1) 
.. controls ++(55:.5) and ++(90:.8) ..
(0,.15) -- (0,-.15)
.. controls ++(-90:.8) and ++(-55:.5) ..
(-145:1);
\draw (35:1) 
.. controls ++(125:.5) and ++(90:.8) ..
(0,.15) -- (0,-.15)
.. controls ++(-90:.8) and ++(-125:.5) ..
(-35:1);
\draw
(145:1) 
.. controls ++(57:.6) and ++(-90:.7) ..
(0,1.8) -- (0,2.5);
\draw
(35:1) 
.. controls ++(180-57:.6) and ++(-90:.7) ..
(0,1.8);
\draw
(-145:1) 
.. controls ++(-57:.6) and ++(90:.7) ..
(0,-1.8) -- (0,-2.5);
\draw
(-35:1) 
.. controls ++(180+57:.6) and ++(90:.7) ..
(0,-1.8);
\node at (-.5,0) {$\scriptstyle D_1$};
\node at (.5,0) {$\scriptstyle D_2$};
\node at (-1.5,1.5) {$\scriptstyle \imath (D_1)$};
\node at (1.5,1.5) {$\scriptstyle \imath(D_2)$};
\end{tikzpicture}
\qquad\text{and}\qquad
\widehat D_2:=\,\,
\begin{tikzpicture}[baseline = -2, rotate=180]
\fill [fill=gray!25]
(0,.15) -- (0,-.15)
.. controls ++(-90:.8) and ++(-55:.5) ..
(-145:1) arc (360-145:145:1)
.. controls ++(57:.6) and ++(-90:.7) ..
(0,1.8) -- (0,2.5) -- (2.5,2.5) -- (2.5,-2.5) -- (0,-2.5) -- (0,-1.8)
.. controls ++(90:.7) and ++(180+57:.6) .. (-35:1) arc (-35:35:1)
.. controls ++(125:.5) and ++(90:.8) ..
(0,.15)
;
\draw [line width=1]
(0,.15) -- (0,-.15)
.. controls ++(-90:.8) and ++(-55:.5) ..
(-145:1) arc (360-145:145:1)
.. controls ++(57:.6) and ++(-90:.7) ..
(0,1.8) -- (0,2.5)(0,-2.5) -- (0,-1.8)
.. controls ++(90:.7) and ++(180+57:.6) .. (-35:1) arc (-35:35:1)
.. controls ++(125:.5) and ++(90:.8) ..
(0,.15)
;
\draw[dashed] (2.5,2.5) rectangle (-2.5,-2.5);
\draw (0,0) circle (1);
\draw (145:1) 
.. controls ++(55:.5) and ++(90:.8) ..
(0,.15) -- (0,-.15)
.. controls ++(-90:.8) and ++(-55:.5) ..
(-145:1);
\draw (35:1) 
.. controls ++(125:.5) and ++(90:.8) ..
(0,.15) -- (0,-.15)
.. controls ++(-90:.8) and ++(-125:.5) ..
(-35:1);
\draw
(145:1) 
.. controls ++(57:.6) and ++(-90:.7) ..
(0,1.8) -- (0,2.5);
\draw
(35:1) 
.. controls ++(180-57:.6) and ++(-90:.7) ..
(0,1.8);
\draw
(-145:1) 
.. controls ++(-57:.6) and ++(90:.7) ..
(0,-1.8) -- (0,-2.5);
\draw
(-35:1) 
.. controls ++(180+57:.6) and ++(90:.7) ..
(0,-1.8);
\node at (-.5,0) {$\scriptstyle D_2$};
\node at (.5,0) {$\scriptstyle D_1$};
\node at (-1.5,-1.5) {$\scriptstyle \imath (D_2)$};
\node at (1.5,-1.5) {$\scriptstyle \imath(D_1)$};
\end{tikzpicture}
\]
The disc $\widehat D_1$ contains both $D_1$ and $\imath(D_2)$, while $\widehat D_2$ contains both $D_2$ and $\imath(D_1)$.

By Lemma~\ref{lem: strengthened diamond regularity}, the sesquilinear maps
\begin{gather}
\label{EQ1}
H(D_1) \times H(D_2) \to H(\widehat D_1): (|u_1\ldots u_n\rangle_{D_1},|v_1\ldots v_m\rangle_{D_2})\mapsto | u_1\ldots u_n \imath_*(v_1)\ldots \imath_*(v_m)\rangle_{\widehat D_1}
\\
\label{EQ2}
H(D_2) \times H(D_1) \to H(\widehat D_2): (|u_1\ldots u_n\rangle_{D_2},|v_1\ldots v_m\rangle_{D_1})\mapsto | u_1\ldots u_n \imath_*(v_1)\ldots \imath_*(v_m)\rangle_{\widehat D_2}\end{gather}
are bounded. And by Lemma~\ref{lem: pairing of unlifted discs with insertions}, so is the bilinear map
\begin{equation}\label{EQ3}
H(\widehat D_1) \times H(\widehat D_2) \to \bbC : 
(| u_1 \ldots u_n\rangle_{\widehat D_1} , 
| u'_1 \ldots u'_m\rangle_{\widehat D_2})
\mapsto 
\langle u_1 \ldots u_n u'_1 \ldots u'_m\rangle_{\bbC P^1}.
\end{equation}
The composition
\[
\begin{split}
\eqref{EQ3}\circ (\eqref{EQ1}\times \eqref{EQ2}):
H(D_1)\times H(D_2) \times H(D_1)\times H(D_2) &\to\, \bbC
\\
\big(|u_1 \ldots u_n\rangle_{D_1},|v_1 \ldots v_m\rangle_{D_2},|u'_1 \ldots u'_{n'}\rangle_{D_1},|v'_1 \ldots v'_{m'}&\rangle_{D_2}\big)
\\
\mapsto 
\big\langle u_1 \ldots u_n v_1 \ldots v_m 
\imath_*(u'_1) &\ldots \imath_*(u'_{n'})
\imath_*(v'_1) \ldots \imath_*(v'_{m'})
\big\rangle_{\bbC P^1}
\end{split}
\]
is therefore also bounded. The main claim \eqref{EQ bounded} then follows by setting $u'_i=u_i$ and $v'_j=~v_j$.
\end{proof}

\subsection{Polynomial energy bounds}
\label{sec: Polynomial energy bounds}

The goal of this subsection is to show that if $V$ is an integrable VOA, then it satisfies polynomial energy bounds in the sense of \cite{CKLW18}.
Given a unitary VOA $V$ and a vector $v \in V$, the field $Y(v,z)$ satisfies \emph{polynomial energy bounds} if there exist positive integers $s,k$  and a constant $M > 0$ such that, for all $u \in V$ and $n \in \bbZ$ we have
\[
\norm{v_nu} \le M(\abs{n}+1)^s \norm{(L_0+1)^k u}.
\]
Here, $v_n$ refers to the degree-shifted mode, i.e. the endomorphism of $V$ defined by $Y(v,z) = \sum_{n \in \bbZ} v_n z^{-n-d}$ when $v$ is homogeneous with degree $d$ (and extended linearly otherwise).
The VOA $V$ is called \emph{energy-bounded} if the fields $Y(v,z)$ satisfy polynomial energy bounds for all $v \in V$ (although the integers $s$ and $k$ will depend on $v$).
In \cite[\S6]{CKLW18}, a unitary VOA is defined to be \emph{strongly local} if it is energy bounded and AQFT-local (and this final condition is equivalent to integrability by Theorem~\ref{thm: AQFTlocal iff integrable}).
We thus show that strong locality is equivalent to integrability (and hence equivalent to all the other conditions listed in Theorem~\ref{thm: regularity summary} below). 

The main result will follow from the following estimate, which is of interest in its own right:

\begin{prop}\label{prop: annulus independent blow up estimate}
    Let $V$ be an integrable VOA, and let $v \in V$ be homogeneous of conformal dimension $d$.
    Then there exists $C > 0$ such that for any annulus $A$  embedded in the complex plane and any lift $\underline A \in \Ann_c$ of $A$ we have
    \begin{equation}\label{eqn: uniform boundary blow up estimate}
    \norm{\underline A[v(z)]} \le C \norm{\underline A}\operatorname{dist}(z,\partial A)^{-d}
    \end{equation}
    for all $z \in \mathring A$.
    The constant $C$ depends on $v$, but is independent of $A$.
\end{prop}

Proposition~\ref{prop: annulus independent blow up estimate} generalizes and extends a key step in the proof of \cite[Prop. 8.4]{HenriquesTenerWorms}, which established a similar estimate but allowed the constant $C$ to depend on the annulus~$A$.
Before proving Proposition~\ref{prop: annulus independent blow up estimate}, we will prove a pair of lemmas which show that the estimate \eqref{eqn: uniform boundary blow up estimate} transforms appropriately under isomorphisms of embedded annuli.
Our first task is to control the effect of a change of local coordinate induced by such an isomorphism.

Let $z\cdot\bbC[[z]]^\times$ be the group of formal coordinate changes at $z=0$, which is to say formal power series $\alpha_1 z + \alpha_2 z^2 + \cdots$ with $\alpha_1 \ne 0$.
As described in Section~\ref{sec: VOAs}, $f \in z\cdot \bbC[[z]]^\times$ acts on any VOA (or, more generally, any positive energy $\Vir$-module) $V$, and we denote this action by $v \mapsto f_*v$.
We will need a systematic description of $f_*v$ in terms of a fixed spanning set, with quantitative control on the coefficients.
To that end, let $\bbZ^{(\infty)}_+$ denote the space of sequences ${\underline{k}}=(k_1, k_2, \ldots)$ of nonnegative integers $k_j$ with the property that only finitely many of the $k_j$ are nonzero.
For ${\underline{k}} \in \bbZ^{(\infty)}_+$, let
\[
L_{\underline{k}} \,:= L_{1}^{k_1}L_{2}^{k_2} L_3^{k_3} \cdots \, \, .
\]
Define $\abs{\underline k} = \sum j k_j$, so that $L_{\underline k}$ lowers conformal dimension by $\abs{\underline k}$.
For any $v \in V$ we have $f_*v \in \operatorname{span}_{\underline k} L_{\underline k}v$, and the following lemma provides control on the coefficients of $L_{\underline k}v$ that appear in a certain expansion of $f_*v$.

\begin{lem}\label{lem: universal change of coordinate bound}
There exist functions $c_{\underline k}: z\cdot\bbC[[z]]^\times \to \bbC$ indexed by $\underline k \in \bbZ^{(\infty)}_+$ such that for every positive energy $\Vir_c$-module $V$, every vector $v \in V$, and every $f \in z\cdot\bbC[[z]]^\times$ we have
\[
f_*v = \sum_{\,\,\,\underline{k}\,\in\, \bbZ^{(\infty)}_+} c_{\underline k}(f) f'(0)^{L_0} L_{\underline{k}} v,
\]
satisfying: $\exists\, C_{\underline k} > 0$ such that whenever $f$ defines a univalent map $\{\abs{z} \le r\}\to \bbC$ on the disc of radius $r$, we have
\begin{equation}\label{eq: bound for c_k(f)}
\abs{c_{\underline k}(f)} \le C_{\underline k} r^{-\abs{\underline k}}.
\end{equation}
\end{lem}
\begin{proof}
Write $f(z) = z\sum_{n \ge 0} a_n z^n$.
Without loss of generality, it suffices to consider the special case $a_0=1$.
Indeed, assuming the constants $c_{\underline k}(f)$ have been defined when $f'(0)=1$ and the bounds \eqref{eq: bound for c_k(f)} have been established in that case, we may define $c_{\underline k}$ on general functions by the formula $c_{\underline k}(f) :=  c_{\underline k}(
a_0^{-1} \cdot f)$, and those will evidently satisfy \eqref{eq: bound for c_k(f)}.

Assuming $a_0=1$, there exist universal polynomials $b_n = b_n(a_1,a_2,\ldots)$ in the variables $a_1,a_2,\ldots$ such that
    \[
    f_* = e^{b_1 L_1} e^{b_2 L_2} \cdots
    \]
inside a suitable completion of the universal enveloping algebra of $\Vir_c$.
Moreover, if we declare each variable $a_n$ to have degree $n$, then $b_n$ has total degree $n$.
We define $c_{\underline k}(f)$ to be the coefficient of $L_{\underline k}$ obtained by expanding the above product of exponential series.

We claim there exist $C'_n>0$ such that $\abs{b_n(a_1,a_2, \ldots)} \le C'_n r^{-n}$ whenever $f$ defines a univalent function on the disc of radius $r$. 
Since the $b_n$ are homogeneous, it suffices to show $\exists\,C''_n>0$ with $\abs{a_n} \le C''_n r^{-n}$ for all functions $f=z\sum a_n z^n$ as above.\footnote{This holds with sharp coefficients $C''_n=n+1$ by de Branges's theorem, but that is a much deeper result than we need here.}
By the growth theorem for univalent maps (see \cite[Thm. 2.6]{DurenUnivalent}) we have
\[
\abs{f(z)} \le \frac{r^2 \abs{z}}{(r-\abs{z})^2}.
\]
In particular, on the circle of radius $r/2$ we have $\abs{f(z)} \le 2r$. Writing $a_n$ as a contour integral around that circle, Cauchy estimates yield $\abs{a_n} \le C''_n r^{-n}$ as required.

The desired estimate \eqref{eq: bound for c_k(f)} now follows from the above claim by noting that if $\underline k = (k_1, k_2, \ldots)$, then $c_{\underline k}(f)$ is a (universal) scalar multiple of $b_1(f)^{k_1} b_2(f)^{k_2} \cdots$, and therefore inherits the necessary growth estimate from the $b_n$.
\end{proof}

We next note that the estimate \eqref{eqn: uniform boundary blow up estimate} asserted by Proposition~\ref{prop: annulus independent blow up estimate} is not visibly invariant under isomorphisms of embedded annuli, as such isomorphisms do not preserve distance to the boundary, and also are typically not compatible with the local coordinates around the insertions.
The next lemma asserts that the conclusion of the Proposition is nevertheless invariant under such isomorphisms.
\begin{lem}\label{lem: blow up estimate transfer under iso}
    Let $\cF$ be a collection of pairs $(A,z)$, where $A$ is an embedded annulus and $z \in \mathring A$ is a point. Assume that the conclusion of Proposition~\ref{prop: annulus independent blow up estimate} holds for the family $\cF$.
    That is, assume that for every homogeneous vector $v \in V$ with conformal dimension $d$ there exists a constant $C > 0$ such that for every $(A,z) \in \cF$ and every lift $\underline A \in \Ann_c$ of $A$ we have
    \begin{equation}\label{eqn: transfer blow up estimate}
    \norm{\underline A[v(z)]} \le C \norm{\underline A}\mathrm{dist}(z,\partial A)^{-d}.
    \end{equation}
    Let $\cF'$ be the collection of marked embedded annuli $(B,w)$ which are isomorphic to a marked annulus $(A,z)$ in $\cF$.
    Then the conclusion of Proposition~\ref{prop: annulus independent blow up estimate} holds for $\cF'$ as well.
\end{lem}
\begin{proof}
    For each homogeneous vector $v \in V$, let $C_v > 0$ be a constant such that \eqref{eqn: transfer blow up estimate} holds when $(A,z) \in \cF$ and $\underline A$ is a lift of $A$.
    Fix $v \in V$ a homogeneous vector of degree $d$. 
    We must produce a constant $C_v'$ such that \eqref{eqn: transfer blow up estimate} holds for any lift $\underline B$ of an annulus $(B,w) \in \cF'$.
    Let $(B,w) \in \cF'$.
    Then there exists $(A,z) \in \cF$ and an isomorphism $f:B \to A$ such that $f(w)=z$.
    By translating $A$ and $B$ we may assume without loss of generality that $z = w = 0$.
    Let $\underline A$ be the lift of $A$ such that $\underline A$ and $\underline B$ represent the same element of $\Ann_c$.
    By rescaling, we may assume without loss of generality that $\norm{\underline A} = \norm{\underline B} = 1$.
    
    As operators on $H$ (the Hilbert space completion of $V$) we have $B[v] = A[f_*v]$, where we have identified $V \cong V(0)$ in the usual way.
    For $\underline k \in \bbZ^{(\infty)}_+$, let $c_{\underline k}$ and $L_{\underline k}$ be as in Lemma~\ref{lem: universal change of coordinate bound}, so that 
    \begin{equation}\label{eqn: f expansion in proof}
    f_*v = \sum_{\underline k} c_{\underline k}(f) f'(0)^{L_0} 
    L_{\underline k} v.
    \end{equation}
    As $f$ is univalent on a disc about $0$ of radius $\operatorname{dist}(0,\partial B)$, we have 
    \begin{equation}\label{eqn: cf decay in action}
    \abs{c_{\underline k}(f)} \le D_{\underline k} \operatorname{dist}(0,\partial B)^{-\abs{\underline k}}
    \end{equation}
    for constants $D_{\underline k} > 0$.
    We also observe that, by the Koebe One-Quarter theorem \cite[Thm. 2.3]{DurenUnivalent}, we have
    \begin{equation}\label{eqn: boundary distance one quarter}
    \operatorname{dist}(0,\partial A) \ge \tfrac{1}{4}\abs{f'(0)}\operatorname{dist}(0,\partial B).
    \end{equation}
    We then have
    \begin{align*}
\big\|B[v]\big\| = \big\|A[f_*v]\big\|
&\le \sum_{\abs{\underline k} \le d} \abs{c_{\underline k}(f)} \abs{f'(0)}^{d-\abs{\underline k}} \big\|A[L_{\underline{k}} v]\big\|\\
&\le \sum_{\abs{\underline k} \le d} C_{L_{\underline k}v} \abs{c_{\underline k}(f)} \abs{f'(0)}^{d-\abs{\underline k}} \mathrm{dist}(0,\partial A)^{-d+\abs{\underline k}}\\
&\le \sum_{\abs{\underline k} \le d} 4^{d-\abs{\underline k}} C_{L_{\underline k}v}\abs{c_{\underline k}(f)} \mathrm{dist}(0,\partial B)^{-d+\abs{\underline k}}\\
&\le \left(\sum_{\abs{\underline k} \le d} 4^{d-\abs{\underline k}} C_{L_{\underline k}v} D_{\underline k} \right) \mathrm{dist}(0,\partial B)^{-d},
\end{align*}
where the first inequality uses the expansion \eqref{eqn: f expansion in proof}, the second is the assumption that marked annuli in $\cF$ satisfy \eqref{eqn: transfer blow up estimate}, the third is \eqref{eqn: boundary distance one quarter}, and the fourth is \eqref{eqn: cf decay in action}.
As the sum in the above inequalities is finite, we have obtained a new constant $C_v'$, as required.
\end{proof}

\begin{proof}[Proof of Proposition~\ref{prop: annulus independent blow up estimate}]
    We first reduce the problem to considering only thick annuli (i.e. annuli whose incoming and outgoing boundary do not intersect).
    Assuming we have a constant $C$ for which \eqref{eqn: uniform boundary blow up estimate} holds for all lifts $\underline A \in \Ann_c$ of thick annuli $A$, we will show that the same inequality \eqref{eqn: uniform boundary blow up estimate} holds (with a possibly different constant) for lifts of arbitrary embedded annuli $A$.
    By Lemma~\ref{lem: blow up estimate transfer under iso}, it suffices without loss of generality to establish this when the outgoing boundary of $A$ is the unit circle.
    For $t>0$, let $B_t$ be the annulus $\{1 \le \abs{z} \le 1+t\}$, with its standard lift to $\Ann_c$.
    Since $\|B_t\|\le 1$ and $B_t\to \mathrm{id}$ strongly,
    we have $\norm{B_t \cup \underline A} \to \norm{\underline A}$ and similarly $\norm{(B_t \cup \underline A)[v(z)]} \to \norm{\underline A[v(z)]}$.
    Moreover, $\operatorname{dist}(z,\partial(B_t \cup A)) \to \operatorname{dist}(z,\partial A)$.
    By assumption, the estimate \eqref{eqn: uniform boundary blow up estimate} is satisfied for each annulus $B_t \cup \underline A$, and taking the limit as $t \searrow 0$ we see that the estimate holds for $\underline A$ as well.
    
    We now must find a constant $C$ for which \eqref{eqn: uniform boundary blow up estimate} holds for all lifts $\underline A$ of embedded thick annuli $A$.
    By rescaling $\underline A$ and composing with diffeomorphisms on both sides, it suffices to consider only the case when $A$ is isomorphic to a round annulus $\{r_1 \le \abs{z} \le r_2\}$, equipped with its standard parametrisations and lift. By Lemma~\ref{lem: blow up estimate transfer under iso} it thus suffices to establish \eqref{eqn: uniform boundary blow up estimate} for precisely these round annuli.

    Every round annulus with a marked point is isomorphic to one of the form $A_{r_1,r_2}:=\{r_1 \le \abs{z} \le r_2\}$ for some $0 < r_1 < 1 < r_2$, with marked point at $z=1$.
    Let $t=\min(1-r_1,r_2-1)$ and set $A_t:=A_{1-t,1+t}$. 
    We may write $A_{r_1,r_2}[v(1)] = B \cup A_t[v(1)]$ or $A_{r_1,r_2}[v(1)] = A_t[v(1)] \cup B$ for some round annulus $B$.
    If we obtain a constant $C$ such that \eqref{eqn: uniform boundary blow up estimate} holds for all annuli $A_t$ with marked point at $z=1$, then the same estimate holds for all $A_{r_1,r_2}$ because
    \[
    \norm{A_{r_1,r_2}[v(1)]} \le \norm{A_t[v(1)]} \le Ct^{-d} = C\operatorname{dist}(1,\partial A_{r_1,r_2})^{-d}.
    \]
    
    We are thus reduced to showing that the family $\{(A_t,1)\}_{0 < t < 1}$ satisfies the conclusion of the proposition, which is to say that for every $v \in V$ with conformal dimension $d$ there exists a constant $C > 0$ such that
    \begin{equation}\label{eq: ineq on norms}
    \norm{A_t[v(1)]} \le C t^{-d}
    \end{equation}
    for all $0 < t < 1$. 
    Since $\norm{A_t[v(1)]}$ remains clearly bounded as $t$ goes to $1$, it suffices to show that \eqref{eq: ineq on norms} holds as $t$ goes to zero. 
    Let $f_t$ be the M\"obius transformation in $\mathrm{PSL}(2,\bbR)$ (i.e.\;preserving the upper half-plane) which maps the disc of radius $1+t$ to the unit disc and satisfies 
    $f_t(1)=0$, and let $\widetilde A_t = f_t(A_t)$.
    By direct calculation, the annuli $\widetilde A_t$ are of the form $\bbD \setminus \{\abs{z+w_t} < r_t\}$ where $w_t \to \tfrac23$ and $r_t \to \tfrac13$ as $t \searrow 0$, with non-standard M\"obius parametrizations. These annuli looks roughly as follows:
\[
A_t=\,
\tikz[baseline=0]{
\draw circle (1.15);
\draw circle (.85);
\fill (1,0) circle (.03);
}
\qquad\quad
\widetilde A_t=\,
\tikz[baseline=0]{
\draw circle (1);
\draw (-.63,0) circle (.31);
\fill (0,0) circle (.03);
}
\]
    
    Write $\widetilde B_t$ for the parametrised annulus with the same underlying geometry as $\widetilde A_t$, but with incoming and outgoing boundary parametrisations of the form $\zeta\mapsto a\zeta+b$.
    Then $\widetilde B_t$ converges to the annulus $\bbD \setminus \{\abs{z+\tfrac{2}{3}} < \tfrac{1}{3}\}$ as $t \searrow 0$, and so the corresponding operators on $H$ converge in the strong operator topology \cite[Thm. 6.4]{HenriquesTenerIntegratingax}.
    The operators $\widetilde B_t[v(0)]$ also converge in the strong operator topology as we may factor $\widetilde B_t[v(0)]$ as a composite of a fixed annulus with point insertion at zero with a continuous family of unmarked annuli depending on $t$.
    It follows that the norms $\big\|\widetilde B_t[v(0)]\big\|$ remain bounded as $t \searrow 0$.
    Since $\widetilde B_t[v(0)]$ and $\widetilde A_t[v(0)]$ only differ by multiplication by unitaries, it follows that $\big\|\widetilde A_t[v(0)]\big\|$ remains bounded as $t \searrow 0$ as well.
    The family of pairs $\{(\widetilde A_t,0)\}$ therefore satisfies the conclusion of Proposition~\ref{prop: annulus independent blow up estimate}, hence so does $\{(A_t,1)\}$ by Lemma~\ref{lem: blow up estimate transfer under iso}.
    \end{proof}

As a corollary of the above proof, we get a particularly compact  characterization of integrability:

\begin{prop}\label{prop: compact integrability condition}
    Let $V$ be a unitary VOA. Then $V$ is integrable if and only if for every $v \in V$ the map $V \to H$ given by
    \begin{equation}\label{lsdfvnklsdfnb}
    u \mapsto Y\big((\tfrac{1}{3})^{L_0}u,\tfrac23\big)v
    \end{equation}
    extends to a bounded operator on $H$.
\end{prop}
\begin{proof}
    Let $A := \bbD \setminus \{z:\abs{z-\tfrac23} < \tfrac13\}$.
    The map \eqref{lsdfvnklsdfnb} is $A[v(0)]$ (restricted to the domain $V$), and
    the boundedness of such operators follows immediately from integrability. We must show the converse implication. 
    
    Suppose that, for every $v \in V$, the annulus $A[v(0)]$ defines a bounded operator on $H$.
    From here, one may deduce as in Proposition~\ref{prop: annulus independent blow up estimate} that the family of pairs $\{(\widetilde A_t, 0)\}$ define bounded operators satisfying \eqref{eqn: uniform boundary blow up estimate} for some constant $C$.
    As in the proof of that proposition, it follows that the operators associated with the family $\{(A_t, 1)\}$ are also bounded and satisfy an estimate of the form \eqref{eqn: uniform boundary blow up estimate}, which then extends to all thick annuli $A$ with an arbitrary marked point, as before.
    Now given an arbitrary embedded annulus $A$ with marked point $z$, we may proceed as in the proof of the earlier proposition and approximate by a family of thick annuli of the form $B_t \cup A$ with $B_t \to \mathrm{id}$.
    As before, the norms $\norm{(B_t\cup A)[v(z)]}$ remain bounded as $t \to 0$ by the estimate \eqref{eqn: uniform boundary blow up estimate}, and hence the operator $A[v(z)]$ is bounded.
    Since $A$ was arbitrary, $V$ is integrable.
\end{proof}

For $0 < r < 1$, consider $A_{r,r^{-1}} := \{r \le \abs{z} \le r^{-1}\}$.
As a special case of Proposition~\ref{prop: annulus independent blow up estimate}, whenever $V$ is integrable and $v \in V$ is homogeneous with degree $d$, we have a constant $C > 0$ such that $\norm{A_{r,r^{-1}}[v(1)]} \le C(1-r)^{-d}$. 
This is the estimate that we will use to establish the main result of the section, polynomial energy bounds for integrable VOAs.

\begin{thm}\label{thm: energy bounds}
    Let $V$ be an integrable VOA, and let $v \in V$ be homogeneous with conformal dimension $d$.
    Then $Y(v,z)$ satisfies $d$-th order polynomial energy bounds in the sense of \cite[\S 6]{CKLW18}.
    That is, there exists a constant $C > 0$ such that
    \begin{equation}\label{eqn: energy bounds thm statement}
    \norm{v_nu} \le C (1+\abs{n})^d \norm{(1+L_0)^d u}
    \end{equation}
    for all $u \in V$.
\end{thm}
\begin{proof}
    For $0 < r < 1$, consider the annulus $A_{r,r^{-1}} = \{r \le \abs{z} \le r^{-1}\}$, with its standard parametrizations and lift to $\Ann_c$.
    Let $v \in V$ be homogeneous with conformal dimension $d$.
    For $u \in V$ with conformal dimension $m$, we have
    \begin{equation}\label{eqn: Arv1 is a vertex operator}
    A_{r,r^{-1}}[v(1)]u = r^{L_0}Y(v,1)r^{L_0}u = \sum_{n \in \bbZ} r^{2m-n} v_nu
    \end{equation}
    where $v_n$ is the degree-shifted mode satisfying $Y(v,z) = \sum_{n \in \bbZ} v_n z^{-n-d}$ and the first equality follows from \eqref{eqn: Afvzu is yvzfu} (and the identification of $A_{r,r^{-1}}$ with the univalent annulus associated to the map $z \mapsto r^2 z$).
    Note that a priori the final term of \eqref{eqn: Arv1 is a vertex operator} only defines an element of the algebraic completion $\widehat V = \prod V(n)$, but this expression defines a vector in the Hilbert space completion $H \subset \widehat V$ since $A_{r,r^{-1}}[v(1)]$ defines a bounded operator.
    
    For an integer $k$, let $P_k$ be the projection of $H$ onto the space of vectors with conformal dimension $k$.
    In light of \eqref{eqn: Arv1 is a vertex operator}, for integers $n$ and $m$ we have
    \begin{equation}\label{eqn: compressed Ar estimate}
    P_{m-n}A_{r,r^{-1}}[v(1)]P_m = r^{2m-n} v_n P_m.
    \end{equation}
    By Proposition~\ref{prop: annulus independent blow up estimate}, there is a constant $C > 0$ such that $\norm{A_{r,r^{-1}}[v(1)]} \le C(1-r)^{-d}$, and combining with \eqref{eqn: compressed Ar estimate} we get
    $
    r^{2m-n} \norm{v_n P_m} \le C(1-r)^{-d}
    $,
    or equivalently
    \begin{equation}\label{eqn: mode bound in terms of r}
    \norm{v_n P_m} \le C r^{n-2m}(1-r)^{-d}
    \end{equation}
    for all $0 < r < 1$.

    We next claim that there exists a constant $C' > 0$, not depending on $n$ or $m$, such that
    \begin{equation}\label{eqn: vnpm estimate}
    \norm{v_nP_m} \le C'(2m-n+d)^d 
    \end{equation}
    whenever $m \ge n$ and $m \ge 0$.
    First, note that we have $v_nP_m = 0$ when $n > m$ or $m < 0$, by the positivity of conformal dimensions .
    We first note that the edge-cases of \eqref{eqn: vnpm estimate} corresponding to $2m=n$ and $d=0$ follow from \eqref{eqn: mode bound in terms of r} by taking the limits $r \searrow 0$ and $r \nearrow 1$, respectively.
    We thus assume without loss of generality that $k:=2m-n > 0$ and $d > 0$.
    The right-hand side of \eqref{eqn: mode bound in terms of r} blows up as $r \searrow 0$ or $r \nearrow 1$, but evaluating at the critical point $r_* = \tfrac{k}{d+k}$ yields the bound
    \begin{align*}
    \norm{v_n P_m} &\le C\left(\frac{k}{d+k}\right)^{-k} \left(\frac{d}{d+k}\right)^{-d} = C\left(1+\frac{d}{k}\right)^{k} \left(\frac{d+k}{d}\right)^{d}\\
    & < C e^d d^{-d} (d+k)^d,
    \end{align*}
    where the first two steps are straightforward algebra, and the third is a standard estimate for the exponential $e^d$.
    This establishes \eqref{eqn: vnpm estimate}, as claimed.

    Observe that
    \[
    (2m-n + d)^d \le (2m + \abs{n} + d)^d \le C''(1+\abs{n})^d (1+m)^d
    \]
    for a constant $C''$ not depending on $n$ or $m$.
    Combining with \eqref{eqn: vnpm estimate} we get
    \[
    \norm{v_nP_m} \le C'''(1+\abs{n})^d (1+m)^d.
    \]
    We have thus established the desired inequality \eqref{eqn: energy bounds thm statement} when $u$ is homogeneous.
    
    If $u$ is not homogeneous, we may write it as a finite sum $u = \sum u^{(m)}$ where the vector $u^{(m)}$ has conformal dimension $m$.
    For fixed $n$, the sets of vectors $\{u^{(m)}\}$ and $\{v_nu^{(m)}\}$ are each pairwise orthogonal, and thus
    \begin{align*}
    \norm{\sum v_n u^{(m)}} &= \left( \sum \norm{v_n u^{(m)}}^2 \right)^{\tfrac12} \le  C'''(1+\abs{n})^d \left(\sum \norm{(1+L_0)^d u^{(m)}}^2 \right)^{\tfrac12}\\
    &= C'''(1+\abs{n})^d\norm{(1+L_0)^d u},
    \end{align*}
    as required.
\end{proof}

Theorem~\ref{thm: energy bounds} is the final step in resolving a conjecture \cite[Conj. 9.4]{CKLW18} of Carpi-Kawahigashi-Longo-Weiner, namely that every conformal net arises from a strongly local unitary VOA.
We showed in \cite{HenriquesTenerWorms} that every conformal net has an associated AQFT-local VOA (under the assumption that the conformal net has finite-dimensional $L_0$-eigenspaces, which was later shown to be automatic in \cite{HenriquesTenerGenusZeroax}). 
As a consequence of Theorem~\ref{thm: energy bounds}, that AQFT-local VOA is, in fact, strongly local.

\subsection{Summary of results}

Let $V$ be a unitary VOA with Hilbert space completion $H$.
The results of this article may be summarized as follows:

\begin{thm}\label{thm: regularity summary}
The following are equivalent:
\begin{enumerate}[a)]

\item
$V$ comes from a conformal net, as in \cite{HenriquesTenerWorms}.

\item $V$ is AQFT-local (Definition~\ref{def: AQFT local}).

\item $V$ is strongly local (\cite[Def. 6.7]{CKLW18}).

\item $V$ is integrable (Definition~\ref{re-def: integrable VOA}), i.e. $V$ is \begin{tikzpicture}[scale=.4, baseline = -2]
\draw (0,0) circle (1);
\filldraw (.5,0) circle (.05);
\draw (135:1) 
.. controls ++(45:.5) and ++(90:.8) ..
(.1,0)
.. controls ++(-90:.8) and ++(-45:.5) ..
(-135:1);
\end{tikzpicture}\!\;-regular.

\item $V$ satisfies Definition~\ref{def: thin annulus with hole regularity}, i.e. $V$ is \begin{tikzpicture}[scale=.4, baseline = -2]
\draw (0,0) circle (1);
\draw (.5,0) circle (.2);
\draw (145:1) 
.. controls ++(55:.5) and ++(90:.8) ..
(.1,0)
.. controls ++(-90:.8) and ++(-55:.5) ..
(-145:1);
\end{tikzpicture}\!\;-regular.

\item $V$ is $\diamondsuit$-regular (Definition~\ref{def: diamond-regularity}), i.e. $V$ is 
\begin{tikzpicture}[scale=.4, baseline = -2]
\draw (0,0) circle (1);
\draw (155:1) 
.. controls ++(65:.5) and ++(90:.8) ..
(-.15,0)
.. controls ++(-90:.8) and ++(-65:.5) ..
(-155:1);
\draw (25:1) 
.. controls ++(115:.5) and ++(90:.8) ..
(.15,0)
.. controls ++(-90:.8) and ++(-115:.5) ..
(-25:1);
\end{tikzpicture}\!\;-regular.

\item
$V$ is $\triangle$-regular (Definition~\ref{def: Intro Def 1.6}), i.e. $V$ is \begin{tikzpicture}[scale=.4, baseline = -2]
\draw (0,0) circle (1);
\draw (145:1) 
.. controls ++(55:.5) and ++(90:.8) ..
(0,.15) -- (0,-.15)
.. controls ++(-90:.8) and ++(-55:.5) ..
(-145:1);
\draw (35:1) 
.. controls ++(125:.5) and ++(90:.8) ..
(0,.15) -- (0,-.15)
.. controls ++(-90:.8) and ++(-125:.5) ..
(-35:1);
\end{tikzpicture}\!\;-regular.

\item
$V$ has bounded one-side-mollified smeared operators (Definition~\ref{defn: bounded one side mollified}).

\item $V$ has bounded localized vertex operators (\cite[Def.~4.7]{GRACFT1}).

\item
For every $u \in V$, the map
$v \mapsto Y\big((\tfrac{1}{3})^{L_0}v,\tfrac23\big)u:V\to H$
is bounded.
\end{enumerate}
\end{thm}
\begin{proof}
    The equivalence of (a) and (b) is \cite[Thm. 8.9]{HenriquesTenerWorms}.
    These conditions are equivalent to integrability by Theorem~\ref{thm: AQFTlocal iff integrable}, and these are further equivalent to strong locality by Theorem~\ref{thm: energy bounds}. This shows that the first four conditions are equivalent.
    The implications (f) $\Rightarrow$ (e) $\Rightarrow$ (d) are immediate, and the implication (a) $\Rightarrow$ (f) is \cite[Thm. 3.6 + Cor. A.1]{HenriquesTenerGenusZeroax}, establishing the equivalence of the first six conditions.
    Similarly, (g) $\Rightarrow$ (d) is immediate, and the converse is Proposition~\ref{prop: integrable implies triangle regular}. So condition (g) is also equivalent to the preceding conditions.
    Conditions (h) and (b) are equivalent by Theorem~\ref{thm: BOSMSO iff AQFT local}.
    The implications (e) $\Rightarrow$ (i) $\Rightarrow$ (d) are clear from the definitions and Theorem~\ref{thm: AQFTlocal iff integrable}.
    Finally, condition (j) is equivalent to the other conditions by Proposition~\ref{prop: compact integrability condition}, which completes the proof.
\end{proof}

\input{integrable.bbl}


\end{document}

%% file: integrable.bbl
\def\lfhook#1{\setbox0=\hbox{#1}{\ooalign{\hidewidth
  \lower1.5ex\hbox{'}\hidewidth\crcr\unhbox0}}}